\documentclass[3p,11pt,times]{elsarticle}

\biboptions{sort&compress}
\usepackage{amsmath,amssymb,amsthm}
\usepackage{xcolor}
\usepackage{hyperref}
\usepackage{yhmath} 
\definecolor{mycustompurple}{RGB}{154,36,79}
\hypersetup{
  colorlinks=true,
  linkcolor=blue,
  citecolor=blue,
  filecolor=mycustompurple,
  urlcolor=magenta
}

\numberwithin{equation}{section}
\newtheorem{theorem}{Theorem}[section]
\newtheorem{proposition}[theorem]{Proposition}
\newtheorem{corollary}[theorem]{Corollary}
\newtheorem{lemma}[theorem]{Lemma}
\theoremstyle{definition}
\newtheorem{definition}[theorem]{Definition}
\theoremstyle{remark}
\newtheorem{remark}[theorem]{Remark}

\newcommand{\R}{\mathbb R}
\newcommand{\C}{\mathbb C}
\newcommand{\T}{\mathbf T}
\newcommand{\Lax}{\mathbf L}
\newcommand{\B}{\mathbf B}
\newcommand{\G}{\mathbb G}
\DeclareMathOperator{\Dom}{Dom}
\newcommand{\id}{\mathrm{id}}
\newcommand{\pp}{\mathrm{pp}}
\newcommand{\la}{\langle}
\newcommand{\ra}{\rangle}

\begin{document}
\begin{frontmatter}

\title{
Explicit Jost flow formulas and direct scattering transform of the Calogero--Moser derivative nonlinear Schr\"odinger equation}

\date{}
\author[1]{Ruoci Sun}
\author[2]{Yi Zhao\texorpdfstring{\corref{mycorrespondingauthor}}{}}

\address[1]{Laboratory of Mathematics and Complex Systems (Ministry of
Education), School of Mathematical Sciences, Beijing Normal University,
Beijing 100875, China.}
\address[2]{College of Science, Minzu University of China,
Beijing 100081, China.}
\cortext[mycorrespondingauthor]{Corresponding author:
\url{zhaoyi202406@163.com}}

\begin{abstract}
We derive explicit flow formulas for Jost solutions of the focusing
Calogero--Moser derivative nonlinear Schr\"odinger (CMDNLS) equation on the real
line. We first consider the unit background $u=1+v$, where $v\in H^1_+$
and $(1+x^2)^\frac s 2 v\in L^2$ for some $s>1/2$.  Using the decay of $v$ and
a commutator estimate, we exclude $-1$ as an eigenvalue. We also prove
that the  point spectrum is finite, consists of simple eigenvalues,
and is disjoint from $[-1,0]$.

For each $\lambda>-1$ outside the point spectrum, we prove existence
and uniqueness of the Jost solutions with prescribed asymptotics.
The homogeneous Jost solutions approach the plane wave
$e^{i(\lambda+1)x}$ at one end of the line and hence do not belong
to $L^2(\mathbb R)$. For sufficiently regular flows, we use a cutoff
that preserves nonnegative Fourier support to extend the $L^2_+$
flow formula to these bounded solutions. The resulting formulas
express the Poisson integrals of the Jost solutions at time $t$ in
terms of the initial potential and the initial Jost solutions.
Taking boundary values gives the Jost solutions at time $t$ pointwise.
We also determine the time evolution of the scattering coefficients
and recover $v$ in $H^1_+$ from the resolvent Jost solution as the
spectral parameter tends to $-\infty$. Finally, we derive the
  explicit Jost flow formulas  of the CMDNLS equation   
  under the zero boundary condition.
\end{abstract}

\begin{keyword}
Calogero--Moser derivative nonlinear Schr\"odinger equation
\sep nonzero boundary conditions \sep Jost solutions
\sep direct scattering transform \sep explicit formula
\end{keyword}

\end{frontmatter}

\tableofcontents

\section{Introduction}\label{sec:introduction}
We study  the  Calogero--Moser derivative
nonlinear Schr\"odinger (CMDNLS) equation on the real line
\begin{equation}\label{eq:PDE}
 \partial_t u
 =i\partial_x^2u+u\partial_x(|u|^2)
   +iu\mathbb H\partial_x(|u|^2),
 \qquad (t,x)\in \R\times\mathbb R.
\end{equation}
Here   \(u=u(t,x)\) is
complex-valued.
The Hilbert transform \(\mathbb H\) is defined by
\[
 (\mathbb H f)(x)
 : =\frac{1}{\pi}\operatorname{p.v.}\!\int_{\mathbb R}
        \frac{f(y)}{x-y}\,dy, 
\]
where \(\operatorname{p.v.}\) denotes the Cauchy principal value.

Equation~\eqref{eq:PDE} is also known as the continuum
Calogero--Moser equation~\cite{KillipLaurensVisan2025, 
FrankRead2025}.
It arises from a  continuum limit of the classical
Calogero--Moser system. 
For \(N\) particles on the real line, the Hamiltonian of the classical
Calogero--Moser system is
\begin{equation}\label{eq:CM-Hamiltonian}
 \mathcal H_{\mathrm{CM}}
 = \frac12\sum_{j=1}^{N}p_j^2
   + \sum_{1\le j<k\le N}\frac{1}{(x_j-x_k)^2}.
\end{equation}
Here \(x_j\) and \(p_j\) are the position and momentum of the \(j\)-th
particle, respectively. 
Abanov, Bettelheim, and Wiegmann studied this limit using a
hydrodynamic description in terms of particle density and velocity
fields~\cite{AbanovBettelheimWiegmann2009,GerardLenzmann2024}.

In this paper, we use the following Fourier transform 
\begin{equation*}
    \begin{split}
    &
        \widehat f(\xi)=\int_\R e^{-ix\xi}f(x)\,dx,\qquad
 f(x)=\frac{1}{2\pi}\int_\R e^{ix\xi}\widehat f(\xi)\,d\xi, \quad \forall f\in L^1=L^1(\R;\C).
    \end{split}
\end{equation*}
 The Hardy space on the real line is
\[
 L^2_+=L^2_+(\mathbb R;\C)
 =\bigl\{f\in L^2:
          \widehat f(\xi)=0,\ \forall \xi<0\bigr\}.
\]
The orthogonal projection operator \(\Pi:L^2\to L^2_+\)
is given by
\[
 \widehat{\Pi f}(\xi)=\mathbf 1_{[0,\infty)}(\xi)\widehat f(\xi),\quad \forall \xi\in \R,
\]
where \(\mathbf 1_{[0,\infty)}\) is the indicator function of \([0,\infty)\).
Define the Hardy--Sobolev space as \(H^1_+:=H^1\cap L^2_+\).
For \(a\in L^\infty\cup L^2\), let \(\T_a\) be the Toeplitz operator
defined by 
\[
\T_a f=\Pi(af)\in L^2_+, \quad \forall f\in H^1_+.
\]

G\'erard and Lenzmann established the Lax pair for
\eqref{eq:PDE} on the zero background
\cite[Lemma~2.3]{GerardLenzmann2024}.
Let \(v\in H^1_+\) and \(u=c+v\), with \(c=0\) or \(c=1\). Set
\begin{equation}\label{def:L}
 \Lax_u=D-\T_u\T_{\bar u},\qquad D=-i\partial_x,\qquad
 \Dom\Lax_u=H^1_+\subset L^2_+ .
\end{equation}
The operator \(\Lax_u\) is self-adjoint on $L^2_+$.
For \(c=0\) the essential spectrum is \([0,\infty)\)
\cite{GerardLenzmann2024}. For \(c=1\), the free operator is
\(\Lax_1=D-1\), and \cite[Lemma~3.61]{Sun2026} gives
\begin{equation}\label{eq:essential-spectrum}
 \sigma_{\rm ess}(\Lax_{1+v})=[-1,\infty).
\end{equation}
Jost solutions are solutions of the linear spectral problem for
\(\Lax_u\) with prescribed asymptotics at infinity. The relations
among the Jost solutions determine the scattering data. For
completely integrable PDEs, the scattering data often satisfy simple
evolution laws. The simple evolution of the scattering data is the
basis of the inverse scattering method, in which the scattering data
are used to recover the potential. Explicit formulas for the Jost
solutions provide a direct way to recover \(u(t,x)\) from the initial
datum and the time variable. In particular, the flow formula in \cite[Lemma~1.4]{Sun2026} 
  can also be deduced from the explicit formulas for the
Jost solutions.

\subsection{Main results}

We first develop direct scattering theory for \(u=1+v\).
We then derive explicit flow formulas for the Jost solutions on both the
unit and zero backgrounds. In the unit-background case, we also
recover \(v\) from the resolvent Jost solution.

Our first result concerns the pure point spectrum $\sigma_{\pp}(\Lax_u)$, i.e., 
the set of eigenvalues of $\Lax_u$, for $u=1+v$.
For $a\in\mathbb R, 1\le p\le +\infty$, we define the weighted $L^p$ space
\[
 L_a^p(\R;\C):=\{f:\langle x\rangle^a f\in L^p\}
\qquad
\langle x\rangle := (1+x^2)^{1/2},
\]
with norm
\(\|f\|_{L_a^p}=\|\langle x\rangle^a f\|_{L^p}\).
Let \(u=1+v\), \(v\in H^1_+\cap L_s^2\) for any  \(s>1/2\) and
\(0<r<\min\{s-1/2,1/2\}\), set
\[
 F_v f:=(v+\bar v)f+v\Pi(\bar v f),\qquad f\in L^\infty_{-r}.
\]
Lemma 3.2 shows that \(F_v f\in L^1\cap L^2\).
For any \(f\in L^\infty_{-r}\) we will use
\begin{equation}\label{def:extendedL}
 \Lax_u f=(D-1)f-\Pi(F_v f)
\end{equation}
For \(f\in H^1_+\), both \(vf\) and \(v\Pi(\bar v f)\) lie in
\(L^2_+\). Hence \(\Pi(F_v f)=vf+(1+v)\Pi(\bar v f)\), and
\eqref{def:extendedL} agrees with \eqref{def:L}.

\begin{theorem}\label{lem:finite-simple-point-spectrum}
Fix \(s>\tfrac12\) and let \(v\in H^1_+\cap L_s^2\) and  \(u=1+v\).
Then \(\Lax_u=D-\T_u\T_{\bar u}: H^1_+\to L^2_+\) has finitely many eigenvalues, all of which are simple.
For every eigenvalue \(\lambda_{\mathrm e}\) and every corresponding
eigenvector \(\psi_{\mathrm e}\), we have
\begin{equation}
     \lambda_{\mathrm e}|\langle\psi_{\mathrm e},v\rangle|^2
 =2\pi(\lambda_{\mathrm e}+1)\|\psi_{\mathrm e}\|_{L^2}^2.
\end{equation}
Moreover, the point spectrum satisfies
\begin{equation}\label{cap=nothing}
 \sigma_{\pp}(\Lax_u)\cap[-1,0]=\varnothing,
 \qquad
 \#\bigl(\sigma_{\pp}(\Lax_u)\cap(0,\infty)\bigr)
 \le \frac{\|v\|_{L^2}^2}{2\pi},
\end{equation}
where \(\#A\) denotes the number of elements of a finite set \(A\).
\end{theorem}

Recall from \eqref{eq:essential-spectrum} that the essential spectrum
of $\Lax_u$ is $[-1,\infty)$. Together with the point spectrum
described above, we obtain 
the resolvent set of $\Lax_u$,
\[
\rho(\Lax_u)
=\C\setminus\bigl([-1,\infty)\cup\sigma_{\pp}(\Lax_u)\bigr).
\]
For $\gamma\in\rho(\Lax_u)$ and 
$\lambda\in(-1,\infty)\setminus\sigma_{\pp}(\Lax_u)$, we construct 
 Jost solutions by prescribing their behavior at infinity. The threshold \(\lambda=-1\) is excluded from this construction.
Our second  result  establishes the existence
and uniqueness of the Jost solutions for \(u=1+v\) where
\(v\in H^1_+\cap L_s^2\) for a fixed  \(s>1/2\).

\begin{theorem}\label{thm:jost-existence-uniqueness}
Let $v\in H^1_+\cap L_s^2$ for some {$s>\tfrac12$}
, and set $u=1+v$.

\begin{enumerate}
\item For every
$
\gamma\in \rho(\Lax_u),
$
there exists a unique $m_\gamma\in H^1_+$ such that
\[
(\Lax_u-\gamma)m_\gamma=v.
\]
Define
\[
\phi_\gamma:=-\frac{1}{\gamma+1}
             +\frac{\gamma}{\gamma+1}m_\gamma.
\]
It is the unique solution of $(\Lax_u-\gamma)\phi_\gamma=u$
with $\phi_\gamma+(\gamma+1)^{-1}\in H^1_+$.

\item 
For every  $\lambda\in(-1,\infty)\setminus\sigma_{\pp}(\Lax_u)$, set
$\kappa=\lambda+1$, and fix $0<r<\min\{s-\tfrac12,\tfrac12\}$.
 There exist unique Jost solutions
$\psi^\pm_\lambda$, $m^\pm_\lambda$, and $\phi^\pm_\lambda$ in
\[
L_{-r}^\infty
=\bigl\{f:\langle x\rangle^{-r}f\in L^\infty(\R)\bigr\}
\]
such that 
\begin{align}
(\Lax_u-\lambda)\psi^\pm_\lambda &= 0,
\qquad \lim_{x\to -\infty}(\psi^+_\lambda(x)-e^{i\kappa x} )= 0,
\qquad  \lim_{x\to +\infty}( \psi^-_\lambda(x)-e^{i\kappa x}) = 0,
\\
(\Lax_u-\lambda)m^\pm_\lambda &= v,
\qquad \lim_{x\to -\infty} m^+_\lambda(x) = 0,
\qquad \qquad  \lim_{x\to +\infty} m^-_\lambda(x) =0,
\\
(\Lax_u-\lambda)\phi^\pm_\lambda &= u,
\qquad \lim_{x\to -\infty} \phi^+_\lambda(x) =-\kappa^{-1},
\qquad \quad \lim_{x\to +\infty} \phi^-_\lambda(x) = -\kappa^{-1}.
\end{align}

\end{enumerate}
\end{theorem}

The proof is given in Section~\ref{sec:jost}.
The Jost solutions $\psi^\pm_\lambda, m^\pm_\lambda$ and $\phi_\lambda^\pm$ determine
the scattering coefficients $\Gamma(\lambda)$, $b(\lambda)$, and
$\beta(\lambda)$ through the relations
\[
\psi^+_\lambda(x)=\Gamma(\lambda)\psi^-_\lambda(x),\qquad
m^+_\lambda(x)-m^-_\lambda(x)=b(\lambda)\psi^-_\lambda(x),\qquad
\phi^+_\lambda(x)-\phi^-_\lambda(x)=\beta(\lambda)\psi^-_\lambda(x),
\]
where
\begin{equation}
     \Gamma(\lambda)
 :=1+i\int_\R e^{-i\kappa x}(F_v\psi^+_\lambda)(x)\,dx,
 \quad 
 b(\lambda)
  :=i\int_\R e^{-i\kappa x}(v+F_vm^+_\lambda)(x)\,dx,
 \quad
 \beta(\lambda):=\frac{\lambda}{\kappa}b(\lambda).
\end{equation}

At each fixed time, the potential determines the Jost solutions 
and scattering coefficients. We next describe how these quantities
evolve when $u$ solves \eqref{eq:PDE}.
 The next theorem describes evolution of Jost solutions and scattering coefficients under the
assumption that $v\in C(I;H^3_+\cap H_s^2)$ for some $s>\tfrac12$,
where $H_s^2$ is the weighted Sobolev space 
\[
H_s^2:=\bigl\{f\in H^2(\R):\partial_x^j f\in L_s^2
\text{ for }j=0,1,2\bigr\}.
\]

\begin{theorem}
\label{thm:main-time}
Let $I$ be an interval and  $0\in I$, and let $u=1+v$ be a
 solution of \eqref{eq:PDE} on $I\times\R$ with
$v\in C(I;H^3_+\cap H_s^2)$ for some $s>\tfrac12$.
Fix $\lambda\in(-1,\infty)\setminus\sigma_{\pp}(\Lax_{u(0)})$ and
$0<r<\min\{s-\tfrac12,\tfrac12\}$. For each $t\in I$, let
$\psi^\pm_\lambda(t)$, $m^\pm_\lambda(t)$, and $\phi^\pm_\lambda(t)$
be the Jost solutions in $L_{-r}^\infty$ associated with $u(t)$.
Then for every $t\in I$, we have 
\[
\begin{aligned}
\partial_t\psi^\pm_\lambda
 &= i\partial_x^2\psi^\pm_\lambda
    +2u\,\partial_x\bigl(\psi^\pm_\lambda
                  +\Pi(\overline v\,\psi^\pm_\lambda)\bigr)
    +i(\lambda^2-1)\psi^\pm_\lambda,\\
\partial_t m^\pm_\lambda
 &= i\partial_x^2 m^\pm_\lambda
    +2u\,\partial_x\bigl(m^\pm_\lambda
                  +\Pi(\overline v\,m^\pm_\lambda)\bigr),\\
\partial_t\phi^\pm_\lambda
 &= i\partial_x^2\phi^\pm_\lambda
    +2u\,\partial_x\bigl(\phi^\pm_\lambda
                  +\Pi(\overline v\,\phi^\pm_\lambda)\bigr).
\end{aligned}
\]
and
\[
\begin{aligned}
\Gamma(\lambda,t)=\Gamma(\lambda,0),
\quad
\bigl(b(\lambda,t),\beta(\lambda,t)\bigr)
  =e^{-it(\lambda^2-1)}
    \bigl(b(\lambda,0),\beta(\lambda,0)\bigr).
\end{aligned}
\]

\end{theorem}

 To obtain explicit flow formulas for
the Jost solutions, we use the   Poisson  integrals. For $z=x+iy\in\C_+:=\{a+ib: a\in \R, b>0\}$, write
\begin{equation}\label{intro:eq:possion}
    \mathbf P_z f
=\frac{y}{\pi}\int_\R\frac{f(x')}{(x-x')^2+y^2}\,dx',\quad f \in L^2 + L^\infty.
\end{equation}
Since the Jost solutions are bounded and
continuous, taking $y\downarrow0$ recovers their values at $x$.
Let $\G$ be the operator  with 
\begin{equation}\label{intro:def:G}
    \Dom\G=\bigl\{h\in L^2_+:\widehat h|_{(0,\infty)}\in H^1(0,\infty)\bigr\},
\qquad
\widehat{\G h}(\xi)=i\partial_\xi\widehat h(\xi) ,
\quad \forall\xi>0.
\end{equation}
When $\widehat h$ has a right-hand limit at zero, set
$\mathbf I_+(h):=\widehat h(0^+)$.
 For $z\in\C_+$ and
$h\in L^2 +  L^\infty$, define the difference quotient
\[
(\mathcal Q_z h)(x):=\frac{h(x)-\mathbf P_z h}{x-z},
\qquad \forall x\in\R.
\]

\begin{theorem}[Explicit formulas for the Jost solutions]
\label{thm:main-jost-formulas}
Let $I$ be an interval and $0\in I$, and let $u=1+v$ solve
\eqref{eq:PDE} on $I\times\R$ with
$v\in C(I;H^3_+)\cap C^1(I;H^1_+)$. Write $u_0=u(0)$ and
$v_0=u_0-1$. The following formulas hold for every $t\in I$
and $z\in\C_+$.

\begin{enumerate}
\item For every $\gamma\in\rho(\Lax_{u_0})$, we have
\begin{align*}
\mathbf P_z m_\gamma(t)
 &=\frac{1}{2\pi i}\,\mathbf I_+\!\left[
   \bigl(e^{-it\partial_x^2}\G e^{it\partial_x^2}
         -2t\T_{u_0}\T_{\bar u_0}-z\bigr)^{-1}
   (\Lax_{u_0}-\gamma)^{-1}v_0
   \right],\\
\mathbf P_z\phi_\gamma(t)
 &=-\frac{1}{\gamma+1}
   +\frac{\gamma}{\gamma+1}\,\mathbf P_z m_\gamma(t).
\end{align*}

\item Assume {in addition that $v\in C(I;H_s^2)$ for some
$s>\tfrac12$. }For every
$\lambda\in(-1,\infty)\setminus\sigma_{\pp}(\Lax_{u_0})$
and each choice of sign, we have
\begin{small}
\begin{align*}
\mathbf P_z\psi^\pm_\lambda(t)
 &=e^{it(\lambda^2-1)}
   \mathbf P_z\bigl(e^{it\partial_x^2}\psi^\pm_\lambda(0)\bigr)
 +\frac{t\,e^{it(\lambda^2-1)}}{\pi i}\,
   \mathbf I_+\Bigl[
   \bigl(e^{-it\partial_x^2}\G e^{it\partial_x^2}
         -2t\T_{u_0}\T_{\bar u_0}-z\bigr)^{-1}
   \T_{u_0}\T_{\bar u_0}e^{-it\partial_x^2}
   \mathcal Q_z\bigl(e^{it\partial_x^2}\psi^\pm_\lambda(0)\bigr)
   \Bigr],\\[4pt]
\mathbf P_z m^\pm_\lambda(t)
 &=\mathbf P_z\bigl(e^{it\partial_x^2}m^\pm_\lambda(0)\bigr)
 +\frac{t}{\pi i}\,
   \mathbf I_+\Bigl[
   \bigl(e^{-it\partial_x^2}\G e^{it\partial_x^2}
         -2t\T_{u_0}\T_{\bar u_0}-z\bigr)^{-1}
   \T_{u_0}\T_{\bar u_0}e^{-it\partial_x^2}
   \mathcal Q_z\bigl(e^{it\partial_x^2}m^\pm_\lambda(0)\bigr)
   \Bigr],\\[4pt]
\mathbf P_z\phi^\pm_\lambda(t)
 &=-\frac{1}{\lambda+1}
   +\frac{\lambda}{\lambda+1}\,\mathbf P_z m^\pm_\lambda(t).
\end{align*}
\end{small}
\end{enumerate}
\end{theorem}

Moreover, the explicit flow formula for $m_\gamma(t)$ can be applied to recover  the
potential $u(t)=1+v(t)$ in terms of its initial value. As shown in
Section~\ref{sec:recovery-potential}, for each $t\in I$ we have
$\lim_{\Lambda\to 
\infty}\Lambda m_{-1-\Lambda}(t)= u(t)-1$ in $H^1$. Finally, we obtain
\begin{equation}
    \mathbf P_z u(t)
=1+\mathbf P_z v(t)
=1+\frac{1}{2\pi i}\,\mathbf I_+\!\left[
  \bigl(e^{-it\partial_x^2}\G e^{it\partial_x^2}
        -2t\T_{u_0}\T_{\bar u_0}-z\bigr)^{-1}v_0
\right],
\qquad z\in\C_+.
\end{equation}
Taking $z=x+iy$ and letting $y\downarrow0$ recovers $u(t,x)$. See \cite[Corollary~1.4]{Sun2026} with the unit background.

\subsection{Related work}

The defocusing CMDNLS equation
\[
 \partial_t u
 = i\partial_x^2u-u\partial_x(|u|^2)
   -iu\mathbb H\partial_x(|u|^2)
\]
arises as the deep-water limit of the intermediate nonlinear
Schr\"odinger equation \cite{Pelinovsky1995,PelinovskyGrimshaw1995}.
Matsuno studied integrability in finite depth \cite{Matsuno1990}
and obtained explicit wave solutions and spectral results in deep
water \cite{Matsuno2000,Matsuno2002,Matsuno2023}.

G\'erard and Lenzmann established the Lax pair for \eqref{eq:PDE}
and classified its traveling solitary waves. They proved global
well-posedness in \(H^s_+\) for \(s\geq1\) and
\(\|u_0\|_{L^2}^2\leq2\pi\) \cite{GerardLenzmann2024}.
Killip, Laurens, and Vi\c{s}an gave an explicit flow formula and
proved global well-posedness in \(L^2_+\) for arbitrary defocusing
data and for focusing data of mass below \(2\pi\)
\cite{KillipLaurensVisan2025}. Above the soliton mass, Hogan and
Kowalski exhibited Sobolev norm growth \cite{HoganKowalski2024},
and Kim, Kim, and Kwon constructed smooth chiral solutions that
blow up in finite time \cite{KimKimKwon2024}. Further work concerns
soliton resolution \cite{KimKwon2024,TianZhang2026} and blow-up rates
\cite{JeongKim2024,JeongKimKimKwon2026}. Badreddine studied the
zero-dispersion limit on the line \cite{Badreddine2024} and traveling
waves on the torus \cite{Badreddine2025}.

For the  Benjamin--Ono equation, Wu  
proved existence and uniqueness of Jost solutions in weighted \(L^\infty\) spaces
\cite{Wu2017}\cite{Wu2016}. For the focusing CMDNLS  equation with zero background, Frank and
Read constructed Jost solutions for potentials in \(L^1\cap L^2_+\),
introduced a distorted Fourier transform, and derived trace formulas
\cite{FrankRead2025}. Sun, Wang, and Zhao constructed Jost solutions and determined the evolution
of the Jost solutions and scattering data for weighted Hardy--Sobolev
potentials \cite{SunWangZhao2026}.

The distorted Fourier transform also describes the scattering state
for the defocusing flow with \(L^2_+\) data \cite{ChenScattering2025}.
Hadama established small-data scattering in \(L^2(\mathbb R)\) for
both signs \cite{Hadama2026}. Killip, Laurens, Murphy, and Vi\c{s}an
proved pointwise decay and scattering for small, localized chiral
data \cite{KillipLaurensMurphyVisan2026}. In these works, scattering concerns the behavior of solutions at large
times. For example, forward scattering means that
\(\|u(t)-e^{it\partial_x^2}u_+\|_{L^2}\to0\) as \(t\to+\infty\)
for some \(u_+\in L^2(\R)\). The direct scattering transform studied
here starts with the potential  at a fixed time and constructs
the scattering data from the Jost solutions of \(\Lax_u\).

On a nonzero background, Matsuno proved linear stability of multiple
dark solitary waves for the defocusing equation \cite{Matsuno2001}.
Chen and Pelinovsky constructed periodic traveling waves and
breathers \cite{ChenPelinovsky2025}. G\'erard's explicit formula for
the Benjamin--Ono flow uses the Hardy-space Lax operator
\cite{GerardBO2023}. For defocusing CMDNLS with nonvanishing boundary
conditions, Chen proved global well-posedness in the energy space
and gave an explicit formula for chiral solutions \cite{Chen2026}.
For the focusing equation, Sun derived a flow formula in the
Hardy--Zhidkov space and constructed dark multisolitons \cite{Sun2026}.

\subsection{Notation}
\begin{enumerate}
    \item We also denote the Fourier transform by \(\mathcal{F}\) and write
\(\widehat f(\xi)=(\mathcal{F}f)(\xi)
=\int_{\mathbb{R}} e^{-ix\xi}f(x)\,dx\) for \(f\in L^1\).
\item We use the following inner product 
\[
 \langle f,g\rangle=\int_\R f(x)\overline{g(x)}\,dx
\]
whenever the product $fg$ is integrable. This includes the \(L^2\)
inner product and the \(L^1\)--\(L^\infty\) pairing.
\item 
For nonnegative quantities \(A\) and \(B\), we write \(A\lesssim B\)
if \(A\le CB\) for some constant \(C>0\) independent of the variables
under consideration. The constant may depend on fixed parameters and
may change from line to line.
\item 
 The Schwarz space  is denoted by \(\mathcal S(\mathbb R;\C)\). 
\item 
We write \(C_b=C_b(\R;\C)\) for the bounded continuous functions 
and \(C_0=C_0(\R;\C)\) for the continuous functions that vanish at infinity.
\[
\begin{aligned}
 C_b
 :=\left\{f\in C(\R;\C):\sup_{x\in\R}|f(x)|<\infty\right\},
 \quad
 C_0
 :=\left\{f\in C(\R;\C):\lim_{|x|\to\infty}f(x)=0\right\}.
\end{aligned}
\]
\item 
We denote the resolvent set of \(\Lax_{u}\) by
\[
 \rho(\Lax_{u})
 :=\C\setminus\sigma(\Lax_{u})
 =\bigl\{\gamma\in\C:
   \Lax_{u}-\gamma\,\id:H^1_+\to L^2_+
   \text{ is bijective}\bigr\}.
\]
\item
We write \(A\Subset B\) if
\(\overline A\) is a compact subset of \(B\).
\item 
For a set \(A\), we denote its cardinality by \(\#A\).
\item 
For any integer \(j\ge1\),  we define the
Hardy--Zhidkov space
\begin{equation}\label{def:Hardy--Zhidkov}
     \mathcal Z^j_+
 =\{u\in L^\infty(\R):\partial_xu\in H^{j-1}_+\},
 \qquad
 \|u\|_{\mathcal Z^j_+}
 =\|u\|_{L^\infty}+\|\partial_xu\|_{H^{j-1}}.
\end{equation}

\item 
We write \(f_n\rightharpoonup f\) in \(X\) if \(f_n\) converges weakly
to \(f\) in \(X\), that is, if \(\ell(f_n)\to\ell(f)\) for every
continuous linear functional \(\ell\in X^*\).
\item 
We define \(e_\kappa(x):=e^{i\kappa x}\) for $\kappa\in\R$.
\end{enumerate}

\section{Spectral analysis}

With the essential spectrum of \(\Lax_u\) given by \([-1,\infty)\),
we now study the number, location, and multiplicity of its eigenvalues.

\begin{proof}[Proof of Theorem \ref{lem:finite-simple-point-spectrum}]
Let \(\lambda_{\mathrm e}\in\sigma_{\pp}(\Lax_u)\) and choose
\(0\ne\psi_e\in H^1_+\) such that \(\Lax_u\psi_e=\lambda_{\mathrm e}\psi_e\).
By \cite[(3.196)]{Sun2026}, it follows that
\[
 \lim_{\xi\to0^+}
 (\lambda_{\mathrm e}+1-\xi)\widehat{\psi_e}(\xi)
 =-\langle\psi_e,v\rangle.
\]
If \(\lambda_{\mathrm e}\ne-1\), then
$
 \widehat{\psi_e}(0^+)
 =-\frac{\langle\psi_e,v\rangle}{\lambda_{\mathrm e}+1}.
$
We may therefore apply \cite[(3.194)]{Sun2026} to obtain
\[
 2\pi\|\psi_e\|_{L^2}^2
 =\widehat{\psi_e}(0^+)\langle v,\psi_e\rangle
  +|\langle v,\psi_e\rangle|^2.
\]
Substituting  \(\widehat{\psi_e}(0^+)\), we conclude that
\begin{equation}\label{eq:eig-sun-identity}
 \lambda_{\mathrm e}|\langle\psi_e,v\rangle|^2
 =2\pi(\lambda_{\mathrm e}+1)\|\psi_e\|_{L^2}^2.
\end{equation}
Every eigenvalue \(\lambda_{\mathrm e}\ne-1\) is simple by
\cite[Corollary~3.64]{Sun2026}.

For $ -1<\lambda_{\mathrm e}\le0$, it follows that 
$
    \lambda_{\mathrm e}|\langle\psi_e,v\rangle|^2 \le 0$ and 
    $
    2\pi(\lambda_{\mathrm e}+1)\|\psi_e\|_{L^2}^2>0$.
So we conclude that 
\begin{equation}
     \sigma_{\pp}(\Lax_u)\cap(-1,0]=\varnothing.
\end{equation}

Now we prove the second inequality in \eqref{cap=nothing}. Let \(\psi_1,\ldots,\psi_N\) be unit eigenfunctions for distinct
 eigenvalues \(\lambda_{\mathrm e,1},\ldots,\lambda_{\mathrm e,N}>0\).
They are orthonormal since \(\Lax_u\) is self-adjoint.
Using \eqref{eq:eig-sun-identity} and Bessel's inequality, we obtain
\[
 2\pi N
 \le 2\pi\sum_{j=1}^N\left(1+\frac{1}{\lambda_{\mathrm e,j}}\right)
 =\sum_{j=1}^N|\langle\psi_j,v\rangle|^2
 \le\|v\|_{L^2}^2.
\]

Next we prove that  \(\ -1\) is not an eigenvalue of $\Lax_u$. 
Suppose that $\psi_{-1}$ is the corresponding eigenvector for \(-1\). By
\cite[Lemma~3.63]{Sun2026}, we have \(\langle\psi_{-1},v\rangle=0\).
Since \(\bar v\psi_{-1}\in L^1\), it follows that
\begin{equation}\label{bar_v_psi=0}
 \widehat{\overline v\psi_{-1}}(0)
 =\int_\R \psi_{-1}(x)\overline{v(x)}\,dx
 =\langle\psi_{-1},v\rangle=0.
\end{equation}
Set \(\alpha=\min\{s,1\}>1/2\). Using
\(|e^{-ix\xi}-1|\le 2|x\xi|^\alpha\), H\"{o}lder inequality and \eqref{bar_v_psi=0},  we have
\begin{equation}\label{eq:eig-fourier-zero}
 |\widehat{\overline  v\psi_{-1}}(\xi)|
 =\left|\int_\R(e^{-ix\xi}-1)\overline v(x)\psi_{-1}(x)\,dx\right|
 \le 2|\xi|^\alpha\|v\|_{L_\alpha^2}\|\psi_{-1}\|_{L^2}.
\end{equation}
For \(\eta>0\), set \(\mathbf{S} (\eta) f(x) : =e^{i\eta x}f(x)\).
Since \(\widehat{\mathbf{S} (\eta) f}(\xi)=\widehat f(\xi-\eta)\),
\(\mathbf{S} (\eta)\) maps \(H^1_+\) into $H^1_+$ by  
\cite[Lemma~2.58]{Sun2026}. Using self-adjointness of the Lax operator $\Lax_u$
and \(\Lax_u\psi_{-1}=-\psi_{-1}\), we have
\begin{equation}\label{eq:eig-commutator-zero}
\begin{aligned}
 \langle[\Lax_u,\mathbf{S} (\eta)]\psi_{-1},\psi_{-1}\rangle
 =\langle \mathbf{S} (\eta)\psi_{-1},\Lax_u\psi_{-1}\rangle
   -\langle \mathbf{S} (\eta)\Lax_u\psi_{-1},\psi_{-1}\rangle
 =-\langle \mathbf{S} (\eta)\psi_{-1},\psi_{-1}\rangle
   +\langle \mathbf{S} (\eta)\psi_{-1},\psi_{-1}\rangle=0.
\end{aligned}
\end{equation}
Since \(\T_u (f) =uf\) for any \(f\in L^2_+\), we have \([\T_u,\mathbf{S} (\eta)]=0\) in $L^2_+$.
Direct computation yields
\begin{equation}\label{eq:eig-lax-commutator}
 [\Lax_u,\mathbf{S} (\eta)]
 =[D,\mathbf{S} (\eta)]-[\T_u\T_{\bar u},\mathbf{S} (\eta)]
 =\eta \mathbf{S} (\eta)-\T_u[\T_{\bar u},\mathbf{S} (\eta)].
\end{equation}
Using \eqref{eq:eig-commutator-zero}, \eqref{eq:eig-lax-commutator},
and \(\T_u^*=\T_{\bar u}\), we conclude that
\begin{equation}\label{eq:eig-shift}
 \eta\langle \mathbf{S} (\eta)\psi_{-1},\psi_{-1}\rangle
 =\langle[\T_{\bar u},\mathbf{S} (\eta)]\psi_{-1},\T_{\bar u}\psi_{-1}\rangle.
\end{equation}
Since \(\widehat{\mathbf{S} (\eta) f}(\xi)=\widehat f(\xi-\eta)\),
\(\T_{\overline u}\psi_{-1}=\psi_{-1}+\Pi(\overline v\psi_{-1})\) and $\psi_{-1}\in H^1_+$, we have
\[
\begin{split}
 \widehat{[\T_{\overline u},\mathbf{S} (\eta)]\psi_{-1}}(\xi)
 &
 =
 \widehat{\bigl(\T_{\overline u}\mathbf{S}(\eta)\psi_{-1}\bigr)}(\xi)
 -\widehat{\bigl(\mathbf{S}(\eta)\T_{\overline u}\psi_{-1}\bigr)}(\xi) \\
& =  
 \widehat{\mathbf{S}(\eta)\psi_{-1}}(\xi)+\widehat{\Pi(\overline v \mathbf{S}(\eta)\psi_{-1})}(\xi)
    -\widehat{\mathbf{S}(\eta)\psi_{-1}}(\xi)-\widehat{\bigl(\mathbf{S}(\eta)\Pi(\overline v \psi_{-1})\bigr)}(\xi)\\
  & =\mathbf 1_{[0,\eta)}(\xi)\widehat{\overline v\psi_{-1}}(\xi-\eta), \qquad \forall \xi \in \mathbb{R}.
 \end{split}
\]
Using Plancherel's identity and \eqref{eq:eig-fourier-zero}, we find
\begin{equation}\label{ineq:eta^2_alpha+1}
    \|[\T_{\overline u},\mathbf{S} (\eta)]\psi_{-1}\|_{L^2}^2
 =\frac{1}{2\pi}\int_{-\eta}^0|\widehat{\overline v\psi_{-1}}(\xi)|^2\,d\xi
 \lesssim\eta^{2\alpha+1}.
\end{equation}
Using \eqref{eq:eig-shift}, \eqref{ineq:eta^2_alpha+1}  and H\"{o}lder inequality, we have
\begin{equation}\label{ineq:0_eta_to0}
     |\langle \mathbf{S} (\eta)\psi_{-1},\psi_{-1}\rangle|
 \le\eta^{-1}\|[\T_{\overline u},\mathbf{S} (\eta)]\psi_{-1}\|_{L^2}
              \|\T_{\overline u}\psi_{-1}\|_{L^2}
 \lesssim\eta^{\alpha-1/2}\longrightarrow0, 
 \qquad \rm{as} \quad \eta\downarrow0.
\end{equation}
By dominated convergence theorem, we have
\(\mathbf{S} (\eta)\psi_{-1}\to\psi_{-1}\) in \(L^2\) as $\eta\downarrow 0$.
It follows from \eqref{ineq:0_eta_to0} and Cauchy--Schwarz inequality that \(\|\psi_{-1}\|_{L^2}^2=0\). Consequently, $-1$ is not an eigenvalue of $\Lax_u$.

We now prove that \(\Lax_u\) has only finitely many eigenvalues below
\(-1\). Set \(V(x)=\max\{|u(x)|^2-1,0\}\). Since \(u=1+v\), we have
\[
0\le V\le \bigl||u|^2-1\bigr|
 \le 2|v|+|v|^2
 \le (2+\|v\|_{L^\infty})|v|.
\]
{Choose \(0<r<\min\{s-\tfrac12, 2\}\)}. Then
\(\langle x\rangle^{r-s}\in L^2\), and the Cauchy--Schwarz
inequality gives
\begin{equation}\label{eq:eig-weight}
\begin{aligned}
 \|V\|_{L_r^1}
 &=\int_\R \langle x\rangle^r V(x)\,dx
 \le (2+\|v\|_{L^\infty})
      \int_\R \langle x\rangle^{r-s}
              \langle x\rangle^s|v(x)|\,dx
 \le (2+\|v\|_{L^\infty})
      \|\langle x\rangle^{r-s}\|_{L^2}\|v\|_{L_s^2}
 <\infty.
\end{aligned}
\end{equation}

Choose any \(N\) distinct eigenvalues of \(\Lax_u\) below \(-1\), and for each eigenvalue choose
one unit eigenfunction. Since \(\Lax_u\) is self-adjoint,
these eigenfunctions form an orthonormal basis of their span \(E\).
Thus \(\dim E=N\).  For every \(f\in E\), we have
\(\langle(\Lax_u+1)f,f\rangle\le0\).

For \(f\in E\subset H^1_+\), we define \(\widehat{D^{1/2}f}(\xi):=\sqrt{\xi}\widehat{f}(\xi)\).
Since \(D=-i\partial_x\), Plancherel's identity gives
$
 \langle Df,f\rangle
 =\frac1{2\pi}\int_0^\infty \xi|\widehat f(\xi)|^2\,d\xi
 =\|D^{1/2}f\|_{L^2}^2.
$
Using \(\Lax_u=D-\T_u\T_{\bar u}\),
\(\|\Pi(\bar u f)\|_{L^2}\le\|\bar u f\|_{L^2}\), and
\(|u|^2-1\le V\), we obtain
\begin{equation}\label{eq:eig-form}
\begin{aligned}
 0\ge\langle(\Lax_u+1)f,f\rangle
 &=\|D^{1/2}f\|_{L^2}^2+\|f\|_{L^2}^2
   -\|\Pi(\bar u f)\|_{L^2}^2
 \ge\|D^{1/2}f\|_{L^2}^2-\int_\R (|u|^2-1)|f|^2\,dx\\
 &\ge\|D^{1/2}f\|_{L^2}^2-\|\sqrt V f\|_{L^2}^2.
\end{aligned}
\end{equation}
Set \(M>4\|V\|_{L^\infty} \) and let  \(E_M=\mathbf1_{[0,M]}(D)\) be the spectral
projection of \(D\) associated with \([0,M]\). Thus, for every \(f\in L^2_+\),
\(
  \widehat{E_M f}(\xi)
  =
  \mathbf{1}_{[0,M]}\widehat f(\xi)
\). 
By Plancherel's identity, we have 
\[
 \|\sqrt V(f-E_Mf)\|_{L^2}^2
 \le\frac{\|V\|_{L^\infty}}{2\pi M}
      \int_M^\infty \xi|\widehat f(\xi)|^2\,d\xi
 \le\frac14\|D^{1/2}f\|_{L^2}^2.
\]
Combining this bound with \eqref{eq:eig-form}, we have
\begin{equation}\label{eq:eig-low-frequency}
 \|\sqrt V E_Mf\|_{L^2}
 \ge\|\sqrt V f\|_{L^2}-\|\sqrt V(f-E_Mf)\|_{L^2}
 \ge\frac12\|D^{1/2}f\|_{L^2}.
\end{equation}
By Fourier inverse transform, the map
$
 E\ni f\longmapsto (E_Mf)(0)
 =\frac{1}{2\pi}\int_0^M\widehat f(\xi)\,d\xi\in\C
$
is linear and has rank at most one. The rank--nullity theorem gives
\begin{equation}\label{d_ge_N-1}
 d:=\dim\{f\in E:(E_Mf)(0)=0\}\ge N-1.
\end{equation}
Set \(E_0=\{f\in E:(E_Mf)(0)=0\}\). For \(f\in E_0\), if
\(D^{1/2}f=0\), then
 \(f=0\), so
\(D^{1/2}\) is injective on \(E_0\).
The image \(D^{1/2}E_0\) is therefore a \(d\)-dimensional
subspace of \(L^2\).
Choose \(f_1,\ldots,f_d\in E_0\) so that
\(D^{1/2}f_1,\ldots,D^{1/2}f_d\) form an orthonormal basis of
\(D^{1/2}E_0\).

Since \((E_Mf_j)(0)=0\), Fourier inverse transform gives
\[
 (E_Mf_j)(x)
 =(E_Mf_j)(x)-(E_Mf_j)(0)
 =\frac1{2\pi}\int_0^M(e^{ix\xi}-1)\widehat f_j(\xi)\,d\xi.
\]
By Plancherel's identity, the functions
\(\sqrt{\xi/(2\pi)}\,\widehat f_j(\xi)\) are orthonormal in
\(L^2(0,\infty)\). Recall that $0<r<2$. Applying Bessel's inequality and using
\(\lvert e^{ix\xi}-1\rvert^2\le 4|x\xi|^r\), we obtain
\begin{equation}\label{eq:eig-bessel}
\begin{aligned}
 \sum_{j=1}^d |(E_Mf_j)(x)|^2
 &\le\frac1{2\pi}\int_0^M\frac{|e^{ix\xi}-1|^2}{\xi}\,d\xi
 \le\frac{2|x|^r}{\pi}\int_0^M\xi^{r-1}\,d\xi
 =\frac{2M^r}{\pi r}|x|^r.
\end{aligned}
\end{equation}
Integrating \eqref{eq:eig-bessel} against \(V(x)\,dx\) and using
\eqref{eq:eig-low-frequency} and \eqref{d_ge_N-1}, we find
\[
 \frac{N-1}{4}
 \le\frac d4
 =\frac14\sum_{j=1}^d\|D^{1/2}f_j\|_{L^2}^2
 \le\sum_{j=1}^d\|\sqrt V E_Mf_j\|_{L^2}^2
 \le\frac{2M^r}{\pi r}\|V\|_{L_r^1}.
\]
This bound holds for every finite set of eigenvalues below \(-1\).
Therefore, by \eqref{eq:eig-weight}, we obtain
\[
 \#\bigl(\sigma_{\pp}(\Lax_u)\cap(-\infty,-1)\bigr)
 \le 1+\frac{8M^r}{\pi r}\|V\|_{L_r^1}<\infty.
\]

\end{proof}

\section{Existence and uniqueness of Jost solutions}\label{sec:jost}

In this section, we work at a fixed time and omit \(t\) from the notation. We use the Green function defined in formulas (2.4)-(2.9) of \cite{SunWangZhao2026}. Specifically, for any \(\zeta\in\C\setminus[0,\infty)\) and  \(\kappa>0\),  we have 
\begin{equation}\label{GtildeG}
     \widehat G_\zeta(\xi):=\frac{\mathbf1_{\xi\ge0}}{\xi-\zeta},\qquad  \widehat{\widetilde{G}}_{\kappa} (\xi) :=\frac{\mathbf1_{\xi<0}}{\xi-\kappa},  \qquad \forall \xi \in \mathbb{R}.
\end{equation}
For any $x \in \mathbb{R}$ and $\kappa >0$, we set 
\begin{equation}\label{def:kernels}
 \begin{split}
 G_\kappa^+(x):=i e^{i\kappa x}\mathbf1_{x>0}
                         -\widetilde G_\kappa(x),
                         \quad 
 G_\kappa^-(x):=-i e^{i\kappa x}\mathbf1_{x<0}
                         -\widetilde G_\kappa(x).
 \end{split}
\end{equation}

\begin{lemma}\label{LimGkpmcvgCor}
  For any  \(\kappa > 0\) and \(g\in L^1\cap L^2\), we have
\begin{equation}\label{LimGkpmcvg}       G_\kappa^\pm*g\in C_b (\mathbb{R} ),\qquad \lim_{x\to -\infty}
 (G_\kappa^+ * g)(x) = 0
 ,  \qquad \lim_{x\to + \infty}
 (G_\kappa^-*g)(x) = 0
\end{equation}where $G_{\kappa}^{\pm} : \mathbb{R} \to \mathbb{C}$ is defined in formula \eqref{def:kernels}.
\end{lemma}

\begin{proof}
For any \(g\in L^1\cap L^2\), the definition of \(G_\kappa^\pm\) in \eqref{def:kernels} yields that 
\begin{equation}\label{Gkpmconvg}    (G_\kappa^\pm*g)(x)
 =i e^{i\kappa x}\int_{\mp\infty}^x e^{-i\kappa y}g(y)\,dy
   -(\widetilde G_\kappa*g)(x) , \qquad \forall x \in \mathbb{R}.
\end{equation}
The first term $i e^{i\kappa x}\int_{\mp\infty}^x e^{-i\kappa y}g(y)\,dy$ in \eqref{Gkpmconvg} is a continuous function in \(x\). Moreover,  we have
\begin{equation}\label{intekggnorm}
\left|\int_{\mp\infty}^x e^{-i\kappa y}g(y)\,dy\right|
 \le \int_{\{\pm(y-x)<0\}}|g(y)|\,dy
 \le \|g\|_{L^1}, \qquad \forall x \in \mathbb{R}.
 \end{equation}
 Since \(\widetilde G_\kappa,g\in L^2\), we also have
\(\widetilde G_\kappa*g\in C_0 (\mathbb{R})\). Thus we obtain \eqref{LimGkpmcvg}
by dominated convergence theorem and formulas \eqref{Gkpmconvg} and \eqref{intekggnorm}.
\end{proof}

\begin{lemma}\label{lem:bounds}
Let \(u=1+v\), where \(v\in H^1_+\cap L_s^2\) with \(s>1/2\), and
let \(0<r<\min\{s-1/2,1/2\}\). Then, for every
\(f\in L_{-r}^{\infty}\), we have
\begin{align}
 \|F_v (f)\|_{L^1}
 &\le \bigl(2\|v\|_{L_r^1}
       +\|v\|_{L^2}\|v\|_{L_r^2}\bigr)
       \|f\|_{L_{-r}^{\infty}},
 \label{est:F1}\\
 \|F_v (f)\|_{L^2}
 &\le \bigl(2+\|v\|_{L^\infty}\bigr)
       \|v\|_{L_r^2}\|f\|_{L_{-r}^{\infty}}.
 \label{est:F2}
\end{align}
For every \(\kappa>0\) and \(g\in L^1\cap L^2\), we have
\begin{equation}\label{eq:green}
 (D-\kappa)(G_\kappa^\pm*g)=\Pi g \in L^2_+ 
\end{equation}
in the sense of distributions.
\end{lemma}

\begin{proof}
Since \(s-r>1/2\) and \(r<s\), Cauchy--Schwarz gives
\[
 \|v\|_{L_r^1}
 \le \|\langle x\rangle^{r-s}\|_{L^2}\|v\|_{L_s^2}<\infty,
 \qquad
 \|v\|_{L_r^2}\le \|v\|_{L_s^2}.
\]
For \(p=1,2\), it follows that
\[
 \|vf\|_{L^p}=\|\overline v f\|_{L^p}
 \le \|v\|_{L_r^p}\|f\|_{L_{-r}^{\infty}},
 \qquad
 \|\Pi(\overline v f)\|_{L^2}\le \|\overline v f\|_{L^2}.
\]
Using  Hölder's inequality, we obtain
\begin{align*}
 \|F_v (f)\|_{L^1}
 &\le 2\|vf\|_{L^1}
      +\|v\|_{L^2}\|\Pi(\overline v f)\|_{L^2}
 \le \bigl(2\|v\|_{L_r^1}+\|v\|_{L^2}\|v\|_{L_r^2}\bigr)
       \|f\|_{L_{-r}^{\infty}},\\
 \|F_v (f)\|_{L^2}
 &\le 2\|vf\|_{L^2}
      +\|v\|_{L^\infty}\|\Pi(\overline v f)\|_{L^2}
 \le \bigl(2+\|v\|_{L^\infty}\bigr)
       \|v\|_{L_r^2}\|f\|_{L_{-r}^{\infty}}.
\end{align*}
By the definition of \(G_\kappa^\pm\) in \eqref{def:kernels}, we have 
\begin{equation}\label{Gkapcovg}
     (G_\kappa^\pm*g)(x)
 = i e^{i\kappa x}\int_{\mp\infty}^{x}e^{-i\kappa y}g(y)\,dy
   -(\widetilde G_\kappa*g)(x).
\end{equation}Differentiating the first term in \eqref{Gkapcovg}, we have
\begin{equation}\label{Dekapintterm1}
     (D-\kappa)\left(
 i e^{i\kappa x}\int_{\mp\infty}^{x}e^{-i\kappa y}g(y)\,dy
 \right)
 =e^{i\kappa x}\partial_x
   \int_{\mp\infty}^{x}e^{-i\kappa y}g(y)\,dy
 =g(x).
\end{equation}
Taking the Fourier transform of the second term of \eqref{Gkapcovg}, we have
\begin{equation}\label{DtilGkapconvg}
     \mathcal{F}\big((D-\kappa)(\widetilde G_\kappa*g)\big)(\xi)
 =(\xi-\kappa)\widehat{\widetilde G_\kappa}(\xi)\widehat g(\xi)
 =\mathbf 1_{\{\xi<0\}}\widehat g(\xi)
 =\widehat{\Pi_-g}(\xi).
\end{equation} 
Therefore,   formula \eqref{eq:green} follows directly from \eqref{Gkapcovg}, \eqref{Dekapintterm1} and \eqref{DtilGkapconvg}.
\end{proof}

\begin{proposition}\label{prop:compact}
Let \(u=1+v\), where \(v\in H^1_+\cap L_s^2\) with \(s>1/2\), and
let \(0<r<\min\{s-1/2,1/2\}\). For
\(\gamma\in\C\setminus[-1,\infty)\) and \(\lambda>-1\), set
\(\kappa=\lambda+1\) and define
\begin{equation}\label{def:K}
 \begin{aligned}
 K_\gamma &: L_{-r}^\infty\longrightarrow L^\infty,
 &K_\gamma f&=G_{\gamma+1}*(F_v (f)),\\
 K_\lambda^\pm &: L_{-r}^\infty\longrightarrow L^\infty,
 &K_\lambda^\pm f&=G_\kappa^\pm*(F_v (f)).
 \end{aligned}
\end{equation}
Then \(K_\gamma\) and \(K_\lambda^\pm\) are compact. In particular,
they are compact as operators from \(L_{-r}^\infty\) to
\(L_{-r}^\infty\).
\end{proposition}

\begin{proof}
Let \((f_n)\) satisfy \(\|f_n\|_{L_{-r}^\infty}\le1\). By \eqref{est:F1} and \eqref{est:F2}, it follows that
\[
 \sup_n\bigl(\|F_v (f_n)\|_{L^1}+\|F_v (f_n)\|_{L^2}\bigr)<\infty.
\]
The definition of \(G_\kappa^\pm\) yields
\[
 (K_\lambda^\pm f_n)(x)
 =i e^{i\kappa x}\int_{\mp\infty}^{x}e^{-i\kappa y}(F_v (f_n))(y)\,dy
   -(\widetilde G_\kappa*(F_v (f_n)))(x).
\]
By Young's convolution inequality and \(\|\widetilde G_\kappa\|_{L^2}=(2\pi\kappa)^{-1/2}\), we infer that
\begin{equation}
     \sup_n\|K_\lambda^\pm f_n\|_{L^\infty}
 \le\sup_n\left(\|F_v (f_n)\|_{L^1}
            +\frac{\|F_v (f_n)\|_{L^2}}{\sqrt{2\pi\kappa}}\right)<\infty,
\end{equation}
From \eqref{eq:green}, we have
\(\partial_x(K_\lambda^\pm f_n)
 =i\kappa K_\lambda^\pm f_n+i\Pi (F_v (f_n))\) in distributions.
For each \(R>0\),
\begin{equation}
\sup_n\|\partial_x(K_\lambda^\pm f_n)\|_{L^2(-R,R)}
 \le\kappa(2R)^{1/2}\sup_n\|K_\lambda^\pm f_n\|_{L^\infty}
    +\sup_n\|F_v (f_n)\|_{L^2}<\infty.
\end{equation}
Thus \(K_\lambda^\pm f_n\in H^1(-R,R)\). For \(x,y\in[-R,R]\), Theorem 8.2 of Brezis~\cite{BrezisFA}  and the  Cauchy--Schwarz inequality imply that 
\begin{equation}
   \big|(K_\lambda^\pm f_n)(x)-(K_\lambda^\pm f_n)(y)\big|
 \le \|\partial_x(K_\lambda^\pm f_n)\|_{L^2(-R,R)}|x-y|^{1/2}.  
\end{equation}
We apply the Arzel\`a--Ascoli theorem successively on \([-m,m]\),
\(m \in \mathbb{N}_+\).  We shall perform the Cantor's diagonal process as in  Lemma 2.1 of 
\cite{SunWangZhao2026}. Then  there exists a
  subsequence \((K_\lambda^\pm f_{n_j})\) converges
uniformly on every bounded interval.
Since \(|\widehat {F_v (f_n)}(\kappa)|\le\|F_v (f_n)\|_{L^1}\), a further
subsequence can be chosen such that \(\widehat{F_vf_{n_j}}(\kappa)\) converges.

Since \(s-r>1/2\), we have \(v\in L_r^1\cap L_r^2\).
Also \(v\in C_0(\R)\) by Sobolev embedding. Using
\(\|f_n\|_{L_{-r}^\infty}\le1\) and
\(\|\Pi(\overline v f_n)\|_{L^2}\le\|v\|_{L_r^2}\), we obtain
\begin{equation}
\begin{split}
 \sup_n\bigl(
   \|\mathbf1_{\{|x|>R\}}F_v (f_n)\|_{L^1}
  +\|\mathbf1_{\{|x|>R\}}F_v (f_n)\|_{L^2}\bigr)
  &
 \le
  2\|\mathbf1_{\{|x|>R\}}v\|_{L_r^1}
  +2\|\mathbf1_{\{|x|>R\}}v\|_{L_r^2}
  \\
  &
 +
  \bigl(\|\mathbf1_{\{|x|>R\}}v\|_{L^2}
       +\|\mathbf1_{\{|x|>R\}}v\|_{L^\infty}\bigr)
       \|v\|_{L_r^2}
 \longrightarrow0,
 \qquad R\to\infty.
\end{split}
\end{equation}
For \(|x|>R\), by Young's convolution inequality, it follows that
\begin{align*}
 \sup_n\|\widetilde G_\kappa*(F_v (f_n))\|_{L^\infty(\{|x|>R\})}
 &
 \le
 \|\mathbf1_{\{|x|>R/2\}}\widetilde G_\kappa\|_{L^2}
           \sup_n\|F_v (f_n)\|_{L^2}
           \\
           &
 +
 \|\widetilde G_\kappa\|_{L^2}
           \sup_n\|\mathbf1_{\{|x|>R/2\}}F_v (f_n)\|_{L^2}
 \longrightarrow0
 \qquad (R\to\infty).
\end{align*}
Thus we obtain
\begin{align*}
 \|K_\lambda^\pm f_{n_j}-K_\lambda^\pm f_{n_\ell}
      \|_{L^\infty(\{|x|>R\})}
      &
 \le
 \bigl|\widehat{F_v (f)_{n_j}}(\kappa)
       -\widehat{F_v (f)_{n_\ell}}(\kappa)\bigr|
 +2\sup_n\|\mathbf1_{\{|x|>R\}}F_v (f_n)\|_{L^1}\\
 &\qquad\quad+
 2\sup_n\|\widetilde G_\kappa*(F_v (f_n))\|_{L^\infty(\{|x|>R\})}.
\end{align*}
We first choose \(R\) large to make the last two terms small.
For this \(R\), the first term tends to zero as \(j,\ell\to\infty\). Since $K_\lambda^\pm f_{n_j}-K_\lambda^\pm f_{n_\ell}$ also tends to zero uniformly on \([-R,R]\),
the subsequence is  a Cauchy sequence  in \(L^\infty\) and converges there.

For \(K_\gamma\), Plancherel's identity and Young's convolution inequality
 yield
\begin{align*}
 \|G_{\gamma+1}\|_{L^2}^2
 &=\frac{1}{2\pi}\int_0^\infty\frac{d\xi}{|\xi-\gamma-1|^2}<\infty,\\
 \sup_n\|K_\gamma f_n\|_{L^\infty}
 &\le\|G_{\gamma+1}\|_{L^2}\sup_n\|F_v (f_n)\|_{L^2}<\infty.
\end{align*}
By Fourier transform, we have
\[
 (\xi-\gamma-1)\mathcal F(K_\gamma f_n)(\xi)
 =\mathbf1_{[0,\infty)}(\xi)\widehat{F_v (f_n)}(\xi).
\]
Hence \(\partial_x(K_\gamma f_n)
 =i(\gamma+1)K_\gamma f_n+i\Pi (F_v (f_n))\). For each \(R>0\), we obtain 
\[
 \sup_n\|\partial_x(K_\gamma f_n)\|_{L^2(-R,R)}
 \le|\gamma+1|(2R)^{1/2}\sup_n\|K_\gamma f_n\|_{L^\infty}
    +\sup_n\|F_v (f_n)\|_{L^2}<\infty.
\]
The same diagonal argument yields a subsequence
\((K_\gamma f_{n_j})\) that converges uniformly on every bounded
interval. The convolution  yields
\[
 \sup_n\|K_\gamma f_n\|_{L^\infty(\{|x|>R\})}\longrightarrow0
 \qquad (R\to\infty).
\]
In particular, we have 
\begin{align*}
 \|K_\gamma f_{n_j}-K_\gamma f_{n_\ell}\|_{L^\infty}
 \le \|K_\gamma f_{n_j}-K_\gamma f_{n_\ell}\|_{L^\infty(-R,R)}
 +2\sup_n\|K_\gamma f_n\|_{L^\infty(\{|x|>R\})}.
\end{align*}
We first let \(R\) be large and then use uniform convergence on
\([-R,R]\). The subsequence is a Cauchy sequence  and converges in \(L^\infty\).

This proves compactness into \(L^\infty\). Finally, since 
\[
 \|f\|_{L_{-r}^\infty}
 =\|\langle x\rangle^{-r}f\|_{L^\infty}\le\|f\|_{L^\infty},
\]
the  subsequences converge in \(L_{-r}^\infty\).
\end{proof}

\begin{lemma}\label{lem:imaginary}
Let \(v\in H^1_+\cap L_s^2\) with \(s>1/2\), and let
\(0<r<\min\{s-1/2,1/2\}\). For \(\lambda>-1\), set
\(\kappa: =\lambda+1\). If \(f\in L_{-r}^\infty\) satisfies
\(f=K_\lambda^\pm f\), then we have
\[
 \widehat{F_v (f)}(\kappa)=0.
\]
\end{lemma}

\begin{proof}
Let \(g\in L^1\cap L^2\). The definition of \(\widetilde G_\kappa\)
gives
\[
 \mathcal{F}\bigl(\widetilde{G}_\kappa*g\bigr)(\xi)
 =\frac{\mathbf 1_{(-\infty,0)}(\xi)}{\xi-\kappa}\widehat g(\xi).
\]
By Plancherel's identity, we have 
\[
 \|\widetilde G_\kappa*g\|_{L^2}\le\kappa^{-1}\|g\|_{L^2},
 \qquad
 \la\widetilde G_\kappa*g,g\ra
 =\frac{1}{2\pi}\int_{-\infty}^0
   \frac{|\widehat g(\xi)|^2}{\xi-\kappa}\,d\xi\in\mathbb R.
\]
From the definition of \(G_\kappa^\pm\), we have 
\[
 (G_\kappa^\pm*g)(x)
 =i e^{i\kappa x}\int_{\mp\infty}^x e^{-i\kappa y}g(y)\,dy
   -(\widetilde G_\kappa*g)(x).
\]
Using the following identities,  
\begin{align*}
 \int_{\mathbb R}|g(x)|
 \left|\int_{\mp\infty}^{x} e^{-i\kappa y}g(y)\,dy\right|dx
 \le \|g\|_{L^1}^2<\infty, \quad
 \frac{d}{dx}\int_{\mp\infty}^{x} e^{-i\kappa y}g(y)\,dy
 &=e^{-i\kappa x}g(x)\qquad\text{a.e.},
\end{align*}
we infer that 
\begin{equation}\label{eq:imaginary}
 \begin{aligned}
 \operatorname{Im}\la G_\kappa^\pm*g,g\ra
 &=\operatorname{Re}\int_{\mathbb R}
     e^{i\kappa x}\overline{g(x)}
     \left(\int_{\mp\infty}^x e^{-i\kappa y}g(y)\,dy\right)dx
     \\
     &
 =\frac12\int_{\mathbb R}\partial_x
     \left|\int_{\mp\infty}^x e^{-i\kappa y}g(y)\,dy\right|^2 dx
 =\pm\frac12|\widehat g(\kappa)|^2.
 \end{aligned}
\end{equation}
For  \(f\in L^\infty\), the integrals below are finite because
\(v\in L^1\cap L^2\). The definition of \(F_v\)  gives
\begin{equation}\label{eq:realF}
 \begin{aligned}
 \la f,F_v (f)\ra
 =\int_{\mathbb R}(v+\overline v)|f|^2\,dx
 +\la\overline v f,\Pi(\overline v f)\ra
 =\int_{\mathbb R}(v+\overline v)|f|^2\,dx
    +\|\Pi(\overline v f)\|_{L^2}^2\in\mathbb R.
 \end{aligned}
\end{equation}
Now we set
\begin{equation}\label{f=Kf,g=Fvg}
    f=K_\lambda^\pm f,\quad g=F_v (f).
\end{equation}
Estimates \eqref{est:F1} and \eqref{est:F2} implies that
\(g\in L^1\cap L^2\). Using Young's convolution inequality, we have 
\[
 \|f\|_{L^\infty}
 =\|G_\kappa^\pm*g\|_{L^\infty}
 \le\|g\|_{L^1}+\|\widetilde G_\kappa\|_{L^2}\|g\|_{L^2}
 <\infty.
\]
By equations \eqref{f=Kf,g=Fvg}, \eqref{eq:realF} and \eqref{eq:imaginary}, it follows that
\[
 0=\operatorname{Im}\la f,F_v (f)\ra
  =\operatorname{Im}\la G_\kappa^\pm*g,g\ra
  =\pm\frac12|\widehat{F_v (f)}(\kappa)|^2.
\]
Hence \(\widehat{F_v (f)}(\kappa)=0\).
\end{proof}

\begin{proposition}\label{prop:kernel}
Let \(u=1+v\), where \(v\in H^1_+\cap L_s^2\) with \(s>1/2\), and
let \(0<r<\min\{s-1/2,1/2\}\). If \(\lambda>-1\) and
\(\lambda\notin\sigma_{\pp}(\Lax_u)\), then \(\id-K_\lambda^\pm: L_{-r}^\infty \to L_{-r}^\infty\)
are injective. If
\(\gamma\in\mathbb C\setminus[-1,\infty)\) and
\(\gamma\notin\sigma_{\pp}(\Lax_u)\), then \(\id-K_\gamma: L_{-r}^\infty \to L_{-r}^\infty\) is injective.
\end{proposition}

\begin{proof}
First, we prove the injectivity of \(\id-K_\lambda^\pm: L_{-r}^\infty \to L_{-r}^\infty\).
Let \(f\in L_{-r}^\infty\) satisfy \(f=K_\lambda^\pm f\), we set
\(g : =F_v (f)\) and \(\kappa : =\lambda+1 > 0\). From \eqref{est:F1},
\eqref{est:F2}, and Lemma~\ref{lem:imaginary}, we have
\(g\in L^1\cap L^2\) and \(\widehat g(\kappa)=0\).
Set \(\omega=\widetilde G_\kappa*g \in L^2\). Using the definition of
\(\widetilde G_\kappa\) and Plancherel's identity, we obtain
\[
 \widehat \omega(\xi)
 =\frac{\mathbf 1_{(-\infty,0)}(\xi)}{\xi-\kappa}\widehat g(\xi),
 \qquad
 \|\omega\|_{L^2}\le\kappa^{-1}\|g\|_{L^2}.
\]
The definition of \(G_\kappa^\pm\) and the identity
\(\widehat g(\kappa)=0\) imply that
\[
 f(x)+\omega(x)
 =i e^{i\kappa x}\int_{\mp\infty}^x e^{-i\kappa y}g(y)\,dy
 \longrightarrow 0
 \qquad (x\to\pm\infty).
\]
Differentiating $f+\omega$ and using the definition of \(F_v\), we obtain that
\begin{equation}\label{dxfaddq}
 \partial_x(f+\omega)
 =i\kappa(f+\omega)+ig
 =i(\kappa+v+\overline v)(f+\omega)
  +i\bigl[v\Pi(\overline v f)-(v+\overline v)\omega\bigr].
\end{equation}
For any $x \in \mathbb{R}$, we set
\begin{equation}\label{muxdeffor}
   \mu(x) : =\exp\left(-i\kappa x-i\int_0^x(v+\overline v)(y)\,dy\right) \in \mathbb{S}^1 := \{\daleth \in \mathbb{C} : |\daleth| = 1\}.
\end{equation}
Recall that
\(v,\omega,\overline v f\in L^2\). Using formulas \eqref{dxfaddq} and \eqref{muxdeffor}, we have
\begin{equation}\label{dxmufaddq}
 \partial_x\bigl(\mu(f+\omega)\bigr)
 =i\mu\bigl[v\Pi(\overline v f)-(v+\overline v)\omega\bigr]\in L^1.
\end{equation}
We integrate \eqref{dxmufaddq} from \(x\) to \(+\infty\)
when \(x\ge0\) and from \(-\infty\) to \(x\) when \(x<0\).
H\"{o}lder's inequality yields that
\begin{align*}
 |f(x)+\omega(x)|
 &\le \int_{|y|\ge |x|}|v(y)|
       \bigl(|\Pi(\overline v f)(y)|+2|\omega(y)|\bigr)\,dy
 \le
 \left(\int_{|y|\ge |x|}|v(y)|^2\,dy\right)^{1/2}
 \bigl(\|\overline v f\|_{L^2}+2\|\omega\|_{L^2}\bigr)\\
 &\le
 \langle x\rangle^{-s}\|v\|_{L_s^2}
 \bigl(\|\overline v f\|_{L^2}+2\|\omega\|_{L^2}\bigr).
\end{align*}
Since \(s>1/2\), we have \(f+\omega\in L^2\), and hence \(f\in L^2\).
From \eqref{eq:green}, we now have
\[
 Df=\kappa f+\Pi g\in L^2,\qquad
 (\xi-\kappa)\widehat f(\xi)
 =\mathbf 1_{[0,\infty)}(\xi)\widehat g(\xi).
\]
This implies that \(f\in H^1\) and
\(\widehat f(\xi)=0\) for almost every \(\xi<0\), since
\(\kappa>0\). Thus \(f\in H^1_+\) and
\[
 (\Lax_u-\lambda)f=(D-\kappa)f-\Pi g=0.
\]
Since \(\lambda\notin\sigma_{\pp}(\Lax_u)\), we conclude
that \(f=0\). So the mapping \(\id-K_\lambda^\pm: L_{-r}^\infty \to L_{-r}^\infty\) is injective. \\

Next, we shall prove the injectivity of \(\id-K_\gamma: L_{-r}^\infty \to L_{-r}^\infty\). Assume that \(f\in L_{-r}^\infty\) satisfies that
\begin{equation}\label{Kgammaf2}
 f=K_\gamma f = G_{\gamma+1}*(F_v (f)).
\end{equation}

Applying Young's convolution inequality, we obtain that
\[
 \|f\|_{L^2}
 \le \|G_{\gamma+1}\|_{L^2}\|F_v (f)\|_{L^1}<\infty.
\]
Taking the Fourier transform of both sides of \eqref{Kgammaf2},
we have
\[
 \widehat f(\xi)
 =\frac{\mathbf 1_{[0,\infty)}(\xi)}{\xi-\gamma-1}
  \widehat{F_v (f)}(\xi),
 \qquad
 Df=(\gamma+1)f+\Pi(F_v (f))\in L^2.
\]
It follows that \(f\in H^1_+\) and \((\Lax_u-\gamma)f=0\).
Since \(\gamma\notin\sigma_{\pp}(\Lax_u)\), we conclude
that \(f=0\).
\end{proof}

\begin{theorem}\label{thm:fredholm}
Let \(u=1+v\), where \(v\in H^1_+\cap L_s^2\) with \(s>1/2\), and
let \(0<r<\min\{s-1/2,1/2\}\). For every
\(\gamma\in\C\setminus\bigl([-1,\infty)\cup\sigma_{\pp}(\Lax_u)\bigr)\)
and every \(\lambda\in(-1,\infty)\setminus\sigma_{\pp}(\Lax_u)\),
the operators \(\id-K_\gamma: L_{-r}^\infty \to L_{-r}^\infty\) and \(\id-K_\lambda^\pm: L_{-r}^\infty \to L_{-r}^\infty\)
are both bijective. 
In addition, both \(\id-K_\gamma: L^\infty \to L^\infty\) and \(\id-K_\lambda^\pm: L^\infty \to L^\infty\)
are bijective operators.
\end{theorem}

\begin{proof}
Proposition~\ref{prop:compact} shows that \(K_\gamma\) and
\(K_\lambda^\pm\) are compact on \(L_{-r}^\infty\).
Proposition~\ref{prop:kernel} gives
\[
 \ker(\id-K_\gamma)=\ker(\id-K_\lambda^\pm)=\{0\}.
\]
Applying the Fredholm alternative theorem, the operators \(\id-K_\gamma: L_{-r}^\infty \to L_{-r}^\infty\) and \(\id-K_\lambda^\pm: L_{-r}^\infty \to L_{-r}^\infty\)
are bijective.

For \(K=K_\gamma\) or \(K=K_\lambda^\pm\), take \(h\in L^\infty\).
The above result gives a unique \(f\in L^\infty_{-r}\) such that
\(f=h+Kf\). Proposition~\ref{prop:compact} gives \(Kf\in L^\infty\).
Hence \(f\in L^\infty\). Injectivity on \(L^\infty\) follows by
restriction, and the Fredholm alternative theorem applies on both spaces.
\end{proof}

\begin{theorem}\label{thm:integral}
For any  \(s>1/2\) and  \(v\in H^1_+\cap L_s^2\),  we set \(u:=1+v\)   and $r \in (0, \min\{s-1/2,1/2\})$. 
For every \(\lambda\in(-1,\infty)\setminus\sigma_{\pp}(\Lax_u)\),
set \(\kappa = \kappa_{\lambda}=\lambda+1 >0 \). The following convolution equations
\begin{align}
 \psi^\pm_\lambda& =e_{\kappa} + K_\lambda^{\pm} (\psi^{\pm}_{\lambda}) =e_\kappa+G_\kappa^\pm*(F_v (\psi^\pm_\lambda)),              \label{eq:psi-int}\\ m^\pm_\lambda& 
 = G_\kappa^\pm* v +  K_{\lambda}^{\pm}(m^{\pm}_{\lambda})
 =G_\kappa^\pm*(v+F_v( m^\pm_\lambda))     \label{eq:m-int}
\end{align}
both admit unique solutions in \(L_{-r}^\infty\). Moreover, we have 
\(\psi^\pm_\lambda,m^\pm_\lambda\in C_b (\mathbb{R})\) and

\begin{equation}\label{eq:incoming} 
\begin{cases}
\lim_{x\to - \infty} \bigl(\psi^+_\lambda(x)-e_\kappa(x) \bigr) = 0, \quad \lim_{x\to +\infty}\bigl(\psi^-_\lambda(x)-e_\kappa(x) \bigr) = 0, \\
    \lim_{x\to -\infty} m^+_\lambda(x) = 0, \quad\qquad \; \;\,\,\,\,\;\, \lim_{x\to + \infty} m^-_\lambda(x) = 0 .
\end{cases}
\end{equation} 
For every
\(\gamma\in \mathbb{C} \setminus \sigma (\mathbf{L}_u)= \C\setminus\bigl([-1,\infty)\cup\sigma_{\pp}(\Lax_u)\bigr)\),
the convolution equation
\begin{equation}\label{mgammaCovEq}   m_\gamma=G_{\gamma+1}*(v+F_v (m_\gamma)) \in H^1_+. 
\end{equation}
has a unique solution in \(L_{-r}^\infty\).
\end{theorem}

\begin{proof}
Since \(v\in L^1\cap L^2\), we have
\(e_\kappa,G_\kappa^\pm*v\in L^{\infty} \subset  L_{-r}^\infty\).
We apply Theorem~\ref{thm:fredholm} to obtain the existence and the  unique solutions
of convolution equations \eqref{eq:psi-int} and \eqref{eq:m-int}. To be precise, we set
\begin{equation}\label{defpsimpm}
    \psi^\pm_\lambda : =(\id-K_\lambda^\pm)^{-1}e_\kappa \in L^{\infty}_{-r},\qquad
 m^\pm_\lambda : =(\id-K_\lambda^\pm)^{-1}(G_\kappa^\pm*v) \in L^{\infty}_{-r}.
\end{equation}
From inequalities \eqref{est:F1} and \eqref{est:F2}, it follows that 
\begin{equation}\label{FvpsiminL1L2}
     F_v (\psi^\pm_\lambda) ,\;v+F_v (m^\pm_\lambda) \in L^1\cap L^2.
\end{equation}
Applying \eqref{eq:psi-int}, \eqref{eq:m-int} and \eqref{LimGkpmcvg},
we obtain \(\psi^\pm_\lambda,m^\pm_\lambda\in C_b (\mathbb{R})\) and formula \eqref{eq:incoming}.
Now we fix
\(\gamma\in\C\setminus\bigl([-1,\infty)\cup\sigma_{\pp}(\Lax_u)\bigr)\).
Using \eqref{GtildeG} and  Young's convolution inequality, we have
\begin{equation}\label{GgamconvV}  \|G_{\gamma+1}*v\|_{L^\infty}
 \le \|G_{\gamma+1}\|_{L^2}\|v\|_{L^2}<\infty.
\end{equation}
Set \(a=1+\operatorname{Re}\gamma\) and \(b=|\operatorname{Im}\gamma|\). Then we can compute $\|G_{\gamma+1}\|_{L^2}$ as follows:
\begin{equation}\label{Ggamadd1L2norm}
\|G_{\gamma+1}\|_{L^2(\mathbb R)}
=
\begin{cases}
 \tfrac{1}{\sqrt{2\pi\,|\gamma+1|}},
& \gamma\in\mathbb R,\ \gamma<-1,\\ 
\left[\tfrac{1}{2\pi b}
\left(\tfrac{\pi}{2}+\arctan\frac{a}{b}\right)\right]^{1/2},
& b>0.
\end{cases}
\end{equation} Theorem~\ref{thm:fredholm} then identifies the unique solution as
\begin{equation}\label{mgammDefFor}
     m_\gamma: =(\id-K_\gamma)^{-1}(G_{\gamma+1}*v)
 \in L^{\infty}  \subset L_{-r}^\infty.
\end{equation} 
Since \(v+F_v ( m_\gamma) \in L^1\cap L^2\), Young's convolution inequality and \eqref{mgammaCovEq} imply that 
\[
 \|m_\gamma\|_{L^2}
 \le \|G_{\gamma+1}\|_{L^2}\|v+F_v (m_\gamma)\|_{L^1}<\infty.
\]
Taking the Fourier transform of
\(m_\gamma=G_{\gamma+1}*(v+F_v (m_\gamma)) \in L^2 \), we obtain
\begin{align}\label{FouTrmgamm}
 \mathcal F\bigl(m_\gamma\bigr)(\xi)
 &=\mathcal F(G_{\gamma+1})(\xi)\,
   \mathcal F\bigl(v+F_v (m_\gamma)\bigr)(\xi)
 =\frac{\mathbf 1_{[0,\infty)}(\xi)}{\xi-\gamma-1}\,
   \mathcal F\bigl(v+F_v (m_\gamma)\bigr)(\xi), 
\end{align}for almost every $\xi \in \mathbb{R}$.  
The right-hand side of \eqref{FouTrmgamm}  vanishes for \(\xi<0\), so \(m_\gamma\in L^2_+\).
Multiplying this identity by \(\xi-\gamma-1\) and taking the inverse
Fourier transform, we conclude that
\[
 Dm_\gamma
 =(\gamma+1)m_\gamma+\Pi\bigl(v+F_v (m_\gamma)\bigr)
 \in L^2.
\] 
Thus \(m_\gamma\in H^1_+\) and
\((\Lax_u-\gamma)m_\gamma=v\) by \eqref{def:extendedL}.
Since \(\Pi\bar v=0\), we have \(\Lax_u1=-u\). It follows that
\[
 (\Lax_u-\gamma)\left(-\frac1{\gamma+1}
              +\frac{\gamma}{\gamma+1}m_\gamma\right)
 =\frac{u+\gamma+\gamma v}{\gamma+1}=u.
\]
The difference of two solutions in
\(-(\gamma+1)^{-1}+H^1_+\) belongs to \(\ker(\Lax_u-\gamma)\)
in \(H^1_+\), which is zero.
\end{proof}

\begin{theorem}\label{thm:equiv}
Assume that \(u=1+v\), for some \(v\in H^1_+\cap L_s^2\) with \(s>1/2\). We choose
$r \in (0, \min\{s-1/2,1/2\})$.  
Fix \(\lambda\in(-1,\infty)\setminus\sigma_{\pp}(\Lax_u)\) and
set \(\kappa=\lambda+1\). The functions \(\psi^\pm_\lambda,m^\pm_\lambda\in L_{-r}^\infty\) satisfy the following statements,

\begin{enumerate}
    \item Equation \eqref{eq:psi-int} holds  if and only if $\psi^{\pm}_\lambda$ solves the following equation   \begin{equation}\label{eq:psi-spec}
 (\Lax_u-\lambda)\psi^\pm_\lambda=0,\quad
 \lim_{x\to -\infty} \bigl(\psi^+_\lambda(x)-e_\kappa (x) \bigr) = 0, \quad  \lim_{x\to + \infty} \bigl(\psi^-_\lambda(x)-e_\kappa (x) \bigr) = 0
.
    \end{equation}
    \item Equation  \eqref{eq:m-int} holds if and only if $m^{\pm}_\lambda$ solves the following equation   \begin{equation}\label{eq:m-spec} 
 (\Lax_u-\lambda)m^\pm_\lambda=v,
  \quad
   \lim_{x\to -\infty} m^+_\lambda(x) = 0 ,  \quad
   \lim_{x\to +\infty} m^-_\lambda(x) = 0 
.
    \end{equation}
\end{enumerate} 
We define
\begin{equation}\label{def:phi}
 \phi^\pm_\lambda:=-\frac{1}{\kappa}+\frac{\lambda}{\kappa}m^\pm_\lambda \in L^{\infty}_{-r}.
\end{equation}
Then the following statements hold: 
\begin{enumerate}
\item The function $\phi^+_{\lambda} \in L^{\infty}_{-r}$ is the unique solution of the system
\begin{equation}\label{eq:phi-spec}
\begin{cases}
 (\Lax_u-\lambda)\phi^+_{\lambda}=u \in 1+ (H^1_+ \cap L^2_s), \\
 \lim_{x\to -\infty}  \phi^+_{\lambda} (x) = - \kappa^{-1}  .
 \end{cases}
\end{equation}
\item The function $\phi^-_{\lambda} \in L^{\infty}_{-r}$ is the unique solution of the system
\begin{equation}\label{eq:phi-specphiminus}
\begin{cases}
 (\Lax_u-\lambda)\phi^-_{\lambda}=u \in 1+ (H^1_+ \cap L^2_s), \\
 \lim_{x\to +\infty}  \phi^-_{\lambda} (x) = - \kappa^{-1}  .
 \end{cases}
\end{equation}
\end{enumerate}
Moreover, assume that \(f\in L_{-r}^\infty\) such that  
\begin{equation}\label{Luf=lambdaf}
     (\Lax_u-\lambda)f=0. 
\end{equation}
If one of the following conditions holds,
\begin{align}
    &(\mathbf{a}). \quad \lim_{x\to-\infty} f(x)=0, \label{leftLimfis0}\\
    &(\mathbf{b}). \quad \lim_{x\to+\infty} f(x)=0. \label{RIghtLimfis0}
\end{align}
then we have
$f =0$. 
\end{theorem}

\begin{remark}\label{JostSolConti}    
Suppose that \(\psi^\pm_\lambda,m^\pm_\lambda\in L_{-r}^\infty\) satisfy
\((\Lax_u-\lambda)\psi^\pm_\lambda=0\) and
\((\Lax_u-\lambda)m^\pm_\lambda=v\), respectively.
Then we have  \(\psi^\pm_\lambda,m^\pm_\lambda\in L^2_{\mathrm{loc}}\), and
\begin{align}
 D\psi^\pm_\lambda &= \kappa\psi^\pm_\lambda+\Pi(F_v (\psi^\pm_\lambda))
              \in L^2_{\mathrm{loc}}, \label{Dpsipm}\\
 Dm^\pm_\lambda &= \kappa m^\pm_\lambda+v+\Pi(F_v( m^\pm_\lambda))
           \in L^2_{\mathrm{loc}},  \label{Dmlambdapm}
\end{align}by inequality \eqref{est:F2}.
Hence \(\psi^\pm_\lambda,m^\pm_\lambda\in H^1_{\mathrm{loc}}\). 
By the Sobolev embedding $H^1_{\mathrm{loc}} \hookrightarrow C^0(\mathbb{R})$, the Jost solutions $\psi^\pm_\lambda,m^\pm_\lambda $ are continuous functions on the real line. 
\end{remark}

\begin{proof}[Proof of Theorem~\ref{thm:equiv}]

Using formulas \eqref{def:extendedL}, \eqref{eq:green},
\((D-\kappa)e_\kappa=0\), and \(\Pi v=v\), we obtain
\begin{align}
 (D-\kappa)\bigl(\psi^\pm_\lambda-e_\kappa
             -G_\kappa^\pm*(F_v (\psi^\pm_\lambda))\bigr)
 &= (\Lax_u-\lambda)\psi^\pm_\lambda, \label{D-kappsilamb}\\
 (D-\kappa)\bigl(m^\pm_\lambda-G_\kappa^\pm*(v+F_v( m^\pm_\lambda))\bigr)
 &= (\Lax_u-\lambda)m^\pm_\lambda-v. \label{D-kapmlambda}
\end{align}
It follows from \eqref{eq:psi-int} and  \eqref{eq:m-int} that $(\Lax_u-\lambda)\psi^\pm_\lambda=0$ and $(\Lax_u-\lambda)m^\pm_\lambda=v$. And the boundary limit is given by \eqref{eq:incoming}. Then we obtain  
\eqref{eq:psi-spec} and \eqref{eq:m-spec}.\\

\noindent Conversely, assume that 
\eqref{eq:psi-spec} and \eqref{eq:m-spec} hold.  
Using \eqref{D-kappsilamb} and \eqref{D-kapmlambda}, we obtain that
\begin{align}\label{dxekapsi}
 \partial_x\Bigl(e^{-i\kappa x}
\bigl(\psi^\pm_\lambda-e_\kappa-G_\kappa^\pm*(F_v (\psi^\pm_\lambda))\bigr)\Bigr)
 =0,
 \quad
 \partial_x\Bigl(e^{-i\kappa x}
   \bigl(m^\pm_\lambda-G_\kappa^\pm*(v+F_v( m^\pm_\lambda))\bigr)\Bigr)
 =0.
\end{align}
Then \(\mathfrak{c}_{\psi^\pm_\lambda}:=e^{-i\kappa x}
   \bigl(\psi^\pm_\lambda-e_\kappa-G_\kappa^\pm*(F_v (\psi^\pm_\lambda))\bigr)\) and \(\mathfrak{d}_{m^\pm_\lambda}:=e^{-i\kappa x}
\bigl(m^\pm_\lambda-G_\kappa^\pm*(v+F_v( m^\pm_\lambda))\bigr)\) are both constants.  
For any $x\in \mathbb{R}$, we have 
\begin{equation}\label{frakcdinequa}
\begin{cases}
|\mathfrak{c}_{\psi^\pm_\lambda} |
  \le |\psi^\pm_\lambda(x)-e_\kappa(x)|
      +\bigl|(G_\kappa^\pm*(F_v (\psi^\pm_\lambda)))(x)\bigr|
  ,  \\  |\mathfrak{d}_{m^\pm_\lambda}   |
  \le |m^\pm_\lambda(x)|
      +\bigl|(G_\kappa^\pm*(v+F_v( m^\pm_\lambda)))(x)\bigr|.      
\end{cases}
\end{equation}Using \eqref{LimGkpmcvg} and 
\eqref{FvpsiminL1L2},  we obtain that
\begin{equation}\label{limGkapcvF}
\begin{cases}
    \lim_{x \to - \infty} \bigl(G_\kappa^+*(F_v (\psi^+_\lambda)) \bigr)(x) = 0, \qquad \; \;   \lim_{x \to + \infty} \bigl(G_\kappa^-*(F_v (\psi^-_\lambda)) \bigr)(x) = 0, \\
      \lim_{x \to - \infty} \bigl(G_\kappa^+*(v+F_v( m^+_\lambda)) \bigr)(x) = 0, \quad  
      \lim_{x \to + \infty} \bigl(G_\kappa^-*(v+F_v( m^-_\lambda)) \bigr)(x) = 0,
\end{cases}
\end{equation}
From  \eqref{frakcdinequa}, 
\eqref{eq:psi-spec} and \eqref{eq:m-spec}, it follows that
\(\mathfrak{c}_{\psi^\pm_\lambda}=\mathfrak{d}_{m^\pm_\lambda}=0\). So    \eqref{eq:psi-int}
and \eqref{eq:m-int} both hold.
 \\

\noindent Now, we shall prove that $0$ is the only function   in $L^{\infty}_{-r}$ such that \eqref{Luf=lambdaf} holds.  
Assume that \(f\in L_{-r}^\infty\) satisfies \eqref{Luf=lambdaf}.
Suppose first that \(f(x)\to 0\) as \(x\to-\infty\).
Since
\[
(D-\kappa)(f-K_\lambda^+f)=0
\]
in distributions, there is a constant \(C_+\) such that
\[
f-K_\lambda^+f=C_+e_\kappa.
\]
By (3.51), \(K_\lambda^+f(x)\to 0\) as \(x\to-\infty\).
Taking absolute values and passing to this limit gives
\(C_+=0\). Thus
\[
(I-K_\lambda^+)f=0,
\]
and Theorem 3.6 yields \(f=0\).
If \(f(x)\to 0\) as \(x\to+\infty\), the same argument
with \(K_\lambda^-\) gives \(f=0\).
\\

\noindent 
Finally, \(\Pi\overline v=0\) implies \(F_v (1) =v+\overline v \in H^1 \cap L^2_s \), hence
\((\Lax_u-\lambda)1=-\kappa-v\).  
Formulas
\eqref{eq:phi-spec} and \eqref{eq:phi-specphiminus} follow directly from \eqref{def:phi}
and \eqref{eq:m-spec}.
If there exist two solutions of \eqref{eq:phi-spec}, let $f$ denote their difference. Then $f$ satisfies both \eqref{Luf=lambdaf} and \eqref{leftLimfis0}. So $f = 0$ by the previous step. The uniqueness of solutions to system \eqref{eq:phi-specphiminus} follows similarly.
\end{proof}

\begin{remark}\label{rem:support}
Taking the Fourier transform in \eqref{eq:psi-spec} and
\eqref{eq:m-spec}, we obtain
\begin{align*}
 (\xi-\kappa)\widehat{\psi^\pm_\lambda}(\xi)
 &=\mathbf 1_{[0,\infty)}(\xi)\widehat{F_v (\psi^\pm_\lambda)}(\xi),\\
 (\xi-\kappa)\widehat{m^\pm_\lambda}(\xi)
 &=\mathbf 1_{[0,\infty)}(\xi)\bigl(\widehat{v+F_v( m^\pm_\lambda)}\bigr)(\xi).
\end{align*}
Since \(\kappa>0\), we can divide by \(\xi-\kappa\) on
\((-\infty,\kappa)\).  Together with \(\psi^\pm_\lambda,m^\pm_\lambda\in C_b (\mathbb{R})\) in Theorem \ref{thm:integral}, 
we conclude that \(\psi^\pm_\lambda,m^\pm_\lambda\in L^\infty_+\).
Moreover, \eqref{eq:incoming} implies that 
$\lim_{x \to - \infty} |\psi^+_\lambda(x)|= 1$ and  $\lim_{x \to + \infty} |\psi^-_\lambda(x)|= 1$. So $\psi^\pm_\lambda\notin L^2$.
For \(f=\psi^\pm_\lambda\) or \(f=m^\pm_\lambda\), since \(v\in L^\infty_+\cap L^2_+\) and $f\in C_b(\R)$, we have
\(vf,v\Pi(\overline v f)\in L^2_+\). Hence
\[
 \Pi(F_v (f))
 =vf+\Pi(\overline v f)+v\Pi(\overline v f)
 =vf+u\Pi(\overline v f).
\]
Substituting it  into \eqref{def:extendedL}, we obtain
\begin{equation}\label{eq:explicitL}
 \Lax_u f=(D-1)f-vf-u\Pi(\overline v f),\quad
 f=\psi^\pm_\lambda \text{  or  }  m^\pm_\lambda
 .
\end{equation}
Below we will only use \eqref{eq:explicitL} when identifying
$\Lax_u f$.
\end{remark}

\section{Scattering data}\label{sec:scattering}

In this section, we work at a fixed time and omit \(t\) from the notation. Let
\(u=1+v\), where \(v\in H^1_+\cap L_s^2\), \(s>\tfrac12\), and
\(0<r<\min\{s-\tfrac12,\tfrac12\}\). For
\(\lambda\in(-1,\infty)\setminus\sigma_{\pp}(\Lax_u)\), set
\(\kappa=\lambda+1\). Let \(\psi_\lambda^\pm\) and \(m_\lambda^\pm\)
be the Jost solutions of \eqref{eq:psi-int} and \eqref{eq:m-int},
and let \(\phi_\lambda^\pm\) be defined by \eqref{def:phi}.
We define the scattering coefficients by
\begin{equation}\label{def:scatter}
\begin{aligned}
 \Gamma(\lambda)
 &:=1+i\int_\R e^{-i\kappa x}(F_v\psi_\lambda^+)(x)\,dx,\\
 b(\lambda)
 &:=i\int_\R e^{-i\kappa x}\bigl(v+F_v m_\lambda^+\bigr)(x)\,dx,
 \qquad
 \beta(\lambda):=\frac{\lambda}{\kappa}b(\lambda).
\end{aligned}
\end{equation}
Since \(s>\tfrac12\), the Cauchy--Schwarz inequality  implies \(v\in L^1\).
By \eqref{est:F1} and \eqref{est:F2},
\(F_v\psi_\lambda^\pm,\,v+F_vm_\lambda^\pm\in L^1\cap L^2\).
In particular, both integrals in \eqref{def:scatter} converge absolutely.

\begin{theorem}\label{thm:scatter}
For each \(\lambda\in(-1,\infty)\setminus\sigma_{\pp}(\Lax_u)\),
the Jost solutions satisfy
\begin{align}
 \psi_\lambda^+&=\Gamma(\lambda)\psi_\lambda^-,
 \label{eq:Gamma}\\
 m_\lambda^+-m_\lambda^-&=b(\lambda)\psi_\lambda^-,
 \qquad
 \phi_\lambda^+-\phi_\lambda^-=\beta(\lambda)\psi_\lambda^-.
 \label{eq:jumps}
\end{align}
The coefficient \(b(\lambda)\) also has the representation
\begin{equation}\label{eq:duality}
 b(\lambda)=i\int_\R v(x)\overline{\psi_\lambda^-(x)}\,dx.
\end{equation}
Moreover,
\begin{equation}\label{eq:scatter-moduli}
 |\Gamma(\lambda)|=1,\qquad
 |b(\lambda)|^2
 =2\operatorname{Im}\int_\R m_\lambda^+(x)\overline{v(x)}\,dx.
\end{equation}
\end{theorem}

\begin{proof}
Since \(G_\kappa^+-G_\kappa^-=i e_\kappa\) and
\(e_\kappa(x-y)=e_\kappa(x)e^{-i\kappa y}\), we have
\begin{equation}\label{eq:kernel-jump}
 (G_\kappa^+-G_\kappa^-)*g
 =i e_\kappa\widehat g(\kappa),\qquad g\in L^1.
\end{equation}
Using \eqref{eq:kernel-jump} in \eqref{eq:psi-int} and
\eqref{eq:m-int}, and recalling \eqref{def:scatter}, we obtain
\begin{align*}
 (\id-K_\lambda^-)\psi_\lambda^+
 &=e_\kappa+(G_\kappa^+-G_\kappa^-)*(F_v\psi_\lambda^+)
   =\Gamma(\lambda)e_\kappa,\\
 (\id-K_\lambda^-)(m_\lambda^+-m_\lambda^-)
 &=(G_\kappa^+-G_\kappa^-)*(v+F_vm_\lambda^+)
   =b(\lambda)e_\kappa.
\end{align*}
By Theorem~\ref{thm:fredholm} and \eqref{eq:psi-int},
\((\id-K_\lambda^-)^{-1}e_\kappa=\psi_\lambda^-\).
Applying this identity proves \eqref{eq:Gamma} and the first identity
in \eqref{eq:jumps}. The second follows from \eqref{def:phi}, since
\(\phi_\lambda^+-\phi_\lambda^-=(\lambda/\kappa)(m_\lambda^+-m_\lambda^-)\).

To prove \eqref{eq:duality}, we use two identities. First, for
\(g_1,g_2\in L^1\cap L^2\), the kernel formula and Cauchy--Schwarz give
\[
 \int_\R |G_\kappa^+(x-y)g_1(y)|\,dy
 \le \|g_1\|_{L^1}+\|\widetilde G_\kappa\|_{L^2}\|g_1\|_{L^2}.
\]
Since \(g_2\in L^1\), Fubini's theorem applies. Using
\(G_\kappa^-(x)=\overline{G_\kappa^+(-x)}\), we obtain
\begin{equation}\label{eq:adjointG}
 \langle G_\kappa^+*g_1,g_2\rangle
 =\langle g_1,G_\kappa^-*g_2\rangle.
\end{equation}
Second, for \(f_1,f_2\in L^\infty\), the definition of \(F_v\)
and the fact that \(\Pi\) is an orthogonal projection imply
\begin{equation}\label{eq:symmetryF}
\begin{aligned}
 \langle f_1,F_v f_2\rangle
 &=\int_\R(v+\bar v)f_1\overline{f_2}\,dx
   +\langle\Pi(\bar v f_1),\Pi(\bar v f_2)\rangle
 =\langle F_v f_1,f_2\rangle.
\end{aligned}
\end{equation}

By \eqref{eq:psi-int}, \(\psi_\lambda^--e_\kappa
=G_\kappa^-*(F_v\psi_\lambda^-)\). Using \eqref{eq:adjointG},
then \eqref{eq:m-int} and \eqref{eq:symmetryF}, we find
\begin{align*}
 \langle v+F_vm_\lambda^+,\psi_\lambda^--e_\kappa\rangle
 &=\langle G_\kappa^+*(v+F_vm_\lambda^+),F_v\psi_\lambda^-\rangle
 =\langle m_\lambda^+,F_v\psi_\lambda^-\rangle
  =\langle F_vm_\lambda^+,\psi_\lambda^-\rangle.
\end{align*}
Expanding the left-hand side and cancelling the common term gives
\(\langle v,\psi_\lambda^-\rangle
=\langle v+F_vm_\lambda^+,e_\kappa\rangle=b(\lambda)/i\)
by \eqref{def:scatter}. This proves \eqref{eq:duality}.

Finally, \(\langle e_\kappa,g\rangle=\overline{\widehat g(\kappa)}\).
Taking the imaginary part in \eqref{eq:psi-int} after pairing with
\(F_v\psi_\lambda^+\), and using \eqref{eq:realF} and
\eqref{eq:imaginary}, we obtain
\[
 0=-\operatorname{Im}\widehat{F_v\psi_\lambda^+}(\kappa)
    +\tfrac12\bigl|\widehat{F_v\psi_\lambda^+}(\kappa)\bigr|^2
  =\tfrac12\bigl(|\Gamma(\lambda)|^2-1\bigr),
\]
where the last equality follows from \eqref{def:scatter}.
Similarly, \(\langle m_\lambda^+,F_vm_\lambda^+\rangle\) is real
by \eqref{eq:symmetryF}. Applying \eqref{eq:imaginary} to
\(m_\lambda^+=G_\kappa^+*(v+F_vm_\lambda^+)\), we have
\[
 \operatorname{Im}\langle m_\lambda^+,v\rangle
 =\operatorname{Im}\langle m_\lambda^+,v+F_vm_\lambda^+\rangle
 =\tfrac12|b(\lambda)|^2
\]
by \eqref{def:scatter}. This proves \eqref{eq:scatter-moduli}.
\end{proof}

\section{Time evolution}\label{sec:time}

Let \(I\) be an interval and \(0\in I\). Suppose that \(u(t,x)=1+v(t,x)\)
solves \eqref{eq:PDE} on $I\times \R$, with
\begin{equation}\label{ass:time}
 v\in C(I;H^3_+\cap H_s^2),\qquad s>\frac12.
\end{equation}
For each \(t\in I\), define
\begin{equation}\label{eq:Bdef}
\begin{aligned}
 \B_{u(t)}
 & :=\T_{u(t)}\T_{\partial_x\overline u(t)}-\T_{\partial_x u(t)}\T_{\overline u(t)}
   +i(\T_{u(t)}\T_{\overline u(t)})^2
   \colon L^2_+\longrightarrow L^2_+,\\
 \widetilde{\B}_{u(t)}
 & :=\B_{u(t)}-i\Lax_{u(t)}^2=i\partial_x^2+2\T_{u(t)}\partial_x \T_{\overline u(t)}
   \colon H^2_+\longrightarrow L^2_+.
\end{aligned}
\end{equation}
Since \(\T_{\overline u}f=\Pi(\overline u f)\), 
$u=1+v$ and $v(t)\in L^2_+$, we have
\[
 \widetilde{\B}_{u(t)} f
 =i\partial_x^2 f+2u(t)\,\partial_x\Pi(\overline u(t) f),
 \qquad f\in H^2_+.
\]
The  Lax equation for \eqref{eq:PDE} takes the form \cite{GerardLenzmann2024}
\begin{equation}\label{eq:Lax}
 \partial_t\Lax_{u(t)}=[\B_{u(t)},\Lax_{u(t)}].
\end{equation}

\begin{lemma}\label{lem:vt}
Let \(I\) be an interval containing \(0\). Suppose that \(u=1+v\)
solves \eqref{eq:PDE} in distributions on \(I\times\R\), with
\[
 v\in C(I;H^3_+\cap H_s^2),\qquad
 s>\tfrac12,\qquad 0<r<\min\{s-\tfrac12,\tfrac12\}.
\]
Then
\[
 v\in C^1(I;H^1_+\cap L_r^1\cap L_r^2).
\]
In particular, \(\partial_t v\in C(I;L^\infty\cap L_r^1\cap L_r^2)\).
\end{lemma}

\begin{proof}
 Since
\(|u|^2=1+v+\bar v+|v|^2\), \(\Pi v=v\), and \(\Pi\bar v=0\),
equation \eqref{eq:PDE} becomes
\begin{equation}\label{eq:vt}
 \partial_t v
 =i\partial_x^2v+2(1+v)\partial_xv
  +2(1+v)\Pi\partial_x(|v|^2).
\end{equation}
By \(v\in C(I;H^3_+)\), we have \(\partial_x^2v\in C(I;H^1_+)\).
Since \(H^3(\R)\) is an algebra and \(\Pi\) is bounded on \(H^2\),
both \(\partial_xv\) and \(\Pi\partial_x(|v|^2)\) belong to
\(C(I;H^2_+)\). Multiplication by \(1+v\) preserves \(H^2_+\).
Thus the right-hand side of \eqref{eq:vt} is continuous in \(H^1_+\).

We next estimate the first two terms in the right hand side of \eqref{eq:vt} in
\(L_r^1\cap L_r^2\). For \(\rho\in\{s,1\}\), the assumption on \(r\)
implies \(\rho-r>1/2\), so \(\langle x\rangle^{r-\rho}\in L^2\).
By Cauchy--Schwarz and \(\langle x\rangle^r\le\langle x\rangle^\rho\),
\begin{equation}\label{eq:vt-weight-embedding}
 \|g\|_{L_r^1}
 \le \|\langle x\rangle^{r-\rho}\|_{L^2}\|g\|_{L_\rho^2},
 \qquad
 \|g\|_{L_r^2}\le\|g\|_{L_\rho^2}.
\end{equation}
Since \(\partial_xv,\partial_x^2v\in C(I;L_s^2)\) and
\(1+v\in C(I;L^\infty)\), taking \(\rho=s\) in
\eqref{eq:vt-weight-embedding} yields
\[
 \partial_x^2v,\quad (1+v)\partial_xv
 \in C(I;L_r^1\cap L_r^2).
\]
For the last term of \eqref{eq:vt}, the same estimate with \(\rho=1\)
reduces the problem to proving
\(\Pi\partial_x(|v|^2)\in C(I;L_1^2)\).

Set \(g=\partial_x(|v|^2)\). We first prove the weighted estimate
for \(g\), before applying \(\Pi\). By the product rule,
\[
 \partial_x(\langle x\rangle^{1/2}v)
 =\frac{x}{2\langle x\rangle^{3/2}}v
  +\langle x\rangle^{1/2}\partial_xv.
\]
Since \(s>1/2\) and \(v,\partial_xv\in C(I;L_s^2)\), it follows
that \(\langle x\rangle^{1/2}v\in C(I;H^1)\) and
\(\langle x\rangle^{1/2}\partial_xv\in C(I;L^2)\).
Using \(H^1(\R)\hookrightarrow L^\infty(\R)\) on the first factor,
we obtain
\begin{equation}\label{eq:vt-weighted-product}
 \langle x\rangle g
 =2\operatorname{Re}\!\left[
   (\langle x\rangle^{1/2}\bar v)
   (\langle x\rangle^{1/2}\partial_xv)\right]
 \in C(I;L^2).
\end{equation}

We now pass this estimate from \(g\) to \(\Pi g\). By
\eqref{eq:vt-weighted-product}, \(g,xg\in C(I;L^2)\), so
\(\widehat g\in H^1(\R)\) at each time. Also, \(g\in L^1\) by
Cauchy--Schwarz. Since \(v\in H^1(\R)\subset C_0(\R)\),
\[
 \widehat g(0)
 =\int_\R\partial_x(|v|^2)\,dx
 =\lim_{R\to\infty}\bigl(|v(R)|^2-|v(-R)|^2\bigr)=0.
\]
The boundary term at \(\xi=0\) therefore vanishes when we
differentiate \(\widehat{\Pi g}\). In distributions,
\[
 \widehat{x\Pi g}
 =i\partial_\xi\bigl(\mathbf1_{(0,\infty)}\widehat g\bigr)
 =\mathbf1_{(0,\infty)}\,i\partial_\xi\widehat g
 =\widehat{\Pi(xg)}.
\]
Thus \(x\Pi g=\Pi(xg)\). The \(L^2\) boundedness of \(\Pi\) now
implies \(\Pi g,x\Pi g\in C(I;L^2)\), hence
\(\Pi g\in C(I;L_1^2)\). By \eqref{eq:vt-weight-embedding} with
\(\rho=1\), we conclude that \((1+v)\Pi g\in C(I;L_r^1\cap L_r^2)\).

Finally, \(v\) and all three terms on the right-hand side of
\eqref{eq:vt} are continuous in \(H^1_+\cap L_r^1\cap L_r^2\).
We may therefore integrate \eqref{eq:vt} in time in this space.
The fundamental theorem of calculus proves the \(C^1\) assertion.
The claim for \(\partial_t v\) follows from
\(H^1(\R)\hookrightarrow L^\infty(\R)\).
\end{proof}

By Lemma~\ref{lem:vt}, \(v\in C^1(I;H^1_+)\). The unitary
propagator \(\mathbf W(t)\) in \cite[Sec.~4.2]{Sun2026} satisfies
\[
 \partial_t\mathbf W(t)=\B_{u(t)}\mathbf W(t),\qquad
 \mathbf W(0)=\id,\qquad \mathbf W(t)H^1_+=H^1_+.
\]
For \(h\in H^1_+\), formula \eqref{eq:Lax} implies
\[
 \partial_t\bigl(\mathbf W(t)^*\Lax_{u(t)}\mathbf W(t)h\bigr)
 =\mathbf W(t)^*
   \bigl(\partial_t\Lax_{u(t)}-[\B_{u(t)},\Lax_{u(t)}]\bigr)
   \mathbf W(t)h=0.
\]
Thus we obtain
\(\Lax_{u(t)}=\mathbf W(t)\Lax_{u(0)}\mathbf W(t)^*\).
Thus \(\sigma_{\pp}(\Lax_{u(t)})=\sigma_{\pp}(\Lax_{u(0)})\)
for every \(t\in I\). We may therefore fix
\begin{equation}\label{ass:regular-time}
 \lambda\in(-1,\infty)\setminus\sigma_{\pp}(\Lax_{u(0)})
\end{equation}
throughout the time interval \(I\).

\begin{lemma}\label{lem:time-jost}
Let \(I\) be an interval containing \(0\). Suppose that \(u=1+v\)
solves \eqref{eq:PDE} in distributions on \(I\times\R\), with
\[
 v\in C(I;H^3_+\cap H_s^2),\qquad
 s>\tfrac12,\qquad 0<r<\min\{s-\tfrac12,\tfrac12\}.
\]
Fix \(\lambda\in(-1,\infty)\setminus\sigma_{\pp}(\Lax_{u(0)})\).
Then the Jost solutions defined by \eqref{eq:psi-int},
\eqref{eq:m-int}, and \eqref{def:phi} satisfy
\[
 \psi^\pm_\lambda,\ m^\pm_\lambda,\ \phi^\pm_\lambda
 \in C^1(I;C_b(\R)).
\]
For each \(t\in I\),
\begin{equation}\label{eq:jost-time-incoming}
\begin{split}
&
      \lim_{x\to -\infty} \partial_t\psi^+_\lambda(t,x)= 0, \quad \lim_{x\to -\infty} \partial_t m^+_\lambda(t,x)=0, 
      \quad
      \lim_{x\to -\infty} \partial_t\phi^+_\lambda(t,x)=0,
      \\
      &
       \lim_{x\to +\infty} \partial_t\psi^-_\lambda(t,x)= 0, \quad \lim_{x\to +\infty} \partial_t m^-_\lambda(t,x)=0, 
\quad
\lim_{x\to +\infty} \partial_t\phi^-_\lambda(t,x)=0.
\end{split}
\end{equation}
\end{lemma}

\begin{proof}
Set \(\kappa=\lambda+1\) and \(\delta v=v(t+\tau)-v(t)\).
By Lemma~\ref{lem:vt},
\(\delta v/\tau\to\partial_t v\) in \(H^1\cap L_r^1\cap L_r^2\).
Expanding \(F_{v+\delta v}\) at \(v=v(t)\), we find
\begin{equation}\label{Fv+delta_v-Fv}
\begin{aligned}
 (F_{v+\delta v}-F_v)f
 &=(\delta v+\overline{\delta v})f
   +\delta v\,\Pi(\bar v f)+v\Pi(\overline{\delta v}f)
   +\delta v\,\Pi(\overline{\delta v}f).
\end{aligned}
\end{equation}
By Cauchy--Schwarz and the \(L^2\) bound for \(\Pi\), the last
term satisfies
\[
 \|\delta v\,\Pi(\overline{\delta v}f)\|_{L^1\cap L^2}
 \le (\|\delta v\|_{L^2}+\|\delta v\|_{L^\infty})
      \|\delta v\|_{L_r^2}\|f\|_{L_{-r}^\infty}
 =O(\tau^2)\|f\|_{L_{-r}^\infty}.
\]
For the first three
terms, use \(\|vf\|_{L^p}\le\|v\|_{L_r^p}\|f\|_{L_{-r}^\infty}\)
for \(p=1,2\) and the same product estimate. Dividing
\eqref{Fv+delta_v-Fv} by \(\tau\), we obtain, in operator norm,
\begin{equation}\label{eq:dotF}
 (\partial_tF_v)f
 =(\partial_t v+\overline{\partial_t v})f
  +(\partial_t v)\Pi(\bar v f)
  +v\Pi(\overline{\partial_t v}f).
\end{equation}
The same estimates show that \(\partial_tF_v\) is continuous,
since \(v\) and \(\partial_t v\) are continuous in
\(H^1\cap L_r^1\cap L_r^2\). Hence
\(F_v\in C^1(I;\mathcal B(L_{-r}^\infty,L^1\cap L^2))\).

Next, consider \(K_\lambda^+\). Since convolution with \(G_\kappa^+\)
maps \(L^1\cap L^2\) boundedly into \(C_b\subset L_{-r}^\infty\),
we have \(K_\lambda^+\in C^1(I;\mathcal B(L_{-r}^\infty))\).
By \eqref{ass:regular-time} and Theorem~\ref{thm:fredholm},
\(\id-K_\lambda^+(t)\) is invertible for every \(t\in I\).
Its inverse is continuous by the Neumann series. Using
\begin{equation}\label{eq:inverse-diff}
\begin{aligned}
 &(\id-K_\lambda^+(t+\tau))^{-1}-(\id-K_\lambda^+(t))^{-1}
 =(\id-K_\lambda^+(t+\tau))^{-1}
   \bigl(K_\lambda^+(t+\tau)-K_\lambda^+(t)\bigr)
   (\id-K_\lambda^+(t))^{-1},
\end{aligned}
\end{equation}
we divide by \(\tau\) and let \(\tau\to0\). The derivative is
\((\id-K_\lambda^+)^{-1}(\partial_tK_\lambda^+)
(\id-K_\lambda^+)^{-1}\), which is continuous in operator norm.
The same argument applies to \(K_\lambda^-\).

By \eqref{eq:psi-int} and \eqref{eq:m-int},
\[
 \psi^\pm_\lambda=(\id-K_\lambda^\pm)^{-1}e_\kappa,\qquad
 m^\pm_\lambda=(\id-K_\lambda^\pm)^{-1}(G_\kappa^\pm*v).
\]
Since \(v\in C^1(I;L^1\cap L^2)\), both Jost solutions belong to
\(C^1(I;L_{-r}^\infty)\). The product rule now shows that
\(F_v\psi^\pm_\lambda\) and \(v+F_vm^\pm_\lambda\) belong to
\(C^1(I;L^1\cap L^2)\). Convolution with \(G_\kappa^\pm\) is
bounded into \(C_b\), so we may differentiate the integral equations
in \(C_b\):
\begin{align}
 \partial_t\psi^\pm_\lambda
 &=G_\kappa^\pm*
   \bigl((\partial_tF_v)\psi^\pm_\lambda
         +F_v\partial_t\psi^\pm_\lambda\bigr),
 \label{eq:psi-time-int}\\
 \partial_t m^\pm_\lambda
 &=G_\kappa^\pm*
   \bigl(\partial_t v+(\partial_tF_v)m^\pm_\lambda
         +F_v\partial_t m^\pm_\lambda\bigr).
 \label{eq:m-time-int}
\end{align}
Both quantities in the bracket in \eqref{eq:psi-time-int} and \eqref{eq:m-time-int} lie in \(L^1\cap L^2\).  By
Lemma~\ref{LimGkpmcvgCor}, the two convolutions tend to zero as
\(x\to\mp\infty\). Finally, \eqref{def:phi} gives
\(\partial_t\phi^\pm_\lambda=(\lambda/\kappa)\partial_t m^\pm_\lambda\).
This proves \eqref{eq:jost-time-incoming}.
\end{proof}

\begin{lemma}\label{lem:spatial}
Let \(I\) be an interval containing \(0\). Suppose that \(u=1+v\)
solves \eqref{eq:PDE} in distributions on \(I\times\R\), with
\[
 v\in C(I;H^3_+\cap H_s^2),\qquad
 s>\tfrac12,\qquad 0<r<\min\{s-\tfrac12,\tfrac12\}.
\]
Fix \(\lambda\in(-1,\infty)\setminus\sigma_{\pp}(\Lax_{u(0)})\)
and set \(\kappa=\lambda+1\). For each \(t\in I\), let
\(\psi^\pm_\lambda(t)\) and \(m^\pm_\lambda(t)\) be the Jost
solutions for \(u(t)\) defined by \eqref{eq:psi-int} and
\eqref{eq:m-int}, respectively. 
Then for each \(t\in I\), we have
\begin{equation}\label{eq:remainder-H1}
\begin{aligned}
 \widetilde{\B}_{u(t)}\psi^\pm_\lambda(t)
   +i(\lambda^2-1)\psi^\pm_\lambda(t)&\in H^1(\R),\\
 \widetilde{\B}_{u(t)}m^\pm_\lambda(t)
   +i(\lambda^2-1)m^\pm_\lambda(t)&\in H^1(\R).
\end{aligned}
\end{equation}
In particular,
\[
 \lim_{|x|\to \infty}\bigl(\widetilde{\B}_u\psi^\pm_\lambda+i(\lambda^2-1)\psi^\pm_\lambda\bigr)(x)
 = 0.
\]
Moreover, \(\widetilde{\B}_u\psi^\pm_\lambda,\widetilde{\B}_u m^\pm_\lambda
\in C_b\subset L_{-r}^\infty\), and
\[
 \lim_{x\to -\infty}(\widetilde{\B}_u m^+_\lambda)(x)=0,
 \qquad \lim_{x\to +\infty}(\widetilde{\B}_u m^-_\lambda)(x)=0.
\]
\end{lemma}

\begin{proof}
Fix \(t\in I\). We first  estimate
the derivatives of the Jost solutions. By
\eqref{eq:psi-spec} and \eqref{eq:m-spec},
\begin{equation}\label{eq:d_jost}
\begin{aligned}
 (\partial_x-i\kappa)\psi^\pm_\lambda(t)
 &=i\Pi\bigl(F_{v(t)}\psi^\pm_\lambda(t)\bigr),
 \quad
 (\partial_x-i\kappa)m^\pm_\lambda(t)
 =i\Pi\bigl(v(t)+F_{v(t)}m^\pm_\lambda(t)\bigr).
\end{aligned}
\end{equation}
The right-hand sides belong to \(L^2\) by \eqref{est:F2} and the
\(L^2\) bound for \(\Pi\). Since
\(\psi^\pm_\lambda(t),m^\pm_\lambda(t)\in C_b(\R)\), it follows
from \eqref{eq:d_jost} that both functions belong to
\(H^1_{\mathrm{loc}}(\R)\).

We next show that the products with \(v(t)\) and \(\overline{v(t)}\)
belong to \(H^1\). For example, \(v(t)\psi^\pm_\lambda(t)\in L^2\),
and  \eqref{eq:d_jost} gives
\[
 \partial_x\bigl(v(t)\psi^\pm_\lambda(t)\bigr)
 =\bigl(\partial_xv(t)+i\kappa v(t)\bigr)\psi^\pm_\lambda(t)
  +iv(t)\Pi\bigl(F_{v(t)}\psi^\pm_\lambda(t)\bigr)\in L^2.
\]
Here the first term is in \(L^2\) because
\(\partial_xv(t),v(t)\in L^2\) and \(\psi^\pm_\lambda(t)\in L^\infty\).
For the second term, use \(v(t)\in L^\infty\) and \eqref{eq:d_jost}.
The same calculation applies to
\(\overline{v(t)}\psi^\pm_\lambda(t)\),
\(v(t)m^\pm_\lambda(t)\), and \(\overline{v(t)}m^\pm_\lambda(t)\).
Since \(\Pi\) is bounded on \(H^1\) and \(H^1(\R)\) is an algebra,
the definition of \(F_{v(t)}\) now implies
\[
 F_{v(t)}\psi^\pm_\lambda(t),\qquad
 v(t)+F_{v(t)}m^\pm_\lambda(t)\in H^1(\R).
\]

We then estimate the second derivatives.
First, \eqref{eq:d_jost} and \(H^1(\R)\hookrightarrow L^\infty(\R)\)
imply \(\partial_x\psi^\pm_\lambda(t),\partial_xm^\pm_\lambda(t)
\in L^\infty\). Next, applying \(\partial_x+i\kappa\) to
\eqref{eq:d_jost}, we obtain
\begin{equation}\label{eq:f-derivatives}
\begin{aligned}
 (\partial_x^2+\kappa^2)\psi^\pm_\lambda(t)
 &=(i\partial_x-\kappa)\Pi\bigl(F_{v(t)}\psi^\pm_\lambda(t)\bigr)
 \in L^2,\\
 (\partial_x^2+\kappa^2)m^\pm_\lambda(t)
 &=(i\partial_x-\kappa)
   \Pi\bigl(v(t)+F_{v(t)}m^\pm_\lambda(t)\bigr)\in L^2.
\end{aligned}
\end{equation}
To use \eqref{eq:f-derivatives}, write
\[
\begin{aligned}
 \partial_x^2\bigl(v(t)\psi^\pm_\lambda(t)\bigr)
 &=\bigl(\partial_x^2v(t)-\kappa^2v(t)\bigr)\psi^\pm_\lambda(t)
   +2\partial_xv(t)\,\partial_x\psi^\pm_\lambda(t)
 +v(t)(\partial_x^2+\kappa^2)\psi^\pm_\lambda(t).
\end{aligned}
\]
The first two terms belong to \(L^2\) since
\(v(t)\in H^2\) and
\(\psi^\pm_\lambda(t),\partial_x\psi^\pm_\lambda(t)\in L^\infty\).
The last term belongs to \(L^2\) by \eqref{eq:f-derivatives} and
\(v(t)\in L^\infty\). Applying the same argument to the other three
products, and using the boundedness of \(\Pi\) on \(H^2\) and the
algebra property of \(H^2(\R)\), we obtain
\begin{equation}\label{eq:jost-spatial-products}
\begin{aligned}
 v(t)\psi^\pm_\lambda(t),\quad
 \overline{v(t)}\psi^\pm_\lambda(t),\quad
 v(t)m^\pm_\lambda(t),\quad
 \overline{v(t)}m^\pm_\lambda(t)&\in H^2(\R),\\
 F_{v(t)}\psi^\pm_\lambda(t),\quad
 v(t)+F_{v(t)}m^\pm_\lambda(t)&\in H^2(\R).
\end{aligned}
\end{equation}

Then we  identify the terms in \eqref{eq:remainder-H1}.
By Remark~\ref{rem:support}, \(\partial_x\Pi\) acts as \(\partial_x\)
on \(\psi^\pm_\lambda(t)\) and \(m^\pm_\lambda(t)\). Thus
\(u(t)=1+v(t)\) and \eqref{eq:Bdef} give, on these solutions,
\begin{equation}\label{eq:Btilde-extension}
 \widetilde{\B}_{u(t)}
 =i\partial_x^2+2u(t)\partial_x
  +2u(t)\Pi\partial_x\bigl(\overline{v(t)}\,\cdot\bigr).
\end{equation}
Using \(\lambda^2-1=\kappa^2-2\kappa\), we rewrite
\eqref{eq:Btilde-extension} as
\begin{equation}\label{eq:Btilde-remainder}
\begin{aligned}
 \widetilde{\B}_{u(t)}+i(\lambda^2-1)\id
 &=i(\partial_x^2+\kappa^2)+2u(t)(\partial_x-i\kappa)
 +2i\kappa v(t)
       +2u(t)\Pi\partial_x\bigl(\overline{v(t)}\,\cdot\bigr).
\end{aligned}
\end{equation}
By \eqref{eq:jost-spatial-products}, the right-hand sides of
\eqref{eq:d_jost} belong to \(H^2\), and those of
\eqref{eq:f-derivatives} belong to \(H^1\). 
Multiplication by \(u(t)\) preserves \(H^1\). Applying \eqref{eq:Btilde-remainder} to
each Jost solution and using \(\psi^\pm_\lambda(t)\)
and \(m^\pm_\lambda(t)\) proves \eqref{eq:remainder-H1}. 

Finally, \(H^1(\R)\subset C_0(\R)\), so both expressions in
\eqref{eq:remainder-H1} tend to zero as \(|x|\to\infty\).
Since \(\psi^\pm_\lambda(t),m^\pm_\lambda(t)\in C_b(\R)\), it follows
that \(\widetilde{\B}_{u(t)}\psi^\pm_\lambda(t)\) and
\(\widetilde{\B}_{u(t)}m^\pm_\lambda(t)\) also belong to \(C_b(\R)\).
By \eqref{eq:incoming}, \(m^\pm_\lambda(t,x)\to0\) as
\(x\to\mp\infty\). The second line of \eqref{eq:remainder-H1}
therefore implies
\(\bigl(\widetilde{\B}_{u(t)}m^\pm_\lambda(t)\bigr)(x)\to0\)
at the same end.
\end{proof}

\begin{theorem}\label{thm:time}
Let \(I\) be an interval containing \(0\). Suppose that \(u=1+v\)
solves \eqref{eq:PDE} in distributions on \(I\times\R\), with
\[
 v\in C(I;H^3_+\cap H_s^2),\qquad
 s>\tfrac12,\qquad 0<r<\min\{s-\tfrac12,\tfrac12\}.
\]
Fix \(\lambda\in(-1,\infty)\setminus\sigma_{\pp}(\Lax_{u(0)})\)
and set \(\kappa=\lambda+1\). For each \(t\in I\), let
\(\psi^\pm_\lambda(t)\), \(m^\pm_\lambda(t)\), and
\(\phi^\pm_\lambda(t)\) be the Jost solutions for \(u(t)\) defined
by \eqref{eq:psi-int}, \eqref{eq:m-int}, and \eqref{def:phi},
respectively. Then, for each \(t\in I\), the following identities
hold in \(C_b(\R)\):
\begin{align}
 \partial_t\psi^\pm_\lambda(t)
 &=\widetilde{\B}_{u(t)}\psi^\pm_\lambda(t)
   +i(\lambda^2-1)\psi^\pm_\lambda(t),
 \label{eq:time-psi}\\
 \partial_t m^\pm_\lambda(t)
 &=\widetilde{\B}_{u(t)}m^\pm_\lambda(t),\qquad
 \partial_t\phi^\pm_\lambda(t)
 =\widetilde{\B}_{u(t)}\phi^\pm_\lambda(t).
 \label{eq:time-inhom}
\end{align}
The scattering coefficients in \eqref{def:scatter} satisfy
\begin{equation}\label{eq:time-scatter}
\begin{aligned}
 \Gamma(\lambda,t)&=\Gamma(\lambda,0),\\
 b(\lambda,t)&=e^{-it(\lambda^2-1)}b(\lambda,0),\\
 \beta(\lambda,t)&=e^{-it(\lambda^2-1)}\beta(\lambda,0).
\end{aligned}
\end{equation}
\end{theorem}

\begin{proof}
 Since \(u(t)=1+v(t)\) and \(\Pi v(t)=v(t)\),
we have
\(\Pi(\overline{u(t)}v(t))=v(t)+\Pi(|v(t)|^2)\).
Using \eqref{eq:vt}, \eqref{eq:Bdef}, and
\(\Pi\overline{v(t)}=0\), we obtain
\begin{equation}\label{eq:vt-B}
\begin{aligned}
 \widetilde{\B}_{u(t)}v(t)
 &=i\partial_x^2v(t)
   +2u(t)\partial_x\bigl(v(t)+\Pi(|v(t)|^2)\bigr)
 =\partial_t v(t),\\
 \widetilde{\B}_{u(t)}1
 &=2u(t)\partial_x\Pi\overline{v(t)}=0.
\end{aligned}
\end{equation}

By Lemma~\ref{lem:time-jost} and \eqref{eq:dotF}, we may
differentiate \eqref{eq:psi-spec} and \eqref{eq:m-spec} in
distributions.  Using \(\partial_t\Lax_{u(t)}=[\widetilde{\B}_{u(t)},\Lax_{u(t)}]\),
\((\Lax_{u(t)}-\lambda)\psi^\pm_\lambda(t)=0\) and
\((\Lax_{u(t)}-\lambda)m^\pm_\lambda(t)=v(t)\), we find
\begin{equation}\label{eq:time-homogeneous-differences}
\begin{aligned}
 &(\Lax_{u(t)}-\lambda)
 \bigl(\partial_t\psi^\pm_\lambda(t)
       -\widetilde{\B}_{u(t)}\psi^\pm_\lambda(t)
       -i(\lambda^2-1)\psi^\pm_\lambda(t)\bigr)=0,\\
& (\Lax_{u(t)}-\lambda)
 \bigl(\partial_t m^\pm_\lambda(t)
       -\widetilde{\B}_{u(t)}m^\pm_\lambda(t)\bigr)
 =\partial_t v(t)-\widetilde{\B}_{u(t)}v(t)=0.
\end{aligned}
\end{equation}
By Lemma~\ref{lem:spatial},
\(\widetilde{\B}_{u(t)}\psi^\pm_\lambda(t)
+i(\lambda^2-1)\psi^\pm_\lambda(t)\) tends to zero at both ends,
and \(\widetilde{\B}_{u(t)}m^\pm_\lambda(t)\) tends to zero as
\(x\to\mp\infty\). By Lemma~\ref{lem:time-jost}, both time
derivatives also tend to zero as \(x\to\mp\infty\).
Thus the two functions in brackets in
\eqref{eq:time-homogeneous-differences} belong to
\(C_b(\R)\subset L_{-r}^\infty\) and have zero boundary.
Theorem~\ref{thm:equiv} implies that both vanish. This proves
\eqref{eq:time-psi} and the equation for \(m^\pm_\lambda(t)\).
Since \(\phi^\pm_\lambda(t)=-1/\kappa+(\lambda/\kappa)m^\pm_\lambda(t)\)
by \eqref{def:phi}, the equation for \(\phi^\pm_\lambda(t)\)
follows from \(\widetilde{\B}_{u(t)}1=0\).

It remains to determine the scattering coefficients. By
Lemmas~\ref{lem:vt} and \ref{lem:time-jost} and \eqref{eq:dotF},
the maps \(t\mapsto F_{v(t)}\psi^+_\lambda(t)\) and
\(t\mapsto v(t)+F_{v(t)}m^+_\lambda(t)\) are \(C^1\) in \(L^1\).
Thus we may differentiate the coefficients in \eqref{def:scatter}.
Apply \(\partial_t-\widetilde{\B}_{u(t)}\) to the jump relations
\eqref{eq:Gamma} and \eqref{eq:jumps}. Since
\(\widetilde{\B}_{u(t)}\) acts only on \(x\), the product rule and
\eqref{eq:time-psi}--\eqref{eq:time-inhom} give
\[
 \partial_t\Gamma(\lambda,t)\,\psi^-_\lambda(t)=0,\qquad
 \bigl(\partial_t b(\lambda,t)+i(\lambda^2-1)b(\lambda,t)\bigr)
 \psi^-_\lambda(t)=0.
\]
By \eqref{eq:incoming}, \(|\psi^-_\lambda(t,x)|\to1\) as
\(x\to+\infty\). Hence \(\partial_t\Gamma(\lambda,t)=0\) and
\(\partial_t b(\lambda,t)=-i(\lambda^2-1)b(\lambda,t)\).
Integrating from \(0\) to \(t\) and using
\(\beta(\lambda,t)=(\lambda/\kappa)b(\lambda,t)\) proves
\eqref{eq:time-scatter}.
\end{proof}

\begin{corollary}\label{cor:offcut}
Let \(I\) be an interval containing \(0\). Suppose that \(u=1+v\)
solves \eqref{eq:PDE} in distributions on \(I\times\R\), with
\(v\in C(I;H^3_+\cap H_s^2)\) and \(s>\tfrac12\).
Fix \(\gamma\in\rho(\Lax_{u(0)})\). For \(t\in I\), set
\[
 m_\gamma(t)=(\Lax_{u(t)}-\gamma)^{-1}v(t),\qquad
 \phi_\gamma(t)=-\frac{1}{\gamma+1}
                +\frac{\gamma}{\gamma+1}m_\gamma(t).
\]
Then \((\Lax_{u(t)}-\gamma)\phi_\gamma(t)=u(t)\) in distributions.
Moreover,
\[
 \partial_t m_\gamma(t)=\widetilde{\B}_{u(t)}m_\gamma(t),\qquad
 \partial_t\phi_\gamma(t)=\widetilde{\B}_{u(t)}\phi_\gamma(t).
\]
\end{corollary}

\begin{proof}
By unitary equivalence, \(\gamma\in\rho(\Lax_{u(t)})\) for every
\(t\in I\). Also, \(\gamma\ne-1\), since
\(\sigma_{\mathrm{ess}}(\Lax_{u(0)})=[-1,\infty)\).
Thus both \(m_\gamma(t)\) and \(\phi_\gamma(t)\) are well defined.

We first differentiate the resolvent equation. By Lemma~\ref{lem:vt}
and \(H^1(\R)\hookrightarrow L^\infty(\R)\), the map
\(t\mapsto\T_{u(t)}\T_{\overline{u(t)}}\) is \(C^1\) in
\(\mathcal B(L^2_+)\). Hence \(t\mapsto\Lax_{u(t)}-\gamma\) is
\(C^1\) in \(\mathcal B(H^1_+,L^2_+)\). The inverse identity used
in \eqref{eq:inverse-diff} shows that
\(t\mapsto(\Lax_{u(t)}-\gamma)^{-1}\) is \(C^1\) in
\(\mathcal B(L^2_+,H^1_+)\). Thus \(m_\gamma\in C^1(I;H^1_+)\),
and differentiating \((\Lax_{u(t)}-\gamma)m_\gamma(t)=v(t)\) gives
\begin{equation}\label{eq:offcut-differentiated}
 (\Lax_{u(t)}-\gamma)\partial_t m_\gamma(t)
 =\partial_t v(t)-(\partial_t\Lax_{u(t)})m_\gamma(t).
\end{equation}

To apply the Lax identity to \(m_\gamma(t)\), we use 
\[
 Dm_\gamma(t)=v(t)+\gamma m_\gamma(t)
              +\T_{u(t)}\T_{\overline{u(t)}}m_\gamma(t).
\]
Since \(v(t)\in H^3_+\), the Toeplitz product preserves \(H^1_+\)
and \(H^2_+\). Starting with \(m_\gamma(t)\in H^1_+\), the
right-hand side belongs to \(H^1_+\), so \(m_\gamma(t)\in H^2_+\).
Applying the same identity once more gives \(m_\gamma(t)\in H^3_+\).
In particular, \(\widetilde{\B}_{u(t)}m_\gamma(t)\in H^1_+\).
Using \eqref{eq:offcut-differentiated}, \eqref{eq:vt-B}, and the
Lax identity on \(H^3_+\), we obtain
\[
\begin{aligned}
 (\Lax_{u(t)}-\gamma)\partial_t m_\gamma(t)
 &=\widetilde{\B}_{u(t)}(\Lax_{u(t)}-\gamma)m_\gamma(t)
   -[\widetilde{\B}_{u(t)},\Lax_{u(t)}]m_\gamma(t)\\
 &=(\Lax_{u(t)}-\gamma)\widetilde{\B}_{u(t)}m_\gamma(t).
\end{aligned}
\]
Both time and spatial derivatives here lie in the domain \(H^1_+\)
of \(\Lax_{u(t)}\). Injectivity of \(\Lax_{u(t)}-\gamma\) therefore
implies \(\partial_t m_\gamma(t)=\widetilde{\B}_{u(t)}m_\gamma(t)\).

Finally, \eqref{def:extendedL} and \eqref{eq:vt-B} imply
\(\Lax_{u(t)}1=-u(t)\) and \(\widetilde{\B}_{u(t)}1=0\).
Using the definition of \(\phi_\gamma(t)\) and \(u(t)=1+v(t)\),
we conclude that
\[
\begin{aligned}
 (\Lax_{u(t)}-\gamma)\phi_\gamma(t)
 =\frac{u(t)+\gamma+\gamma v(t)}{\gamma+1}=u(t),\\
 \partial_t\phi_\gamma(t)
 =\frac{\gamma}{\gamma+1}\widetilde{\B}_{u(t)}m_\gamma(t)
 =\widetilde{\B}_{u(t)}\phi_\gamma(t).
\end{aligned}
\]
\end{proof}

\section{Explicit formulas for Jost solutions with nonzero background}

Let \(I\) be an interval and \(0\in I\). For any integer \(j\ge1\),  we define the
Hardy--Zhidkov space in \eqref{def:Hardy--Zhidkov}
\[
 \mathcal Z^j_+
 =\{u\in L^\infty:\partial_xu\in H^{j-1}_+\},
 \qquad
 \|u\|_{\mathcal Z^j_+}
 =\|u\|_{L^\infty}+\|\partial_xu\|_{H^{j-1}}.
\]
In this section we first consider \eqref{eq:PDE} in the Hardy--Zhidkov space
\begin{equation}\label{ass:zhidkov-flow}
 \partial_tu=i\partial_x^2u+2u\Pi\partial_x(|u|^2),
 \qquad
 u\in C(I;\mathcal Z^3_+)\cap C^1(I;\mathcal Z^1_+),
 \qquad u_0=u(0,x).
\end{equation}
Both zero background  \(H^3_+\) and nonzero background \(1+H^3_+\)  are contained in \(\mathcal Z^3_+\).

\subsection{Explicit formulas for $L^2_+$ solutions}

Recall the Poisson integral \eqref{intro:eq:possion} in Sec. \ref{sec:introduction}.
For \(y>0\), let \(P_y\) be the Poisson kernel on \(\R\), defined by 
$
 P_y(x)=\frac{y}{\pi(x^2+y^2)}.
$
For \(z=x+iy\in\C_+\) and \(h\in L^2 + L^\infty\), define
\[
 \mathbf P_z h=(P_y*h)(x)
 =\frac{y}{\pi}\int_\R
   \frac{h(x')}{(x-x')^2+y^2}\,dx'.
\]
The Fourier transform of \(P_y\) is
$
 \widehat{P_y}(\xi)
 =e^{-y|\xi|}$ for $\xi\in\R.
$
Let \(h\in L^2_+\). Since \(e^{-y|\xi|}\in L^2\), we have
\(e^{-y|\xi|}\widehat h(\xi)\in L^1\).
Fourier inverse transform  gives
\begin{equation}\label{eq:jost-poisson}
\begin{aligned}
 \mathbf P_z h
 &=(P_y*h)(x)
 =\frac{1}{2\pi}\int_\R
       e^{ix\xi}e^{-y|\xi|}\widehat h(\xi)\,d\xi
 =\frac{1}{2\pi}\int_0^\infty e^{iz\xi}\widehat h(\xi)\,d\xi,
 \qquad z=x+iy.
\end{aligned}
\end{equation}
Applying Cauchy--Schwarz inequality and Plancherel formula, we obtain
\begin{equation}\label{|Pzh|_estimate}
     |\mathbf P_z h|
 \le \frac{\|\widehat h\|_{L^2}}{2\pi}
      \left(\int_0^\infty e^{-2y\xi}\,d\xi\right)^{1/2}
 =\frac{\|h\|_{L^2}}{\sqrt{4\pi y}}.
\end{equation}

Recall  the generator \(-i\G\) of the adjoint Lax-Beurling shift semigroup on \(L^2_+\) in \eqref{intro:def:G}
\[
 \Dom\G
 =\{w\in L^2_+:\widehat w|_{(0,\infty)}\in H^1(0,\infty)\},
 \qquad
 \widehat{\G w}(\xi)=i\partial_\xi\widehat w(\xi),
 \quad\forall \xi>0.
\]
For \(w\in\Dom\G\),
set
$
 \mathbf{I}_+ (w) : =\widehat w(0^+)=\lim_{\xi\downarrow0}\widehat w(\xi).
$
For \(z=x_0+iy\in\C_+\), we define the difference quotient
$
 \mathcal Q_z h(x):=\frac{h(x)-\mathbf P_z h}{x-z},$ for any
$h\in L^2 + L^\infty$ and  $x\in\R$.

For \(\varepsilon>0\), define the cutoff function as 
\begin{equation}\label{eq:explicit-cutoff}
 \chi_\varepsilon(x)
 :=\frac{1}{1-i\varepsilon x}
 =\int_0^\infty e^{-\eta}e^{i\varepsilon\eta x}\,d\eta.
\end{equation}
Direct computation yields
\[
 |\chi_\varepsilon(x)|
 =\frac{1}{\sqrt{1+\varepsilon^2x^2}}\le1,
 \qquad
 \lim_{\varepsilon\downarrow0}\chi_\varepsilon(x)=1,
\]
\begin{equation}\label{eq:explicit-cutoff-norms}
\begin{aligned}
 \|\chi_\varepsilon\|_{L^\infty}\le1, 
 \quad
 \|\chi_\varepsilon\|_{L^2}^2=\frac{\pi}{\varepsilon},
 \quad
\|\partial_x\chi_\varepsilon\|_{L^\infty}=\varepsilon,
\quad
 \|\partial_x\chi_\varepsilon\|_{L^2}
 =\sqrt{\frac{\pi}{2}}\,\varepsilon^{1/2},
 \quad
 \|\partial_x^2\chi_\varepsilon\|_{L^2}
 =\sqrt{\frac{3\pi}{2}}\,\varepsilon^{3/2}.
\end{aligned}
\end{equation}

\begin{lemma}\label{lem:jost-poisson-resolvent}
Let \(z=x+iy\in\C_+\). For \(h\in L^2_+\), we have
\begin{equation}\label{eq:jost-free-resolvent}
 (\G-z)^{-1}h=\mathcal Q_z h,\qquad
 \mathbf P_z h=\frac{1}{2\pi i}\mathbf{I}_+(\G-z)^{-1}h,\qquad
 \|(\G-z)^{-1}\|_{L^2_+\to L^2_+}\le y^{-1}.
\end{equation}
For \(f\in L^\infty_+\), we have
\begin{equation}\label{eq:jost-quotient-bound}
 \mathcal Q_z f\in L^2_+,\qquad
 \|\mathcal Q_z f\|_{L^2}\le 2\sqrt{\pi/y}\,\|f\|_{L^\infty}.
\end{equation}
\end{lemma}

\begin{proof}
For \(w\in\Dom\G\), the equation \((\G-z)w=h\) gives 
$
 i\partial_\xi\bigl(e^{iz\xi}\widehat w(\xi)\bigr)
 =e^{iz\xi}\widehat h(\xi)$, for $
 \xi>0.
$
Since \(\widehat w\in H^1(0,\infty)\subset L^\infty(0,\infty)\),
we integrate from \(\xi\) to \(\infty\) and obtain
\begin{equation}\label{eq:G-resolvent-Fourier}
 \widehat w(\xi)
 =i e^{-iz\xi}\int_\xi^\infty e^{iz\eta}\widehat h(\eta)\,d\eta
 =i\int_0^\infty e^{iz\eta}\widehat h(\xi+\eta)\,d\eta,
 \qquad \xi>0.
\end{equation}

Conversely, define \(\widehat w\) by \eqref{eq:G-resolvent-Fourier}
for \(\xi>0\) and set \(\widehat w(\xi)=0\) for \(\xi<0\).
Minkowski's inequality yields
\begin{equation}\label{hat_w_le_y-1}
     \|\widehat w\|_{L^2(0,\infty)}
 \le\int_0^\infty e^{-y\eta}
       \|\widehat h(\cdot+\eta)\|_{L^2(0,\infty)}\,d\eta
 \le y^{-1}\|\widehat h\|_{L^2(0,\infty)}.
\end{equation}
By H\"{o}lder inequality,  we have
$
\int_\xi^\infty |e^{iz(\eta-\xi)} \hat h(\eta)| d \eta 
\le \frac{1}{\sqrt{2y}} \|\hat h\|_{L^2(0,+\infty)}.
$
It follows that 
$
 \partial_\xi\widehat w=-iz\widehat w-i\widehat h
 \in L^2(0,\infty).
$
Thus \(w\in\Dom\G\) and \((\G-z)w=h\).
Formula \eqref{eq:G-resolvent-Fourier} determines \(w\) uniquely,
and Plancherel's identity and \eqref{hat_w_le_y-1} give
\[
 \|(\G-z)^{-1}\|_{L^2_+\to L^2_+}\le y^{-1}.
\]
Taking  \(\xi=0\), we obtain
$
 \mathbf{I}_+ (w)=i\int_0^\infty e^{iz\xi}\widehat h(\xi)\,d\xi
     =2\pi i\,\mathbf P_z h.
$
So we conclude that
\[
\mathbf P_z h=\frac{1}{2\pi i}\mathbf{I}_+(\G-z)^{-1}h.
\]

For \(h\in\Dom\G\), recall \cite[Lemma 2.44]{Sun2026}, we have 
$
 \G h=xh-\frac{i}{2\pi}\mathbf{I}_+h.
$
Apply this identity to 
\(w=(\G-z)^{-1}h\) with \(h\in L^2_+\). Since
\(\mathbf{I}_+ (w)=2\pi i\,\mathbf P_z h\), we obtain
\[
 (x-z)w=(\G-z)w+\frac{i}{2\pi}\mathbf{I}_+ (w)
       =h-\mathbf P_z h.
\]
Dividing by \(x-z\), we get \(w=\mathcal Q_z h\). This proves the first identity of 
\eqref{eq:jost-free-resolvent}.

Now let \(f\in L^\infty_+\). 
Computation yields 
$
|\mathbf P_z f|
\le 
\|f\|_{L^\infty} \int_\R \tfrac{y}{\pi ((x-x')^2+y^2)} dx'
\le
\|f\|_{L^\infty}.
$
 Hence
\[
 \|\mathcal Q_z f\|_{L^2}^2
 \le 4\|f\|_{L^\infty}^2\int_\R\frac{dx}{|x-z|^2}
 =\frac{4\pi}{y}\|f\|_{L^\infty}^2.
\]
Let \(f\in L^\infty_+\). 
By \eqref{eq:explicit-cutoff} and \eqref{eq:explicit-cutoff-norms}, we have 
 \(\chi_\varepsilon f\in L^2_+\).  Formula 
\eqref{eq:jost-free-resolvent} implies
\(\mathcal Q_z(\chi_\varepsilon f)\in L^2_+\).

Since \(|\chi_\varepsilon-1|\le2\) and \(\chi_\varepsilon\to1\)
pointwise, dominated convergence theorem gives
\[
 \lim_{\varepsilon\downarrow0}\left\|\frac{(\chi_\varepsilon-1)f}{x-z}\right\|_{L^2}
 =0,
 \qquad
 \bigl|\mathbf P_z(\chi_\varepsilon f)-\mathbf P_z f\bigr|
 \le\frac{y}{\pi}\int_\R
     \frac{|(\chi_\varepsilon-1)f|}{|x-z|^2}\,dx
 \longrightarrow0, \quad \varepsilon\downarrow0.
\]
 Hence
\[
 \|\mathcal Q_z(\chi_\varepsilon f)-\mathcal Q_z f\|_{L^2}
 \le
 \left\|\frac{(\chi_\varepsilon-1)f}{x-z}\right\|_{L^2}
 +\sqrt{\frac{\pi}{y}}\,
    \bigl|\mathbf P_z(\chi_\varepsilon f)-\mathbf P_z f\bigr|
 \longrightarrow0, 
 \qquad \varepsilon\downarrow0.
\]
Since \(L^2_+\) is closed in \(L^2\), we conclude that
\(\mathcal Q_z f\in L^2_+\).

\end{proof}

For \(u\) satisfying \eqref{ass:zhidkov-flow}, we use the  operators  $\Lax_u$, $\B_u$ and $\widetilde\B_u$ in \eqref{def:L} and \eqref{eq:Bdef}. Since
\(\partial_xu\in L^2_+\), the Fourier transform of \(u\) vanishes on
\((-\infty,0)\). Thus \(u\in L^\infty_+\) and \(\T_u h=uh\) on \(L^2_+\).
Let \(\mathbf{W}(t)\) be the unitary propagator of \cite[Sec.~4.2]{Sun2026}.
Set
\begin{equation}\label{eq:jost-propagator}
 \mathbf{A}_{u_0} : =\T_{u_0}\T_{\overline u_0},\qquad
 U(t) : =\mathbf{W}(t)e^{-it\Lax_{u_0}^2},\qquad
 \partial_t \mathbf{W}(t)=\B_{u(t)}\mathbf{W}(t),\qquad \mathbf W(0)=\id.
\end{equation}
By \cite[Sec.~4.2]{Sun2026}, \(U(t)\) is unitary on \(L^2_+\),
maps \(H^j_+\) onto \(H^j_+\) for \(j=1,2\), and satisfies
\begin{equation}\label{eq:jost-evolution}
 \begin{gathered}
 \partial_t U(t)h=\widetilde\B_{u(t)}U(t)h
 \quad\text{in }L^2_+,\qquad h\in H^2_+,\\
 \Lax_{u(t)}U(t)h=U(t)\Lax_{u_0}h,\qquad h\in H^1_+.
 \end{gathered}
\end{equation}
Set \(\mathcal D:=\Dom\G\cap H^2_+\). By
\cite[Theorem~4.12]{Sun2026}, we have
\begin{equation}\label{eq:jost-core-input}
 U(t)\mathcal D=\mathcal D,\qquad
 \G U(t)h=U(t)(\G+2t\Lax_{u_0})h,\qquad h\in\mathcal D.
\end{equation}

\begin{lemma}\label{lem:jost-closed-generator}
Fix \(t\in I\). Let \(S(t)=e^{it\partial_x^2}\) and set
\[
 \G_t=S(-t)\G S(t),\qquad
 H_t=\G_t-2t\mathbf{A}_{u_0},\qquad
 \Dom H_t=\Dom\G_t=S(-t)\Dom\G.
\]
Then
\begin{equation}\label{eq:jost-closed-generator}
 H_t=U(t)^*\G U(t),\qquad
 \Dom H_t=U(t)^*\Dom\G.
\end{equation}
For \(z=x+iy\in\C_+\), the inverse \(R_t(z)=(H_t-z)^{-1}\)
exists and satisfies
\begin{equation}\label{resolvant-U}
 (\G-z)^{-1}U(t)=U(t)R_t(z) : L^2_+ \to \Dom\G,\qquad
 \|R_t(z)\|_{L^2_+\to L^2_+}\le \frac1y.
\end{equation}
\end{lemma}

\begin{proof}
We first compare the  operators $H_t$ and $U(t)^*\G U(t)$ on
\(\mathcal D=\Dom\G\cap H^2_+\).
Let \(h\in\mathcal D\). Since \(\Dom\G\) requires
\(\widehat h\in H^1(0,\infty)\) and \(h\in H^2_+\), both
\(\partial_\xi\widehat h\) and \(\xi\widehat h\) belong to
\(L^2(0,\infty)\). Multiplication by \(e^{\mp it\xi^2}\)
preserves the \(H^2_+\) norm of \(h\), and
\(\partial_\xi(e^{\mp it\xi^2}\widehat h)
=e^{\mp it\xi^2}(\partial_\xi\widehat h\mp2it\xi\widehat h)\)
belongs to \(L^2(0,\infty)\). Thus \(S(\pm t)h\in\mathcal D\).
Using the definition of \(\G_t\), we obtain
\begin{equation}\label{hat_Gth}
 \widehat{\G_t h}(\xi)
 =e^{it\xi^2}i\partial_\xi
       \bigl(e^{-it\xi^2}\widehat h(\xi)\bigr)
 =i\partial_\xi\widehat h(\xi)+2t\xi\widehat h(\xi),
 \qquad \xi>0.
\end{equation}
It follows that \(\G_t h=\G h+2tDh\). Since
\(\Lax_{u_0}=D-\mathbf{A}_{u_0}\), we can use
\eqref{eq:jost-core-input} to write
\begin{equation}\label{Ht=U*GtU-D}
     H_t h=(\G+2t\Lax_{u_0})h=U(t)^*\G U(t)h,
 \qquad h\in\mathcal D.
\end{equation}

To extend \eqref{Ht=U*GtU-D} to the full domain, we use closedness
and approximation. By Plancherel's identity,
\(\|w\|_{L^2}^2+\|\G w\|_{L^2}^2
=(2\pi)^{-1}\|\widehat w\|_{H^1(0,\infty)}^2\).
Since \(H^1(0,\infty)\) is complete, \(\G\) is closed.
The operators \(\G_t\) and \(U(t)^*\G U(t)\) are closed by unitarity.
Since \(\mathbf{A}_{u_0}\) is bounded, \(H_t\) is also closed.

For \(w\in\Dom\G\), define \(w_n\in L^2_+\) by
\(\widehat w_n(\xi)=e^{-\xi/n}\widehat w(\xi)\) for \(\xi>0\).
Since \(\xi^2e^{-\xi/n}\) is bounded, \(w_n\in H^2_+\). Moreover,
\[
 \partial_\xi\widehat w_n
 =e^{-\xi/n}\partial_\xi\widehat w
  -\frac1n e^{-\xi/n}\widehat w
 \longrightarrow \partial_\xi\widehat w
 \quad\text{in }L^2(0,\infty),\quad n\to\infty.
\]
Here the first term converges by dominated convergence, and the
second has \(L^2\) norm at most \(n^{-1}\|\widehat w\|_{L^2}\).
We also have \(\widehat w_n\to\widehat w\) in \(L^2\).
Thus \(w_n\in\mathcal D\), \(w_n\to w\), and
\(\G w_n\to\G w\) in \(L^2_+\) as $n\to\infty$.

Let \(h\in U(t)^*\Dom\G\). Apply this approximation to \(w=U(t)h\)
and set \(h_n=U(t)^*w_n\). By \eqref{eq:jost-core-input},
\(U(t)\mathcal D=\mathcal D\), so \(h_n\in\mathcal D\).
By \eqref{Ht=U*GtU-D}, we have
\[
 h_n\longrightarrow h,\qquad
 H_t h_n=U(t)^*\G w_n\longrightarrow U(t)^*\G U(t)h.
\]
Closedness of \(H_t\) implies that \(h\in\Dom H_t\) and
\(H_t h=U(t)^*\G U(t)h\).

Conversely, let \(h\in\Dom H_t=S(-t)\Dom\G\). Here set
\(\mathfrak{w}=S(t)h\) and \(h_n=S(-t)\mathfrak{w}_n\). Then \(h_n\in\mathcal D\)
and \(h_n\to h\). Since \(\G \mathfrak{w}_n\to\G \mathfrak{w}\) and
\(\mathbf{A}_{u_0}\) is bounded, we obtain
\[
 U(t)^*\G U(t)h_n
 =H_t h_n
 =S(-t)\G \mathfrak{w}_n-2t\mathbf{A}_{u_0}h_n
 \longrightarrow H_t h.
\]
Closedness of \(U(t)^*\G U(t)\) implies that
\(h\in U(t)^*\Dom\G\). This proves \eqref{eq:jost-closed-generator}.

Finally, Lemma~\ref{lem:jost-poisson-resolvent} shows that
\(\G-z\) is invertible for \(z=x+iy\in\C_+\). Taking inverses
in \(H_t-z=U(t)^*(\G-z)U(t)\), we obtain
\[
 R_t(z)=U(t)^*(\G-z)^{-1}U(t),\qquad
 \|R_t(z)\|_{L^2_+\to L^2_+}
 =\|(\G-z)^{-1}\|_{L^2_+\to L^2_+}\le\frac1y.
\]
Multiplying the first identity on the left by \(U(t)\) proves
\eqref{resolvant-U}.
\end{proof}

\begin{lemma}\label{lem:jost-trace}
Fix \(t\in I\). For every \(h\in\Dom H_t\), we have
\begin{equation}\label{U(t)-0-frequency}
 \mathbf{I}_+U(t)h=\mathbf{I}_+h.
\end{equation}
Consequently, for \(h\in L^2_+\) and \(z=x+iy\in\C_+\),
\begin{equation}\label{eq:jost-propagated-eval}
 \mathbf P_z U(t)h=\frac{1}{2\pi i}\mathbf{I}_+R_t(z)h,
 \qquad
 \|\mathbf{I}_+R_t(z)\|_{L^2_+\to\C}\le\sqrt{\frac{\pi}{y}}.
\end{equation}
\end{lemma}

\begin{proof}
We first express \(\mathbf{I}_+h=\widehat h(0^+)\) as a limit.
The cutoff \(\chi_\varepsilon(x)=(1-i\varepsilon x)^{-1}\) in
\eqref{eq:explicit-cutoff} has Fourier transform
\(\widehat{\chi_\varepsilon}(\xi)
=(2\pi/\varepsilon)e^{-\xi/\varepsilon}\mathbf1_{(0,\infty)}(\xi)\).
By Plancherel's identity, it follows that
\begin{equation}\label{inner_h_chi_varepsilon}
     \langle h,\chi_\varepsilon\rangle
 =\frac1{\varepsilon}\int_0^\infty
      e^{-\xi/\varepsilon}\widehat h(\xi)\,d\xi
 =\int_0^\infty e^{-\eta}\widehat h(\varepsilon\eta)\,d\eta.
\end{equation}
If \(h\in\Dom\G\), then \(\widehat h\in H^1(0,\infty)\), so
\(\widehat h\) is bounded and has a right limit at zero.
If \(h\in\Dom H_t\), then \(S(t)h\in\Dom\G\) and
\(\widehat h(\xi)=e^{it\xi^2}\widehat{S(t)h}(\xi)\) for \(\xi>0\). Thus \(\widehat h\) has a right limit at zero.
By dominated convergence and \eqref{inner_h_chi_varepsilon}, we have 
\begin{equation}\label{I+h=lim}
     \lim_{\varepsilon\downarrow0}\langle h,\chi_\varepsilon\rangle
 =\widehat h(0^+)\int_0^\infty e^{-\eta}\,d\eta
 =\mathbf{I}_+h.
\end{equation}

We next prove that
\(\|(U(t)^*-\id)\chi_\varepsilon\|_{L^2}\to0\) as
\(\varepsilon\downarrow0\). Since \(u\in C(I;\mathcal Z^3_+)\),
we have \(u\in C(I;L^\infty)\) and
\(\partial_x u\in C(I;L^2_+)\). Thus
\(\Pi(\partial_x\bar u)=0\). Since \(\bar u\chi_\varepsilon\in H^1\) and 
 \(\partial_x\Pi=\Pi\partial_x\), we have
\[
 \partial_x\Pi(\bar u\chi_\varepsilon)
 =\Pi\bigl(\chi_\varepsilon\partial_x\bar u
            +\bar u\,\partial_x\chi_\varepsilon\bigr)
 =\Pi\bigl((\chi_\varepsilon-1)\partial_x\bar u
            +\bar u\,\partial_x\chi_\varepsilon\bigr).
\]
Using \eqref{eq:Bdef} and the \(L^2\) bound for \(\Pi\), we obtain
\begin{equation}\label{estimate_tildeBu_chi}
    \|\widetilde\B_u\chi_\varepsilon\|_{L^2}
 \le \|\partial_x^2\chi_\varepsilon\|_{L^2}
   +2\|u\|_{L^\infty}
      \bigl(\|(\chi_\varepsilon-1)\partial_x\bar u\|_{L^2}
            +\|u\|_{L^\infty}\|\partial_x\chi_\varepsilon\|_{L^2}\bigr).
\end{equation}
For each fixed time, by dominated convergence theorem and \eqref{eq:explicit-cutoff-norms}, we obtain \(\|\widetilde\B_{u(t)}\chi_\varepsilon\|_{L^2}\to0\) as $\varepsilon\downarrow 0$.
 On \(I_t=[\min\{0,t\},\max\{0,t\}]\), the estimate \eqref{estimate_tildeBu_chi} 
is uniform in \(t\) and \(0<\varepsilon\le1\), since
$
 \sup_{t\in I_t}
\bigl(\|u(t)\|_{L^\infty}+\|\partial_xu(t)\|_{L^2}\bigr)
 <\infty.
$

Since \(\chi_\varepsilon\in H^2_+\) is independent of time, it
satisfies
\((\partial_t-\widetilde\B_{u(t)})\chi_\varepsilon
=-\widetilde\B_{u(t)}\chi_\varepsilon\).
Applying Duhamel's formula and \eqref{eq:jost-evolution}, we obtain
\[
 (U(t)^*-\id)\chi_\varepsilon
 =-\int_0^t U(\tau)^*\widetilde\B_{u(\tau)}
                      \chi_\varepsilon\,d\tau.
\]
Unitarity and dominated convergence on \(I_t\) now give
\[
 \|(U(t)^*-\id)\chi_\varepsilon\|_{L^2}
 \le \int_{I_t}\|\widetilde\B_{u(t)}\chi_\varepsilon\|_{L^2}
       \,dt
 \longrightarrow0,
 \qquad \varepsilon\downarrow0.
\]

Let \(h\in\Dom H_t\). By \eqref{eq:jost-closed-generator},
\(U(t)h\in\Dom\G\). Applying \eqref{I+h=lim} to
\(U(t)h\) and \(h\), we find
\[
 \bigl|\mathbf{I}_+U(t)h-\mathbf{I}_+h\bigr|
 =\lim_{\varepsilon\downarrow0}
    \bigl|\langle h,(U(t)^*-\id)\chi_\varepsilon\rangle\bigr|
 \le \|h\|_{L^2}\lim_{\varepsilon\downarrow0}
       \|(U(t)^*-\id)\chi_\varepsilon\|_{L^2}
 =0.
\]
This proves \eqref{U(t)-0-frequency}.

Finally, let \(h\in L^2_+\) and \(z=x+iy\in\C_+\). Since
\(R_t(z)h\in\Dom H_t\), we may apply \eqref{U(t)-0-frequency}
to \(R_t(z)h\). Using \eqref{eq:jost-free-resolvent} and
\eqref{resolvant-U}, we obtain
\[
 2\pi i\,\mathbf P_z U(t)h
 =\mathbf{I}_+(\G-z)^{-1}U(t)h
 =\mathbf{I}_+U(t)R_t(z)h
 =\mathbf{I}_+R_t(z)h.
\]
By \eqref{|Pzh|_estimate} and the unitarity of \(U(t)\),
\[
 |\mathbf{I}_+R_t(z)h|
 =2\pi|\mathbf P_z U(t)h|
 \le\frac{2\pi}{\sqrt{4\pi y}}\|U(t)h\|_{L^2}
 =\sqrt{\frac{\pi}{y}}\|h\|_{L^2}.
\]
\end{proof}

Let \(u\) satisfy \eqref{ass:zhidkov-flow} and set \(u_0=u(0)\).
If \(u_0-c\in H^3_+\) for some \(c\in\C\), then
\cite[Lemmas~4.3 and~4.20]{Sun2026} imply
\begin{equation}\label{eq:affine-source-flow}
 u-c\in C(I;H^3_+)\cap C^1(I;H^1_+),\qquad
 u(t)-c=U(t)(u_0-c).
\end{equation}
For the unit background, we take \(c=1\) and write
\(v(t)=u(t)-1\) and \(v_0=u_0-1\). Thus \(v(t)=U(t)v_0\).

\begin{theorem}\label{thm:explicit-resolvent}
Assume \eqref{ass:zhidkov-flow} and \(u_0-1\in H^3_+\).
For \(\gamma\) in the resolvent set \(\rho(\Lax_{u_0})\), define
\[
 m_\gamma(t)=(\Lax_{u(t)}-\gamma)^{-1}v(t),\qquad
 \phi_\gamma(t)=-\frac{1}{\gamma+1}
                 +\frac{\gamma}{\gamma+1}m_\gamma(t).
\]
Then, for every \(t\in I\) and \(z\in\C_+\),
\begin{align}
 \mathbf P_z m_\gamma(t)
 &=\frac{1}{2\pi i}\mathbf{I}_+R_t(z)
   (\Lax_{u_0}-\gamma)^{-1}v_0,
 \label{eq:explicit-m-resolvent}\\
 \mathbf P_z\phi_\gamma(t)
 &=-\frac{1}{\gamma+1}
   +\frac{\gamma}{2\pi i(\gamma+1)}\mathbf{I}_+R_t(z)
    (\Lax_{u_0}-\gamma)^{-1}v_0.
 \label{eq:explicit-phi-resolvent}
\end{align}
\end{theorem}

\begin{proof}
The unitary equivalence and \(v(t)=U(t)v_0\) give
\[
 m_\gamma(t)=(\Lax_{u(t)}-\gamma)^{-1}U(t)v_0
         =U(t)(\Lax_{u_0}-\gamma)^{-1}v_0.
\]
Applying \eqref{eq:jost-propagated-eval} to
\((\Lax_{u_0}-\gamma)^{-1}v_0\), we prove \eqref{eq:explicit-m-resolvent}. The formula for \(\phi\) follows from
\(\phi(\gamma,t)=-(\gamma+1)^{-1}+\gamma(\gamma+1)^{-1}m_\gamma(t)\)
and \(\mathbf P_z1=1\).
\end{proof}

\subsection{Explicit formulas for $L^{\infty}_+$ solutions}

The Poisson formula \eqref{eq:jost-propagated-eval} applies to
\(L^2_+\) data. We now extend it to bounded Jost solutions, which
need not be in \(L^2_+\). We begin with the following lemma.

\begin{lemma}\label{lem:jost-envelope-regularity}
Let \(\kappa\ge0\), \(v\in H^2_+\), \(f\in L^\infty_+\), and
\(s_0\in H^1_+\). Suppose that
\begin{equation}\label{eq:jost-shifted}
 (D-\kappa)f=vf+(1+v)\Pi(\bar v f)+s_0
\end{equation}
holds in the sense of distributions. Then \((D-\kappa)f\in H^1_+\).
Its \(H^1\) norm is bounded whenever \(\kappa\), \(\|v\|_{H^2}\),
\(\|f\|_{L^\infty}\), and \(\|s_0\|_{H^1}\) are bounded.
\end{lemma}

\begin{proof}
Since \(\|\Pi(\bar v f)\|_{L^2}\le\|\bar v f\|_{L^2}
\le\|v\|_{L^2}\|f\|_{L^\infty}\), we obtain from
\eqref{eq:jost-shifted} that
\[
 \|(D-\kappa)f\|_{L^2}
 \le (2+\|v\|_{L^\infty})\|v\|_{L^2}\|f\|_{L^\infty}
     +\|s_0\|_{L^2}.
\]
As \(f\) is bounded and
\(\partial_x f=i\kappa f+i(D-\kappa)f\), both \(f\) and
\(\partial_x f\) belong to \(L^2_{\mathrm{loc}}(\R)\).
Thus \(f\in H^1_{\mathrm{loc}}(\R)\), and we  write
\[
 \partial_x(\bar v f)
 =(\partial_x\bar v)f+i\kappa\bar v f+i\bar v(D-\kappa)f.
\]
Taking \(L^2\) norms, we find
\begin{equation}\label{H1_norm_vf}
    \|\bar v f\|_{H^1}
 \le \bigl((1+\kappa)\|v\|_{L^2}+\|\partial_xv\|_{L^2}\bigr)
       \|f\|_{L^\infty}
     +\|v\|_{L^\infty}\|(D-\kappa)f\|_{L^2}.
\end{equation}
Since \(\Pi\) is bounded on \(H^1\) and \(H^1\) is an algebra,
\eqref{eq:jost-shifted} now implies
\begin{equation}\label{D-kappa_f_H1}
     \|(D-\kappa)f\|_{H^1}
 \le \|vf\|_{H^1}
    +C(1+\|v\|_{H^1})\|\bar v f\|_{H^1}
    +\|s_0\|_{H^1}.
\end{equation}
From \eqref{eq:jost-shifted}, we  have
\(
 \|(D-\kappa)f\|_{L^2}
 \lesssim (1+\|v\|_{H^2})\|v\|_{H^2}\|f\|_{L^\infty}
          +\|s_0\|_{L^2}.
\)
Substituting this estimate and \eqref{H1_norm_vf} into \eqref{D-kappa_f_H1},
we prove the stated bound.
Finally,  since $f\in L^\infty_+$ and the Fourier 
transform of \((D-\kappa)f\) is \((\xi-\kappa)\widehat f\), we have \((D-\kappa)f\in H^1_+\).
\end{proof}

\begin{lemma}\label{lem:jost-free-envelope}
Let \(\kappa\ge0\) and \(f\in L^\infty_+\). Suppose that
\((D-\kappa)f\in H^1_+\). Then \(S(t)f\in L^\infty_+\) for every
\(t\in\R\). For each fixed \(t\in\R\),
\begin{equation}\label{eq:jost-free-cutoff}
 S(t)(\chi_\varepsilon f)\longrightarrow S(t)f
 \quad\text{locally uniformly in }x\text{ as }\varepsilon\downarrow0,
 \qquad
 \sup_{0<\varepsilon\le1}
 \|S(t)(\chi_\varepsilon f)\|_{L^\infty}<\infty.
\end{equation}
\end{lemma}

\begin{proof}
Set \(a(x)=e^{-i\kappa x}f(x)\). Then \(a\in L^\infty\), and
\(\partial_xa=i e^{-i\kappa x}(D-\kappa)f\in H^1\).
We first express \(S(t)a-a\) in terms of \(\partial_xa\). The operator \(S(t)\) is defined by
\(\widehat{S(t)a}(\xi)=e^{-it\xi^2}\widehat a(\xi)\).
Since \(\widehat{\partial_xa}=i\xi\widehat a\), we have
\begin{equation}\label{eq:jost-free-envelope}
 S(t)a=a+M_t\partial_xa,\qquad
 \widehat{M_t b}(\xi)
 =\frac{e^{-it\xi^2}-1}{i\xi}\widehat b(\xi), \quad \forall b\in H^1.
\end{equation}
The inequality \(|e^{-it\xi^2}-1|\le\min\{2,|t|\xi^2\}\) implies
$
 \left|\frac{e^{-it\xi^2}-1}{i\xi}\right|
 \le\min\{2/|\xi|,|t||\xi|\}\le\sqrt{2|t|}.
$
Thus, by Plancherel's identity, it follows that
\begin{equation}\label{eq:Mt}
 \|M_t b\|_{H^1}\le\sqrt{2|t|}\,\|b\|_{H^1},
 \qquad b\in H^1.
\end{equation}
Since \(H^1(\R)\hookrightarrow L^\infty(\R)\),
\eqref{eq:jost-free-envelope} and \eqref{eq:Mt} imply
\(S(t)a\in L^\infty\).

To recover \(S(t)f\), we use \(\widehat a(\xi)=\widehat f(\xi+\kappa)\). Then we have
\[
 \mathcal{F}\bigl(e^{-i\kappa x}S(t)f\bigr)(\xi)
 =\widehat{S(t)f}(\xi+\kappa)
 =e^{-it(\xi+\kappa)^2}\widehat f(\xi+\kappa)
 =e^{-it\kappa^2}e^{-2it\kappa\xi}
     e^{-it\xi^2}\widehat a(\xi)
 =e^{-it\kappa^2}e^{-2it\kappa\xi}\widehat{S(t)a}(\xi).
\]
The factor \(e^{-2it\kappa\xi}\) translates \(S(t)a\) by \(2t\kappa\).
Hence Fourier inverse transform gives
\begin{equation}\label{eq:jost-modulated-free}
 (S(t)f)(x)
 =e^{-it\kappa^2}e^{i\kappa x}(S(t)a)(x-2t\kappa).
\end{equation}
In particular, \(\|S(t)f\|_{L^\infty}=\|S(t)a\|_{L^\infty}\).
Also, \(\widehat{S(t)f}=e^{-it\xi^2}\widehat f\) vanishes on
\((-\infty,0)\). Thus \(S(t)f\in L^\infty_+\).

We now prove \eqref{eq:jost-free-cutoff}. We  have
\begin{align*}
 \partial_x(\chi_\varepsilon a)-\partial_xa
 &= (\chi_\varepsilon-1)\partial_xa+(\partial_x\chi_\varepsilon)a,
 \quad 
 \partial_x^2(\chi_\varepsilon a)-\partial_x^2a
 = (\chi_\varepsilon-1)\partial_x^2a
    +2(\partial_x\chi_\varepsilon)\partial_xa
    +(\partial_x^2\chi_\varepsilon)a.
\end{align*}
Since \(\partial_xa,\partial_x^2a\in L^2\) and
\(|\chi_\varepsilon-1|\le2\), the terms $(\chi_\varepsilon-1)\partial_xa$ and $(\chi_\varepsilon-1)\partial_x^2a$ tend to zero in \(L^2\) by dominated convergence theorem.
For the other terms, we use \(a\in L^\infty\) and
\eqref{eq:explicit-cutoff-norms}. Indeed,
\(\|\partial_x\chi_\varepsilon\|_{L^\infty}=\varepsilon\), and both
\(\|\partial_x\chi_\varepsilon\|_{L^2}\) and
\(\|\partial_x^2\chi_\varepsilon\|_{L^2}\) tend to zero.
The same estimates are bounded for \(0<\varepsilon\le1\). Therefore
\begin{equation}\label{eq:sup_d_chi_a}
 \partial_x(\chi_\varepsilon a)\longrightarrow\partial_xa
 \quad\text{in }H^1,\quad \varepsilon \downarrow 0, \qquad
 \sup_{0<\varepsilon\le1}
 \|\partial_x(\chi_\varepsilon a)\|_{H^1}<\infty.
\end{equation}
Applying \eqref{eq:jost-free-envelope} to \(\chi_\varepsilon a\) and \(a\), we obtain
\[
 S(t)(\chi_\varepsilon a)-S(t)a
 =(\chi_\varepsilon-1)a
  +M_t\bigl(\partial_x(\chi_\varepsilon a)-\partial_xa\bigr).
\]
For every \(R>0\), the cutoff estimate gives
$
 \sup_{|x|\le R}|(\chi_\varepsilon(x)-1)a(x)|
 \le \varepsilon R\|a\|_{L^\infty}
 \longrightarrow 0 
$ as $\varepsilon\downarrow 0$. 
By \eqref{eq:Mt}, we have
$
 \bigl\|M_t\bigl(\partial_x(\chi_\varepsilon a)
                         -\partial_x a\bigr)\bigr\|_{L^\infty}
 \lesssim
 \bigl\|M_t\bigl(\partial_x(\chi_\varepsilon a)
                         -\partial_x a\bigr)\bigr\|_{H^1}
 \lesssim
 \sqrt{2|t|}\,
 \|\partial_x(\chi_\varepsilon a)-\partial_x a\|_{H^1}
 \longrightarrow 0
 $
 as $\varepsilon\downarrow 0$. 
Thus \(S(t)(\chi_\varepsilon a)\to S(t)a\) locally uniformly in \(x\) as $\varepsilon\downarrow 0$.

Moreover, using \eqref{eq:jost-free-envelope},  \eqref{eq:Mt} and \eqref{eq:sup_d_chi_a}, we have
$$
 \sup_{0<\varepsilon\le1}\|S(t)(\chi_\varepsilon a)\|_{L^\infty}
 \le \|a\|_{L^\infty}
 +C\sqrt{2|t|}\,   \sup_{0<\varepsilon\le1}\|\partial_x(\chi_\varepsilon a)\|_{H^1}
 <\infty.
$$
Finally, applying \eqref{eq:jost-modulated-free} to
\(f=e^{i\kappa x}a\) and
\(\chi_\varepsilon f=e^{i\kappa x}\chi_\varepsilon a\) gives
\[
 \bigl[S(t)(\chi_\varepsilon f)-S(t)f\bigr](x)
 =e^{-it\kappa^2}e^{i\kappa x}
   \bigl[S(t)(\chi_\varepsilon a)-S(t)a\bigr](x-2t\kappa).
\]
So we obtain
\eqref{eq:jost-free-cutoff}.

\end{proof}

\begin{remark}\label{rem:jost-free-unbounded}
For each \(t_\ast\ne0\), there exists \(h\in L^\infty_+\) such that
\(S(t_\ast)h\notin L^\infty\).
To see this, choose \(\varphi\in\mathcal S\) with Fourier support in
\([1,2]\) and \(\varphi(0)\ne0\). For \(N\ge1\), set
\[
 g_N(x)=N\varphi(Nx),\qquad h_N=S(-t_\ast)g_N.
\]
Since
\(\widehat h_N(\xi)=e^{it_\ast\xi^2}\widehat\varphi(\xi/N)\),
we have \(\operatorname{supp}\widehat h_N\subset[N,2N]\).
The free Schr\"odinger kernel and the identity \(S(t_\ast)h_N=g_N\)
give
\[
 \|h_N\|_{L^\infty}
 \le (4\pi|t_\ast|)^{-1/2}\|g_N\|_{L^1}
 = (4\pi|t_\ast|)^{-1/2}\|\varphi\|_{L^1}.
\]
At the same time,
\[
 \|S(t_\ast)h_N\|_{L^\infty}
 =\|g_N\|_{L^\infty}
 =N\|\varphi\|_{L^\infty}\longrightarrow\infty,\quad N\to \infty.
\]

Suppose that \(S(t_\ast)h\in L^\infty\) for every \(h\in L^\infty_+\).
Then \(S(t_\ast):L^\infty_+\to L^\infty\) has a closed graph.
Indeed, if \(h_j\to h\) and \(S(t_\ast)h_j\to g\) in \(L^\infty\),
both limits hold in \(\mathcal S'(\R)\). Since \(S(t_\ast)\) is
continuous on \(\mathcal S'(\R)\), we obtain \(g=S(t_\ast)h\).
As \(L^\infty_+\) is closed in \(L^\infty\), the closed graph theorem
would imply \(\|S(t_\ast)h_N\|_{L^\infty}\le C\|h_N\|_{L^\infty}\)
for every \(N\). This contradicts the estimates above.
\end{remark}

\begin{lemma}\label{lem:jost-cutoff-commutator}
Let \(\varepsilon>0\), and let \(M_{\chi_\varepsilon}\) denote
multiplication by \(\chi_\varepsilon(x)=(1-i\varepsilon x)^{-1}\).
Then  the commutator
\([\partial_x\Pi,M_{\chi_\varepsilon}]\) satisfies
\begin{equation}\label{eq:jost-cutoff-commutator}
 \|[\partial_x\Pi,M_{\chi_\varepsilon}]h\|_{L^2}
 \le \varepsilon\|h\|_{L^2},
 \qquad \forall h\in L^2.
\end{equation}
For \(h\in L^\infty\), the commutator also satisfies
\begin{equation}\label{eq:cutoff-commutator-infty}
 \|[\partial_x\Pi,M_{\chi_\varepsilon}]h\|_{L^2}
       \le\sqrt{\pi\varepsilon}\,\|h\|_{L^\infty}.
\end{equation}
\end{lemma}

\begin{proof}
First let \(h\in\mathcal S(\mathbb R)\). We use
$
 \widehat{\partial_x\Pi h}(\xi)
 =i\max\{\xi,0\}\widehat h(\xi)
$
and
$
 \widehat{\chi_\varepsilon}(\eta)
 =\frac{2\pi}{\varepsilon}e^{-\eta/\varepsilon}
   \mathbf 1_{(0,\infty)}(\eta).
$
Taking the Fourier transform of
\(\partial_x\Pi(\chi_\varepsilon h)
  -\chi_\varepsilon\partial_x\Pi h\), we obtain
\[
\mathcal{F}\bigl([\partial_x\Pi,M_{\chi_\varepsilon}]h\bigr)(\xi)
 =\frac{i}{2\pi}\int_0^\infty
   \widehat{\chi_\varepsilon}(\eta)
   \bigl(\max\{\xi,0\}-\max\{\xi-\eta,0\}\bigr)
   \widehat h(\xi-\eta)\,d\eta.
\]
By Minkowski's inequality and Plancherel's identity, using \(\eta=\varepsilon s\), we obtain
\begin{align*}
 \|[\partial_x\Pi,M_{\chi_\varepsilon}]h\|_{L^2}
 \le \frac{1}{2\pi}\|h\|_{L^2}\int_0^\infty
      \eta|\widehat{\chi_\varepsilon}(\eta)|\,d\eta\,
 =\varepsilon\left(\int_0^\infty s e^{-s}\,ds\right)
      \|h\|_{L^2}
 =\varepsilon\|h\|_{L^2}.
\end{align*}
 Since \(\mathcal S(\mathbb R)\)
is dense in \(L^2\), the commutator extends to \(L^2\) with the same
bound.

Next we prove \eqref{eq:cutoff-commutator-infty}.
Since \(\chi_\varepsilon(x)=(1-i\varepsilon x)^{-1}\), we have
\begin{equation}\label{eq:cutoff-difference-identity}
 \chi_\varepsilon(x)-\chi_\varepsilon(y)
 =i\varepsilon(x-y)\chi_\varepsilon(x)\chi_\varepsilon(y),
 \qquad
 \partial_x\chi_\varepsilon=i\varepsilon\chi_\varepsilon^2.
\end{equation}
For \(h\in\mathcal S(\R)\), integration by parts in
\(|D|h=\mathbb H\partial_xh\) and \eqref{eq:cutoff-difference-identity}
imply
\[
 [|D|,M_{\chi_\varepsilon}]h(x)
 =\frac1\pi\operatorname{p.v.}\!\int_\R
   \frac{(\chi_\varepsilon(x)-\chi_\varepsilon(y))h(y)}{(x-y)^2}\,dy
 =i\varepsilon\chi_\varepsilon(x)\mathbb H(\chi_\varepsilon h)(x).
\]
Using \(\partial_x\Pi=(\partial_x+i|D|)/2\) and
\(\Pi=(\id+i\mathbb H)/2\), we obtain
\begin{equation}\label{eq:cutoff-commutator-exact}
 [\partial_x\Pi,M_{\chi_\varepsilon}]h
 =\tfrac12(\partial_x\chi_\varepsilon)h
  -\tfrac{\varepsilon}{2}\chi_\varepsilon\mathbb H(\chi_\varepsilon h)
 =i\varepsilon\chi_\varepsilon\Pi(\chi_\varepsilon h).
\end{equation}

For \(h\in L^\infty\), we have \(\chi_\varepsilon h\in L^2\).
To extend \eqref{eq:cutoff-commutator-exact} to such \(h\), apply
the same calculation to \(\overline{\chi_\varepsilon}\), replacing
\(i\varepsilon\) by \(-i\varepsilon\). Since
\((\partial_x\Pi)^*=-\partial_x\Pi\) and \(\Pi^*=\Pi\), we have,
for every \(\varphi\in\mathcal S(\R)\),
\[
 \langle[\partial_x\Pi,M_{\chi_\varepsilon}]h,\varphi\rangle
 =\langle h,-i\varepsilon\overline{\chi_\varepsilon}
                 \Pi(\overline{\chi_\varepsilon}\varphi)\rangle
 =\langle i\varepsilon\chi_\varepsilon\Pi(\chi_\varepsilon h),
          \varphi\rangle.
\]
Thus \eqref{eq:cutoff-commutator-exact} holds in distributions.
Using \(\|\Pi\|_{L^2\to L^2}=1\), \(|\chi_\varepsilon|\le1\), and
\eqref{eq:explicit-cutoff-norms}, we conclude that
\[
 \|[\partial_x\Pi,M_{\chi_\varepsilon}]h\|_{L^2}
 \le\varepsilon\|\chi_\varepsilon h\|_{L^2}
 \le\varepsilon\|\chi_\varepsilon\|_{L^2}\|h\|_{L^\infty}
 =\sqrt{\pi\varepsilon}\,\|h\|_{L^\infty}.
\]
\end{proof}

\begin{definition}[Distributional solution of the Jost evolution]
\label{def:weak-jost-evolution}
Let \(u\) satisfy \eqref{ass:zhidkov-flow}, and let
\(f:I\times\R\to\C\) be measurable, with \(f(t,\cdot)\in L^\infty_+\)
for almost every \(t\in I\). Assume that
\(\operatorname*{ess\,sup}_{t\in J}\|f(t)\|_{L^\infty}<\infty\)
for every compact interval \(J\Subset I^\circ\), where \(I^\circ\)
denotes the interior of \(I\).
We say that \(f\) solves \(\partial_t f(t) =\widetilde{\B}_{u(t)} (f(t))\)
in the sense of distributions if, for every
\(\varphi\in C_c^\infty(I^\circ\times\R;\C)\), one has
\begin{equation}\label{eq:weak-jost-evolution}
\begin{aligned}
 -\iint f\,\overline{\partial_t\varphi}\,dx\,dt
 &= i\iint f\,\overline{\partial_x^2\varphi}\,dx\,dt  
   -2\iint \overline u f\,
             \overline{\partial_x\Pi(\overline u\,\varphi)}\,dx\,dt .
\end{aligned}
\end{equation}
All three integrals are taken over \(I^\circ\times\R\), and
\(\Pi\) acts in the spatial variable.
\end{definition}

To see why the last integral is well defined, set
\(g(t,x) :=\overline{u(t,x)}\varphi(t,x)\), and choose \(R\ge1\) such
that \(\varphi(t,x)=0\) for \(|x|>R\). For each \(t\), we have
\(g(t)\in H^1(\R)\) and
\(\|\partial_x\Pi g(t)\|_{L^2}\le\|\partial_x g(t)\|_{L^2}\).
Thus \(\partial_x\Pi g(t)\) is integrable on \([-2R,2R]\).
For \(|x|>2R\), the identity \(\Pi=(\id+i\mathbb H)/2\) and
differentiation of the Hilbert transform kernel give
\[
 \partial_x\Pi g(t,x)
 =-\frac{i}{2\pi}\int_{-R}^{R}\frac{g(t,y)}{(x-y)^2}\,dy,
 \qquad
 |\partial_x\Pi g(t,x)|
 \le \frac{2}{\pi |x|^2}\|g(t)\|_{L^1}.
\]
These estimates are uniform on the compact time support of \(\varphi\)
by \eqref{ass:zhidkov-flow}. Thus \(\partial_x\Pi g\) can be paired
with the bounded function \(\overline u f\) on this time interval.
For smooth, spatially decaying \(f\), formula
\eqref{eq:weak-jost-evolution} follows from \eqref{eq:Bdef} by
integration by parts, using
\((\partial_x\Pi)^*=-\partial_x\Pi\) in the \(L^2\) pairing.

\begin{lemma}\label{lem:jost-transport}
Let \(f(t)\in L^\infty_+\) solve
\(\partial_t f=\widetilde{\B}_{u(t)}f\)
in the sense of Definition~\ref{def:weak-jost-evolution}.
Assume that \(f\) is continuous in time,
locally uniformly in \(x\). Suppose also that
\[
 \sup_{t\in J}\|f(t)\|_{L^\infty}<\infty
 \quad\text{for every compact interval }J\Subset I,
 \qquad
 (\partial_x-i\kappa)f\in C(I;L^2)\cap L^\infty_{\mathrm{loc}}(I;H^1)
\]
for some \(\kappa\ge0\). For every compact interval \(J\Subset I\)
containing \(0\), there is a constant \(C_J\) such that
\begin{equation}\label{eq:jost-transport-bound}
 \|\chi_\varepsilon f(t)-U(t)(\chi_\varepsilon f(0))\|_{L^2}
 \le |t|C_J\varepsilon^{1/2},
 \qquad t\in J,\quad 0<\varepsilon\le1.
\end{equation}
In particular,
\begin{equation}\label{eq:jost-transport-poisson}
 \mathbf P_z f(t)
 =\lim_{\varepsilon\downarrow0}
   \frac{1}{2\pi i}\mathbf{I}_+R_t(z)(\chi_\varepsilon f(0)),
 \qquad t\in I,\quad z\in\mathbb C_+.
\end{equation}
\end{lemma}

\begin{proof}
Fix a compact interval \(J\Subset I\) containing \(0\), and set
\(f_\varepsilon=\chi_\varepsilon f\). Computation yields
\begin{align*}
 &\partial_x f_\varepsilon
 = (\partial_x\chi_\varepsilon+i\kappa\chi_\varepsilon)f
    +\chi_\varepsilon(\partial_x-i\kappa)f,
    \\
    &
 \partial_x^2 f_\varepsilon
 = (\partial_x^2\chi_\varepsilon
      +2i\kappa\partial_x\chi_\varepsilon
      -\kappa^2\chi_\varepsilon)f
  +(2\partial_x\chi_\varepsilon
           +i\kappa\chi_\varepsilon)(\partial_x-i\kappa)f
    +\chi_\varepsilon\partial_x\bigl((\partial_x-i\kappa)f\bigr).
\end{align*}
For each fixed \(\varepsilon>0\), formula 
\eqref{eq:explicit-cutoff-norms} and the assumptions on \(f\) show
that \(f_\varepsilon\in L^\infty(J;H^2_+)\).
Using \eqref{eq:Bdef} and \eqref{eq:cutoff-commutator-infty}, we obtain
\begin{align}\label{eq:jost-transport-error}
 r_\varepsilon
 &:=\partial_t f_\varepsilon-\widetilde\B_u f_\varepsilon
 =-i(\partial_x^2\chi_\varepsilon)f
   -2i(\partial_x\chi_\varepsilon)\partial_x f
   -2u[\partial_x\Pi,M_{\chi_\varepsilon}](\bar u f).
\end{align}
By \eqref{eq:explicit-cutoff-norms} and $\partial_xf=i\kappa f+(\partial_x -i\kappa)f$, it follows that
$
 \|(\partial_x\chi_\varepsilon)\partial_x f\|_{L^2}
 \le \kappa\|\partial_x\chi_\varepsilon\|_{L^2}\|f\|_{L^\infty}
     +\varepsilon\|(\partial_x-i\kappa)f\|_{L^2}.
$
Taking \(h=\bar u f\in L^\infty\) in
\eqref{eq:cutoff-commutator-infty}, we obtain
\begin{align*}
 \|r_\varepsilon(t)\|_{L^2}
 &\le
 \Bigl(\|\partial_x^2\chi_\varepsilon\|_{L^2}
   +2\kappa\|\partial_x\chi_\varepsilon\|_{L^2}
+2\sqrt{\pi\varepsilon}\|u\|_{L^\infty}^2\Bigr)\|f\|_{L^\infty}
  +2\varepsilon\|(\partial_x-i\kappa)f\|_{L^2}
 \le C_J\varepsilon^{1/2},\qquad t\in J.
\end{align*}

By \eqref{eq:jost-transport-error}, it follows that 
\(\partial_t f_\varepsilon=\widetilde\B_u f_\varepsilon+r_\varepsilon
\in L^\infty(J;L^2_+)\). Moreover, \(f_\varepsilon\) is continuous
in \(L^2\) by dominated convergence, since \(\chi_\varepsilon\in L^2\)
and \(f\) is bounded on \(J\times\R\). Duhamel's formula therefore gives
\[
 f_\varepsilon(t)-U(t)f_\varepsilon(0)
 =\int_0^t U(t)U(\tau)^*r_\varepsilon(\tau)\,d\tau.
\]
Since \(U(t)U(\tau)^*\) is unitary, the \(L^2\) norm of the integral
is at most \(|t|C_J\varepsilon^{1/2}\). This proves
\eqref{eq:jost-transport-bound}.

Finally, let \(z=x+iy\in\C_+\). Using
\eqref{eq:jost-propagated-eval} for \(f_\varepsilon(0)\), followed by
\eqref{eq:jost-poisson} and \eqref{eq:jost-transport-bound}, we have
\[
 \left|\mathbf P_z f_\varepsilon(t)
       -\frac{1}{2\pi i}\mathbf{I}_+R_t(z)f_\varepsilon(0)\right|
 =\left|\mathbf P_z\bigl(f_\varepsilon(t)-U(t)f_\varepsilon(0)\bigr)\right|
 \le\frac{|t|C_J\varepsilon^{1/2}}{\sqrt{4\pi y}}.
\]
Since \(|\chi_\varepsilon|\le1\) and \(\chi_\varepsilon\to1\)
pointwise, dominated convergence in the Poisson integral gives
\(\mathbf P_z f_\varepsilon(t)\to\mathbf P_z f(t)\).
Letting \(\varepsilon\downarrow0\) proves
\eqref{eq:jost-transport-poisson}.

\end{proof}

Let \(\kappa\ge0\), \(f\in L^\infty_+\), and
\((D-\kappa)f\in H^1_+\). By Lemmas~\ref{lem:jost-free-envelope}
and~\ref{lem:jost-poisson-resolvent}, we have
\(S(t)f\in L^\infty_+\) and \(\mathcal Q_z S(t)f\in L^2_+\).
For \(t\in I\) and \(z\in\C_+\), define
\begin{equation}\label{def:explicit-evaluation}
 \mathfrak F_{t,z}(f)
 :=\mathbf P_z S(t)f
  +\frac{t}{\pi i}\mathbf I_+R_t(z)\mathbf A_{u_0}
      S(-t)\mathcal Q_z S(t)f.
\end{equation}
We show that the second term is well defined. Indeed, \(R_t(z)\) maps \(L^2_+\)
into \(\Dom H_t=S(-t)\Dom\G\). For \(w\in\Dom H_t\), the function
\(\widehat{S(t)w}\) belongs to \(H^1(0,\infty)\), so it has a
right limit at zero. Since \(e^{it\xi^2}\to1\) as \(\xi\downarrow0\),
\begin{equation}\label{eq:jost-zero-frequency-free}
 \mathbf I_+w
 =\lim_{\xi\downarrow0}e^{it\xi^2}\widehat{S(t)w}(\xi)
 =\mathbf I_+S(t)w.
\end{equation}

\begin{lemma}\label{lem:jost-bounded-poisson}
Let \(f\) satisfy the hypotheses of Lemma~\ref{lem:jost-transport}.
For every \(t\in I\) and \(z=x+iy\in\C_+\), we have
\[
 \mathbf P_z f(t)=\mathfrak F_{t,z}\bigl(f(0)\bigr),\qquad
 |\mathbf P_z f(t)|
 \le\left(1+\frac{2|t|}{y}\|\mathbf A_{u_0}\|_{L^2_+\to L^2_+}\right)
      \|S(t)f(0)\|_{L^\infty}.
\]
\end{lemma}

\begin{proof}
We first consider \(h\in L^2_+\). Since
\(\G_t=S(-t)\G S(t)\), we have
\((\G_t-z)^{-1}=S(-t)(\G-z)^{-1}S(t)\).
Using \eqref{eq:jost-free-resolvent} and
\eqref{eq:jost-zero-frequency-free}, we obtain
\begin{equation}\label{Gt-z^-1_h}
     (\G_t-z)^{-1}h=S(-t)\mathcal Q_z S(t)h,\qquad
 \frac{1}{2\pi i}\mathbf I_+(\G_t-z)^{-1}h
 =\frac{1}{2\pi i}\mathbf I_+(\G-z)^{-1}S(t)h
 =\mathbf P_z S(t)h.
\end{equation}
Recall that \(H_t=\G_t-2t\mathbf A_{u_0}\), the resolvent identity reads
\begin{equation}\label{Rt=-1+}
 R_t(z)=R_t(z)(H_t-z+2t\mathbf{A}_{u(0)})(\G_t-z)^{-1}=(\G_t-z)^{-1}
       +2tR_t(z)\mathbf A_{u_0}(\G_t-z)^{-1}.
\end{equation}
Applying \(\mathbf I_+/(2\pi i)\) to \eqref{Rt=-1+} and substituting
\eqref{Gt-z^-1_h}, we find
\begin{equation}\label{eq:bounded-evaluation-L2}
 \frac{1}{2\pi i}\mathbf I_+R_t(z)h
 =\mathbf P_z S(t)h
  +\frac{t}{\pi i}\mathbf I_+R_t(z)\mathbf A_{u_0}
       S(-t)\mathcal Q_z S(t)h.
\end{equation}

We now take \(h_\varepsilon=\chi_\varepsilon f(0)\in L^2_+\).
To use Lemma~\ref{lem:jost-free-envelope}, we first check that
\((D-\kappa)f(0)\in H^1_+\). By the hypotheses of
Lemma~\ref{lem:jost-transport}, there is a constant \(C\) such that
\(\|(D-\kappa)f(t)\|_{H^1}\le C\) for almost every \(t\) near \(0\).
Choose \(t_n\to0\) among these times. By weak compactness in \(H^1\),
a subsequence satisfies
\[
 (D-\kappa)f(t_{n_j})\rightharpoonup w \quad\text{in }H^1
 \qquad\text{for some }w\in H^1.
\]
This subsequence also converges weakly to \(w\) in \(L^2\).
Since \(t\mapsto(D-\kappa)f(t)\) is continuous in \(L^2\), it
converges strongly in \(L^2\) to \((D-\kappa)f(0)\). Uniqueness
of the weak limit therefore implies \((D-\kappa)f(0)=w\in H^1\).
Finally, since  \(f(0)\in L^\infty_+\),  the Fourier transform of \((D-\kappa)f(0)\)
is
\((\xi-\kappa)\widehat{f(0)}(\xi)\), which vanishes on \((-\infty,0)\). Hence \((D-\kappa)f(0)\in H^1_+\).

By \eqref{eq:jost-free-cutoff}, \(S(t)h_\varepsilon\to S(t)f(0)\)
locally uniformly as $\varepsilon\downarrow 0$, with a uniform \(L^\infty\) bound. As $\varepsilon\downarrow 0$, dominated
convergence theorem in the Poisson integral then gives
\(\mathbf P_z S(t)h_\varepsilon\to\mathbf P_z S(t)f(0)\).
Using the definition of \(\mathcal Q_z\), dominated convergence theorem with \(|x-z|^{-2}\in L^1\), and \(\|(x-z)^{-1}\|_{L^2}=\sqrt{\pi/y}\),  we obtain
\[
 \begin{aligned}
 \|\mathcal Q_z S(t)h_\varepsilon-\mathcal Q_z S(t)f(0)\|_{L^2}
 &\le
 \left\|\frac{S(t)h_\varepsilon-S(t)f(0)}{x-z}\right\|_{L^2}
 +
 \sqrt{\frac{\pi}{y}}\,
   \bigl|\mathbf P_z S(t)h_\varepsilon-\mathbf P_z S(t)f(0)\bigr|
 \longrightarrow0 .
 \end{aligned}
\]

We can now take the limit $\varepsilon\downarrow 0$ in \eqref{eq:bounded-evaluation-L2}
with \(h=h_\varepsilon\). By \eqref{eq:jost-transport-poisson},
the left-hand side tends to \(\mathbf P_z f(t)\). On the right,
\(\mathbf I_+R_t(z)\) is bounded by \eqref{eq:jost-propagated-eval},
\(\mathbf A_{u_0}\) is bounded on \(L^2_+\), and \(S(-t)\) is unitary.
Thus the right-hand side tends to \(\mathfrak F_{t,z}(f(0))\).

Finally, the Poisson kernel has integral one, so
\(|\mathbf P_z S(t)f(0)|\le\|S(t)f(0)\|_{L^\infty}\).
For the second term in \eqref{def:explicit-evaluation}, we use
\eqref{eq:jost-propagated-eval} and \eqref{eq:jost-quotient-bound}.
Together they give
\[
 |\mathbf P_z f(t)|
 \le\left(1+\frac{|t|}{\pi}
       \sqrt{\frac{\pi}{y}}\,
       \|\mathbf A_{u_0}\|_{L^2_+\to L^2_+}\,
       2\sqrt{\frac{\pi}{y}}\right)\|S(t)f(0)\|_{L^\infty}
 =\left(1+\frac{2|t|}{y}\|\mathbf A_{u_0}\|_{L^2_+\to L^2_+}\right)
       \|S(t)f(0)\|_{L^\infty}.
\]
\end{proof}

Now we set $u=1+v$ in \eqref{ass:zhidkov-flow} in the following theorem.

\begin{theorem}\label{thm:explicit-bounded}
Let \(u\) satisfy \eqref{ass:zhidkov-flow} on an interval \(I\)
containing \(0\). Set \(u_0=u(0)\), \(v=u-1\), and \(v_0=u_0-1\).
Assume that
\[
 v_0\in H^3_+,\qquad v\in C(I;H_s^2),\qquad s>\tfrac12.
\]
Let \(\lambda\in(-1,\infty)\setminus\sigma_{\pp}(\Lax_{u_0})\)
and set \(\kappa=\lambda+1\). For every \(t\in I\) and \(z\in\C_+\),
the Jost solutions satisfy
\begin{align}
 \mathbf P_z\psi^\pm_\lambda(t)
 &=e^{it(\lambda^2-1)}
   \mathfrak F_{t,z}\bigl(\psi^\pm_\lambda(0)\bigr),
 \label{eq:explicit-psi-boundary}\\
 \mathbf P_z m^\pm_\lambda(t)
 &=\mathfrak F_{t,z}\bigl(m^\pm_\lambda(0)\bigr),
 \label{eq:explicit-m-boundary}\\
 \mathbf P_z\phi^\pm_\lambda(t)
 &=-\frac1\kappa
   +\frac{\lambda}{\kappa}\mathfrak F_{t,z}\bigl(m^\pm_\lambda(0)\bigr).
 \label{eq:explicit-phi-boundary}
\end{align}
\end{theorem}

\begin{proof}
Since \(v_0\in H^3_+\), \eqref{eq:affine-source-flow} with \(c=1\)
implies \(v\in C(I;H^3_+)\). Together with \(v\in C(I;H_s^2)\),
this verifies \eqref{ass:time}. By the unitary equivalence in
\eqref{eq:jost-evolution}, \(\lambda\notin\sigma_{\pp}(\Lax_{u(t)})\)
for every \(t\in I\). Thus Lemma~\ref{lem:time-jost} and
Remark~\ref{rem:support} imply that \(\psi^\pm_\lambda\) and
\(m^\pm_\lambda\) belong to \(C^1(I;C_b)\) and have nonnegative
Fourier support.

Using \eqref{eq:explicitL} in  equations
\eqref{eq:psi-spec} and \eqref{eq:m-spec}, we obtain
\begin{equation}\label{eq:explicit-jost-shifted}
\begin{aligned}
 (D-\kappa)\psi^\pm_\lambda
 =v\psi^\pm_\lambda+(1+v)\Pi(\bar v\psi^\pm_\lambda),
 \quad
 (D-\kappa)m^\pm_\lambda
 =vm^\pm_\lambda+(1+v)\Pi(\bar v m^\pm_\lambda)+v.
\end{aligned}
\end{equation}
Since 
\(v\in C(I;L^2\cap L^\infty)\), the Jost solutions are continuous
in \(L^\infty\), and \(\Pi\) is bounded on \(L^2\), both right-hand sides of \eqref{eq:explicit-jost-shifted} are continuous in \(L^2\).
Applying Lemma~\ref{lem:jost-envelope-regularity} to
\eqref{eq:explicit-jost-shifted}, with \(s_0=0\) and \(s_0=v\),
respectively, we also obtain an \(H^1\) bound on each compact
time interval. Since \(\partial_x-i\kappa=i(D-\kappa)\), it follows
that
\[
 (\partial_x-i\kappa)\psi^\pm_\lambda,\quad
 (\partial_x-i\kappa)m^\pm_\lambda
 \in C(I;L^2)\cap L^\infty_{\mathrm{loc}}(I;H^1).
\]

The factor \(e^{-it(\lambda^2-1)}\) has modulus one and is
independent of \(x\), so it preserves these spatial bounds.
Using \eqref{eq:time-psi} and \eqref{eq:time-inhom}, we have
\[
 \partial_t\bigl(e^{-it(\lambda^2-1)}\psi^\pm_\lambda\bigr)
 =\widetilde\B_{u(t)}
    \bigl(e^{-it(\lambda^2-1)}\psi^\pm_\lambda\bigr),
 \qquad
 \partial_t m^\pm_\lambda=\widetilde\B_{u(t)}m^\pm_\lambda.
\]
We may therefore apply Lemma~\ref{lem:jost-bounded-poisson} to
both functions. For the first, the phase equals one at \(t=0\)
and factors out of \(\mathbf P_z\) at time \(t\). This proves
\eqref{eq:explicit-psi-boundary}. Applying the same lemma to
\(m^\pm_\lambda\) proves \eqref{eq:explicit-m-boundary}.

Finally, \eqref{def:phi} and \(\mathbf P_z1=1\) imply
\(\mathbf P_z\phi^\pm_\lambda(t)
=-\kappa^{-1}+(\lambda/\kappa)\mathbf P_z m^\pm_\lambda(t)\).
Substituting \eqref{eq:explicit-m-boundary} proves
\eqref{eq:explicit-phi-boundary}.
\end{proof}

\section{Application: Recovery of the potential from the Jost solution}
\label{sec:recovery-potential}

Let \(u=1+v\), where \(v\in H^1_+(\mathbb R)\). For
\(\gamma\in\rho(\Lax_u)\), recall that  the Jost
solution $m_\gamma$ is defined by
\[
 m_\gamma=(\Lax_u-\gamma)^{-1}v.
\]

\begin{proposition}\label{prop:recovery-potential}
Let \(v\in H^1_+(\mathbb R)\) and \(u=1+v\). Then
\(-1-\Lambda\in\rho(\Lax_u)\) for all sufficiently large \(\Lambda>0\), and
\begin{equation}\label{eq:recovery-H1}
 \lim_{\Lambda\to+\infty}
 \|\Lambda m_{-1-\Lambda}-v\|_{H^1(\mathbb R)}=0.
\end{equation}
In particular,
\begin{equation}\label{eq:recovery-pointwise}
 u(x)=1+\lim_{\Lambda\to+\infty}\Lambda m_{-1-\Lambda}(x),
 \qquad x\in\mathbb R,
\end{equation}
where the convergence is uniform in \(x\). 
\end{proposition}

\begin{proof}
Set \(\Xi=\Lax_u+1=D+1-\T_u\T_{\bar u}\). Since \(\Lax_u\) is
self-adjoint on \(L^2_+\) with domain \(H^1_+\), the same holds for
\(\Xi\). For every \(f\in H^1_+\), we have \(\langle Df,f\rangle\ge0\)
and \(\|\T_{\bar u}f\|_{L^2}\le\|u\|_{L^\infty}\|f\|_{L^2}\).
Thus, with \(a=1-\|u\|_{L^\infty}^2\),
\[
 \langle\Xi f,f\rangle
 =\langle Df,f\rangle+\|f\|_{L^2}^2-\|\T_{\bar u}f\|_{L^2}^2
 \ge a\|f\|_{L^2}^2.
\]
It follows that \(\sigma(\Xi)\subset[a,\infty)\). If \(\Lambda>2|a|\),
then \(-\Lambda<a\). Hence
\[
 -1-\Lambda\in\rho(\Lax_u),\qquad
 m_{-1-\Lambda}=(\Xi+\Lambda)^{-1}v.
\]

For \(g\in L^2_+\), let \(\nu_g\) be the scalar spectral measure of
\(\Xi\) associated with \(g\). For \(\mu\in\sigma(\Xi)\) and
\(\Lambda>2|a|\), we have
$
 0<\frac{\Lambda}{\Lambda+\mu}\le2
 $ and $
 \lim_{\Lambda\to+\infty}\frac{\Lambda}{\Lambda+\mu}=1.
$
Since \(\nu_g(\mathbb R)=\|g\|_{L^2}^2\), the spectral theorem and
dominated convergence give
\begin{equation}\label{eq:recovery-strong-limit}
 \|\Lambda(\Xi+\Lambda)^{-1}g-g\|_{L^2}^2
 =\int_{\sigma(\Xi)}
   \left|\frac{\Lambda}{\Lambda+\mu}-1\right|^2\,d\nu_g(\mu)
 \longrightarrow0,
 \quad
 \Lambda\to+\infty.
\end{equation}

Set \(\Delta=\Lambda m_{-1-\Lambda}-v\). Since
\(v\in\Dom(\Xi)\), we have
$
 \Xi(\Xi+\Lambda)^{-1}v
 =v-\Lambda(\Xi+\Lambda)^{-1}v
 =(\Xi+\Lambda)^{-1}\Xi v.
$
Applying \eqref{eq:recovery-strong-limit} first to \(v\) and then
to \(\Xi v\), we obtain
\[
 \|\Delta\|_{L^2}\longrightarrow0,\qquad
 \|\Xi\Delta\|_{L^2}
 =\|\Lambda(\Xi+\Lambda)^{-1}\Xi v-\Xi v\|_{L^2}\longrightarrow0.
\]
Using \(D=\Xi-1+\T_u\T_{\bar u}\), we deduce that
\[
 \|\partial_x\Delta\|_{L^2}
 =\|D\Delta\|_{L^2}
 \le \|\Xi\Delta\|_{L^2}
    +(1+\|u\|_{L^\infty}^2)\|\Delta\|_{L^2}
 \longrightarrow0.
\]
This proves \eqref{eq:recovery-H1}. Finally, we obtain \eqref{eq:recovery-pointwise}.

\end{proof}

Under the assumptions of Theorem~\ref{thm:explicit-resolvent}, fix
\(t\in I\) and \(z\in\mathbb C_+\). By \eqref{eq:explicit-m-resolvent}
with \(\gamma=-1-\Lambda\),
\[
 \mathbf P_z\bigl(\Lambda m_{-1-\Lambda}(t)\bigr)
 =\frac{1}{2\pi i}\mathbf I_+R_t(z)
   \bigl(\Lambda m_{-1-\Lambda}(0)\bigr).
\]
Both \(\mathbf P_z\) and \(\mathbf I_+R_t(z)\) are bounded linear
functionals on \(L^2_+\). Letting \(\Lambda\to+\infty\) and using
\eqref{eq:recovery-H1} at times \(t\) and \(0\), we obtain
\[
 \mathbf P_z u(t)
 =1+\mathbf P_z v(t)
 =1+\frac{1}{2\pi i}\mathbf I_+R_t(z)v_0,
\]
which is the explicit formula in \cite[Corollary~1.4]{Sun2026} with the unit background.

\section{Explicit formula for eigenvectors}

Assume \eqref{ass:zhidkov-flow} and write \(u_0=u(0)\).
If \(h_0\in\ker(\Lax_{u_0}-\lambda_{\mathrm e})\), then
\eqref{eq:jost-evolution} and \eqref{eq:jost-propagated-eval} imply
\begin{equation}\label{eq:zhidkov-eigenvector}
 (\Lax_{u(t)}-\lambda_{\mathrm e})U(t)h_0
 =U(t)(\Lax_{u_0}-\lambda_{\mathrm e})h_0=0,
 \qquad
 \mathbf P_z U(t)h_0
 =\frac{1}{2\pi i}\mathbf I_+R_t(z)h_0,
\end{equation}
where \(t\in I\), \(z\in\C_+\), and \(R_t(z)\) is defined in
Lemma~\ref{lem:jost-closed-generator}.
For the unit background, we choose the initial eigenvector by
projecting \(u_0-1\) onto the eigenspace.

\begin{corollary}\label{cor:eigenvector-poisson}
Assume \eqref{ass:zhidkov-flow}. Let \(v=u-1\) and suppose that
\(v_0=u_0-1\in H^3_+\cap L_s^2\) for some \(s>\tfrac12\).
For \(\lambda_{\mathrm e}\in\sigma_{\pp}(\Lax_{u_0})\), set
\[
 E_{\lambda_{\mathrm e}}
 =\mathbf 1_{\{\lambda_{\mathrm e}\}}(\Lax_{u_0}),
 \qquad
 d_{\lambda_{\mathrm e}}
 =2\pi\frac{\lambda_{\mathrm e}+1}{\lambda_{\mathrm e}}.
\]
Here \(E_{\lambda_{\mathrm e}}\) is the orthogonal projection onto
\(\ker(\Lax_{u_0}-\lambda_{\mathrm e})\).
For each \(t\in I\), there is a unique \(h_{\lambda_{\mathrm e}}(t)\in H^1_+\)
such that
\[
 \Lax_{u(t)}h_{\lambda_{\mathrm e}}(t)
 =\lambda_{\mathrm e}h_{\lambda_{\mathrm e}}(t),\qquad
 \|h_{\lambda_{\mathrm e}}(t)\|_{L^2}=1,\qquad
 \langle h_{\lambda_{\mathrm e}}(t),v(t)\rangle>0.
\]
This eigenfunction satisfies
\begin{equation}\label{eq:eigenvector-real}
 h_{\lambda_{\mathrm e}}(t,x)
 =\frac{1}{2\pi i\sqrt{d_{\lambda_{\mathrm e}}}}\,
   \lim_{y\downarrow0}\mathbf I_+R_t(x+iy)E_{\lambda_{\mathrm e}}v_0,
 \qquad x\in\R.
\end{equation}
For each fixed \(t\), the limit is uniform in \(x\in\R\).
\end{corollary}

\begin{proof}
By \eqref{cap=nothing}, either \(\lambda_{\mathrm e}<-1\) or
\(\lambda_{\mathrm e}>0\). Thus \(d_{\lambda_{\mathrm e}}>0\).
Choose a unit eigenfunction \(h_0\) at \(\lambda_{\mathrm e}\).
Since the eigenvalue is simple, \(h_0\) spans its eigenspace.
The formula for the orthogonal projection   and
\eqref{eq:eig-sun-identity} give
\begin{equation}\label{eq:eigenvector-projection}
 E_{\lambda_{\mathrm e}}v_0=\langle v_0,h_0\rangle h_0,
 \qquad
 \|E_{\lambda_{\mathrm e}}v_0\|_{L^2}^2
 =|\langle v_0,h_0\rangle|^2=d_{\lambda_{\mathrm e}}.
\end{equation}
In particular, \(E_{\lambda_{\mathrm e}}v_0\ne0\). Define
\[
 h_{\lambda_{\mathrm e}}(t)
 :=\frac{U(t)E_{\lambda_{\mathrm e}}v_0}{\sqrt{d_{\lambda_{\mathrm e}}}}.
\]
Since \(E_{\lambda_{\mathrm e}}v_0\) belongs to the  eigenspace,
\eqref{eq:zhidkov-eigenvector} shows that \(h_{\lambda_{\mathrm e}}(t)\)
is an eigenfunction of \(\Lax_{u(t)}\) at \(\lambda_{\mathrm e}\).
Its \(L^2\) norm is $1$ by unitarity and \eqref{eq:eigenvector-projection}.
Using \(v(t)=U(t)v_0\) from \eqref{eq:affine-source-flow}, we also have
\[
 \langle h_{\lambda_{\mathrm e}}(t),v(t)\rangle
 =\frac{\langle E_{\lambda_{\mathrm e}}v_0,v_0\rangle}
        {\sqrt{d_{\lambda_{\mathrm e}}}}
 =\frac{\|E_{\lambda_{\mathrm e}}v_0\|_{L^2}^2}
        {\sqrt{d_{\lambda_{\mathrm e}}}}
 =\sqrt{d_{\lambda_{\mathrm e}}}.
\]
By unitary equivalence, the eigenspace at time \(t\) is also
one-dimensional. Every unit eigenfunction in it has the form
\(e^{i\theta}h_{\lambda_{\mathrm e}}(t)\). Its inner product with
\(v(t)\) is \(e^{i\theta}\sqrt{d_{\lambda_{\mathrm e}}}\), which is
positive exactly when \(e^{i\theta}=1\). This proves uniqueness.

Applying \eqref{eq:zhidkov-eigenvector} to \(E_{\lambda_{\mathrm e}}v_0\),
we obtain
\begin{equation}\label{eq:eigenvector-poisson}
 \mathbf P_z h_{\lambda_{\mathrm e}}(t)
 =\frac{\mathbf I_+R_t(z)E_{\lambda_{\mathrm e}}v_0}
        {2\pi i\sqrt{d_{\lambda_{\mathrm e}}}},
 \qquad z\in\C_+.
\end{equation}
Fix \(t\in I\). Since \(h_{\lambda_{\mathrm e}}(t)\in H^1_+\) and
\((1+\xi^2)^{-1/2}\in L^2\), the Cauchy--Schwarz inequality
implies \(\widehat{h_{\lambda_{\mathrm e}}(t)}\in L^1\).
By \eqref{eq:jost-poisson}, Fourier inversion, and dominated convergence theorem with
\(0\le 1-e^{-y\xi}\le1\),  it follows that
\[
 \sup_{x\in\R}
 \bigl|\mathbf P_{x+iy}h_{\lambda_{\mathrm e}}(t)
       -h_{\lambda_{\mathrm e}}(t,x)\bigr|
 \le \frac{1}{2\pi}\int_0^\infty
       (1-e^{-y\xi})\,|\widehat{h_{\lambda_{\mathrm e}}(t)}(\xi)|\,d\xi
 \longrightarrow0,
 \qquad y\downarrow0.
\]
Taking \(z=x+iy\) in \eqref{eq:eigenvector-poisson} now proves
\eqref{eq:eigenvector-real}.
\end{proof}

\section{Explicit formulas for Jost solutions with zero background}
\label{sec:zbc-poisson}

We now consider the focusing CMDNLS equation under the zero boundary condition,
\begin{equation}\label{pde_ZBC}
 \partial_t q=i\partial_x^2q+2q\Pi\partial_x(|q|^2),
 \qquad q(0)=q_0.
\end{equation}
For the explicit formula for the flow of \(q\), see
\cite{KillipLaurensVisan2025}. For the associated Jost solutions, see
\cite{FrankRead2025,SunWangZhao2026}.
The Lax operator is \(\Lax_q=D-\T_q\T_{\bar q}, \Dom(\Lax_q)=H^1_+\) self adjoint on the Hilbert space \(L^2_+\). Since \(q\in H^3_+\), we have
\(\T_q\T_{\bar q}h=q\Pi(\bar qh)\).
Write \(S(t)=e^{it\partial_x^2}\) as before. For \(z\in\C_+\), set
\begin{equation}\label{eq:zbc-resolvent}
 \mathcal R_{q_0}(t,z)
 :=\bigl(S(-t)\G S(t)-2t\T_{q_0}\T_{\overline{q_0}}-z\bigr)^{-1}.
\end{equation}
The operator $S(-t)\G S(t)-2t\T_{q_0}\T_{\overline{q_0}}-z$ has domain \(S(-t)\Dom\G\). On this
domain, \(\mathbf I_+\vartheta=\widehat\vartheta(0^+)\).
For \(\vartheta\in L^\infty_+\) with \((D-\lambda)\vartheta\in H^1_+\)
for some \(\lambda\ge0\), formula \eqref{def:explicit-evaluation}
with \(u_0=q_0\) reads
\begin{equation}\label{eq:zbc-functional}
 \mathcal J_{q_0}(t,z;\vartheta)
 :=\mathbf P_z S(t)\vartheta
 +\frac{t}{\pi i}\mathbf I_+\mathcal R_{q_0}(t,z)
   \T_{q_0}\T_{\overline{q_0}}S(-t)\mathcal Q_z S(t)\vartheta.
\end{equation}
In particular, \(\mathcal J_{q_0}(0,z;\vartheta)=\mathbf P_z\vartheta\).

\begin{theorem}\label{thm:zbc-poisson}
Let \(I\) be an interval containing \(0\). Suppose that \(q\) solves
\eqref{pde_ZBC} on \(I\) and \(q\in C(I;H^3_+\cap H_s^2)\) for some
\(s>\tfrac12\). For
\(\lambda\in[0,\infty)\setminus\sigma_{\pp}(\Lax_{q_0})\), let
\(\Psi_\lambda^\pm(t)\) and \(M_{q,\lambda}^\pm(t)\) be the bounded
Jost solutions determined by
\begin{equation}\label{eq:zbc-stationary}
\begin{aligned}
 (\Lax_{q(t)}-\lambda)\Psi_\lambda^\pm(t)&=0,
 &\lim_{x\to-\infty}(\Psi_\lambda^+(t,x)-e^{i\lambda x})=0,
 \quad
 \lim_{x\to+\infty}(\Psi_\lambda^-(t,x)-e^{i\lambda x})=0,
 \\
 (\Lax_{q(t)}-\lambda)M_{q,\lambda}^\pm(t)&=q(t),
 &\lim_{x\to-\infty}M_{q,\lambda}^+(t,x)=0,
 \quad 
 \lim_{x\to+\infty}M_{q,\lambda}^-(t,x)=0.
\end{aligned}
\end{equation}
For \(\gamma\in\rho(\Lax_{q_0})\), set
\(M_{q,\gamma}(t)=(\Lax_{q(t)}-\gamma)^{-1}q(t)\).
Then, for every \(t\in I\) and \(z\in\C_+\), we have
\begin{align}
 \mathbf P_z\Psi_\lambda^\pm(t)
 &=e^{it\lambda^2}\mathcal J_{q_0}(t,z;\Psi_\lambda^\pm(0)),
 \label{eq:zbc-homogeneous}\\
 \mathbf P_zM_{q,\lambda}^\pm(t)
 &=\mathcal J_{q_0}(t,z;M_{q,\lambda}^\pm(0)),
 \label{eq:zbc-inhomogeneous-real}\\
 \mathbf P_zM_{q,\gamma}(t)
 &=\frac{1}{2\pi i}\mathbf I_+\mathcal R_{q_0}(t,z)
   (\Lax_{q_0}-\gamma)^{-1}q_0.
 \label{eq:zbc-inhomogeneous}
\end{align}
\end{theorem}

\begin{proof}
Since \(H^2\) is an algebra and \(\Pi\) is bounded on \(H^2\),
the right-hand side of \eqref{pde_ZBC} belongs to \(C(I;H^1_+)\).
Thus \(q\in C^1(I;H^1_+)\) and satisfies \eqref{ass:zhidkov-flow}.
Let \(\mathcal V_q(t)\) denote the propagator in \eqref{eq:jost-propagator}
with \(u=q\). Using \eqref{eq:affine-source-flow} with \(c=0\),
\eqref{eq:jost-evolution}, and \eqref{eq:jost-propagated-eval}, we have
\begin{align}
 q(t)&=\mathcal V_q(t)q_0,\qquad
 \Lax_{q(t)}\mathcal V_q(t)=\mathcal V_q(t)\Lax_{q_0}
 \quad\text{on }H^1_+,
 \label{q=Vq_0}\\
 \mathbf P_z\mathcal V_q(t)b
 &=\frac{1}{2\pi i}\mathbf I_+\mathcal R_{q_0}(t,z)b,
 \qquad b\in L^2_+.
 \label{eq:zbc-unitary-evaluation}
\end{align}
By \eqref{q=Vq_0}, \(\rho(\Lax_{q(t)})=\rho(\Lax_{q_0})\).
For every \(\gamma\) in this common set,
\[
 (\Lax_{q(t)}-\gamma)^{-1}
 =\mathcal V_q(t)(\Lax_{q_0}-\gamma)^{-1}\mathcal V_q(t)^* .
\]
Since \(q(t)=\mathcal V_q(t)q_0\), substitution in
\eqref{eq:zbc-unitary-evaluation} proves \eqref{eq:zbc-inhomogeneous}.

For real \(\lambda\), \eqref{q=Vq_0} preserves the point spectrum.
Also, \(\|q(t)\|_{L^1}\le
\|\langle x\rangle^{-s}\|_{L^2}\|q(t)\|_{L_s^2}<\infty\)
because \(s>\tfrac12\). Thus the solutions of \eqref{eq:zbc-stationary}
exist and are unique by
\cite{FrankRead2025,SunWangZhao2026}.
We treat both equations together. At \(t=0\), take
\[
 (\vartheta,b_0)=(\Psi_\lambda^\pm(0),0)
 \quad\text{or}\quad
 (\vartheta,b_0)=(M_{q,\lambda}^\pm(0),q_0).
\]
By \eqref{eq:zbc-stationary}, \(\overline{q_0}\vartheta\in L^2\), and multiplication by
\(q_0\in H^3_+\) preserves \(L^2_+\), it follows that
\begin{equation}\label{eq:zbc-initial-shift}
 (D-\lambda)\vartheta=q_0\Pi(\overline{q_0}\vartheta)+b_0\in L^2_+.
\end{equation}
On \(\xi<0\),
\((\xi-\lambda)\widehat\vartheta=0\). Since \(\lambda\ge0\),
\(\vartheta\in L^\infty_+\). Since \(\partial_x\vartheta=i\lambda\vartheta+i(D-\lambda)\vartheta\),
we have
\[
 \partial_x(\overline{q_0}\vartheta)
 =(\partial_x\overline{q_0})\vartheta
   +i\lambda\overline{q_0}\vartheta
   +i\overline{q_0}(D-\lambda)\vartheta\in L^2.
\]
Hence \(\overline{q_0}\vartheta\in H^1\). By
\eqref{eq:zbc-initial-shift} and the boundedness of \(\Pi\) on \(H^1\),
\((D-\lambda)\vartheta\in H^1_+\). In particular,
\(\partial_x\vartheta=i\lambda\vartheta+i(D-\lambda)\vartheta\)
is bounded, and
\((\partial_x^2+\lambda^2)\vartheta
=i(\partial_x+i\lambda)(D-\lambda)\vartheta\in L^2\).

Set \(\vartheta_\varepsilon:=\chi_\varepsilon\vartheta\), with
\(\chi_\varepsilon\) as in \eqref{eq:explicit-cutoff}.
By the product rule and \eqref{eq:explicit-cutoff-norms},
\(\vartheta_\varepsilon\in H^2\). It has nonnegative Fourier support
because both factors do. For each \(\tau\in I\), since
\(\vartheta,\partial_x\vartheta\in L^\infty\), 
\((\partial_x\chi_\varepsilon)\partial_x\vartheta\)
and \((\partial_x^2\chi_\varepsilon)\vartheta\) tend to zero in \(L^2\)
by \eqref{eq:explicit-cutoff-norms}. Also, using \(\overline{q(\tau)}\vartheta\in H^1\) and
\(\|\partial_x\chi_\varepsilon\|_{L^\infty}=\varepsilon\), we obtain
\begin{equation}\label{eq:zbc-cutoff-limits}
\begin{aligned}
\lim_{\varepsilon\downarrow 0} (\partial_x^2+\lambda^2)\vartheta_\varepsilon
 &=(\partial_x^2+\lambda^2)\vartheta
 &&\text{in }L^2,
 \quad 
 \lim_{\varepsilon\downarrow 0} \overline{q(\tau)}\vartheta_\varepsilon
 =\overline{q(\tau)}\vartheta
 &&\text{in }H^1.
\end{aligned}
\end{equation}
All terms containing \(\chi_\varepsilon-1\) tend to zero by dominated
convergence. The norms are bounded on compact time intervals since \(q\in C(I;H^3)\).

Set \(r_\varepsilon(\tau)=\mathcal V_q(\tau)\vartheta_\varepsilon
-e^{-i\tau\lambda^2}\vartheta_\varepsilon\). Since
\(\mathcal V_q(0)=\id\), we have \(r_\varepsilon(0)=0\).
Using \eqref{eq:jost-evolution} with \(u=q\) and differentiating
the exponential, we obtain
\begin{equation}\label{eq:zbc-cutoff-difference}
\begin{aligned}
 \partial_\tau r_\varepsilon(\tau)
 &=\widetilde\B_{q(\tau)}\mathcal V_q(\tau)\vartheta_\varepsilon
   +i\lambda^2e^{-i\tau\lambda^2}\vartheta_\varepsilon
 =\widetilde\B_{q(\tau)}r_\varepsilon(\tau)
   +e^{-i\tau\lambda^2}
    (\widetilde\B_{q(\tau)}+i\lambda^2)\vartheta_\varepsilon.
\end{aligned}
\end{equation}
 By Duhamel's formula, we obtain
\begin{equation}\label{eq:zbc-cutoff-duhamel}
\begin{aligned}
 &r_\varepsilon(t)=\mathcal V_q(t)\vartheta_\varepsilon-e^{-it\lambda^2}\vartheta_\varepsilon
 =\int_0^t e^{-i\tau\lambda^2}
   \mathcal V_q(t)\mathcal V_q(\tau)^*
   (\widetilde\B_{q(\tau)}+i\lambda^2)\vartheta_\varepsilon\,d\tau.
\end{aligned}
\end{equation}
Since \(\widetilde\B_q\vartheta_\varepsilon
=i\partial_x^2\vartheta_\varepsilon+
2q\partial_x\Pi(\bar q\vartheta_\varepsilon)\)
and the propagators are unitary, by \eqref{eq:zbc-cutoff-limits} and dominated
convergence theorem, we have 
\begin{equation}\label{lim_r_varepsilon}
    w(t):=\lim_{\varepsilon\downarrow 0} r_\varepsilon(t)=
 \int_0^t e^{-i\tau\lambda^2}
   \mathcal V_q(t)\mathcal V_q(\tau)^*
   \bigl(\widetilde{\mathbf B}_{q(\tau)}+i\lambda^2\bigr)
   \vartheta\,d\tau,
 \qquad\text{in }L^2_+.
\end{equation}

Fix \(t\in I\).  To find the equation
satisfied by \(w(t)\), we first compute the limit of
\((\Lax_{q(t)}-\lambda)r_\varepsilon(t)\).
For each \(\tau\in I\), since
\((D-\lambda)\vartheta\in L^2\) and \(|\chi_\varepsilon|\le1\), by dominated convergence theorem, we have $\lim_{\varepsilon\downarrow 0} \chi_\varepsilon(D-\lambda)\vartheta=(D-\lambda)\vartheta$ in $L^2$. Because
\(\|(\partial_x\chi_\varepsilon)\vartheta\|_{L^2}
\le\|\partial_x\chi_\varepsilon\|_{L^2}\|\vartheta\|_{L^\infty}\to0\), \eqref{eq:zbc-cutoff-limits}, the boundedness
of \(\Pi\) on \(L^2\), and \(q(\tau)\in L^\infty\), 
formula
\(\vartheta_\varepsilon=\chi_\varepsilon\vartheta\)  implies
\begin{equation}\label{eq:zbc-cutoff-spectral-limit}
\begin{aligned}
 \lim_{\varepsilon\downarrow 0}(\Lax_{q(\tau)}-\lambda)\vartheta_\varepsilon
 &= \lim_{\varepsilon\downarrow 0} \Bigl(
 \chi_\varepsilon(D-\lambda)\vartheta
   -i(\partial_x\chi_\varepsilon)\vartheta
   -q(\tau)\Pi(\overline{q(\tau)}\vartheta_\varepsilon)
   \Bigr)
   \\
   &
=
   (D-\lambda)\vartheta-q(\tau)\Pi(\overline{q(\tau)}\vartheta)
   =(\Lax_{q(\tau)}-\lambda)\vartheta
   \quad\text{in }L^2.
\end{aligned}
\end{equation}
At \(\tau=0\), the limit in \eqref{eq:zbc-cutoff-spectral-limit}
is \(b_0\) by \eqref{eq:zbc-initial-shift}. Using the definition
of \(r_\varepsilon(t)\) and  \eqref{q=Vq_0}, we obtain
\begin{align}\label{lim_Lq-lambda_r_varepsilon}
 \lim_{\varepsilon\downarrow 0}(\Lax_{q(t)}-\lambda)r_\varepsilon(t)
 &=\lim_{\varepsilon\downarrow 0}
 \Bigl(
 \mathcal V_q(t)(\Lax_{q_0}-\lambda)\vartheta_\varepsilon
   -e^{-it\lambda^2}(\Lax_{q(t)}-\lambda)\vartheta_\varepsilon
   \Bigr)\\
 &=
   \mathcal V_q(t)b_0-e^{-it\lambda^2}(\Lax_{q(t)}-\lambda)\vartheta
   \quad\text{in }L^2.
\end{align}
It follows from \eqref{lim_r_varepsilon} and \eqref{lim_Lq-lambda_r_varepsilon} that both \(r_\varepsilon(t)\) and 
\((\Lax_{q(t)}-\lambda)r_\varepsilon(t)\) converge in \(L^2_+\). Since the operator $\Lax_{q(t)}-\lambda$
is closed with domain \(H^1_+\), its domain contains \(w(t)\), and
\[
 (\Lax_{q(t)}-\lambda)w(t)
 =\mathcal V_q(t)b_0-e^{-it\lambda^2}(\Lax_{q(t)}-\lambda)\vartheta.
\]
Set \(\mathfrak f(t):=e^{-it\lambda^2}\vartheta+w(t)\). By 
\(w(t)\in H^1(\R)\subset C_0(\R)\), we have
\begin{equation}\label{eq:zbc-limit-equation}
 (\Lax_{q(t)}-\lambda)\mathfrak f(t)=\mathcal V_q(t)b_0,\qquad \lim_{|x|\to \infty}
 (\mathfrak f(t,x)-e^{-it\lambda^2}\vartheta(x))=0.
\end{equation}

If \(\vartheta=\Psi_\lambda^\pm(0)\), then \(b_0=0\) and
\(\vartheta(x)-e^{i\lambda x}\to0\) as \(x\to\mp\infty\).
Hence \(e^{it\lambda^2}\mathfrak f(t)\) solves the first line of \eqref{eq:zbc-stationary}.
If \(\vartheta=M_{q,\lambda}^\pm(0)\), then \(b_0=q_0\) and
\(\vartheta(x)\to0\) as \(x\to\mp\infty\). In this case, the right hand side of 
\eqref{eq:zbc-limit-equation}  is 
\(\mathcal V_q(t)q_0=q(t)\), and \(\mathfrak f(t,x)\to0\) as \(x\to\mp\infty\).
Uniqueness in \eqref{eq:zbc-stationary} therefore implies
\begin{equation}\label{eq:zbc-limit-identification}
 \mathfrak f(t)=
 \begin{cases}
  e^{-it\lambda^2}\Psi_\lambda^\pm(t),
     &\vartheta=\Psi_\lambda^\pm(0),\\
  M_{q,\lambda}^\pm(t),
     &\vartheta=M_{q,\lambda}^\pm(0).
 \end{cases}
\end{equation}

Fix \(t\in I\) and \(z=x+iy\in\C_+\). Since
\(\mathfrak f(t)=e^{-it\lambda^2}\vartheta+w(t)\) and
\(\mathcal V_q(t)\vartheta_\varepsilon
=e^{-it\lambda^2}\vartheta_\varepsilon+r_\varepsilon(t)\),
the Poisson estimate \eqref{|Pzh|_estimate} implies
\[
 \bigl|\mathbf P_z\mathcal V_q(t)\vartheta_\varepsilon
          -\mathbf P_z \mathfrak f(t)\bigr|
 \le \bigl|\mathbf P_z\bigl((\chi_\varepsilon-1)\vartheta\bigr)\bigr|
    +\frac{\|r_\varepsilon(t)-w(t)\|_{L^2}}{\sqrt{4\pi y}}.
\]
Since \(\vartheta\in L^\infty\), \(|\chi_\varepsilon|\le1\),
and \(\chi_\varepsilon\to1\) pointwise as $\varepsilon\downarrow 0$, by dominated convergence theorem in the Poisson

integral, the first term tends to zero. The second tends to zero
because \(r_\varepsilon(t)\to w(t)\) in \(L^2_+\) by
\eqref{lim_r_varepsilon}. Hence
 we have 
 \begin{equation}
     \lim_{\varepsilon\downarrow 0}   \bigl|\mathbf P_z\mathcal V_q(t)\vartheta_\varepsilon
          -\mathbf P_z \mathfrak f(t)\bigr| =0.
 \end{equation}

For each \(\varepsilon>0\), we have \(\vartheta_\varepsilon\in L^2_+\).
Using \eqref{eq:zbc-unitary-evaluation} and then
\eqref{eq:bounded-evaluation-L2} with \(u_0=q_0\), we obtain
\[
 \mathbf P_z\mathcal V_q(t)\vartheta_\varepsilon
 =\frac{1}{2\pi i}\mathbf I_+\mathcal R_{q_0}(t,z)\vartheta_\varepsilon
 =\mathcal J_{q_0}(t,z;\vartheta_\varepsilon).
\]

It remains to pass to the limit $\varepsilon \downarrow 0$ in \eqref{eq:zbc-functional}.
By \eqref{eq:jost-free-cutoff}, \(S(t)\vartheta_\varepsilon\to
S(t)\vartheta\) locally uniformly, with a uniform \(L^\infty\) bound.
Dominated convergence theorem in the Poisson integral therefore gives
\(\mathbf P_z S(t)\vartheta_\varepsilon\to\mathbf P_z S(t)\vartheta\).
By the definition \(\mathcal Q_z h(x)=(h(x)-\mathbf P_z h)/(x-z)\),
the difference of the two quotients also tends to zero pointwise.
The same uniform bound and \(|\mathbf P_z h|\le\|h\|_{L^\infty}\) imply
\[
 \bigl|\mathcal Q_z S(t)\vartheta_\varepsilon(x)
       -\mathcal Q_z S(t)\vartheta(x)\bigr|^2
 \le \frac{C_t}{|x-z|^2}.
\]
Since \(|x-z|^{-2}\in L^1(\R)\), the quotients converge in \(L^2_+\).
All operators acting on the quotient in \eqref{eq:zbc-functional}
are bounded: \(S(-t)\) is unitary, \(q_0\in L^\infty\), and
\(\mathbf I_+\mathcal R_{q_0}(t,z)\) is bounded by
\eqref{eq:jost-propagated-eval}. Thus
\begin{equation}\label{eq:zbc-eval-limit}
 \mathbf P_z \mathfrak f(t)
 =\lim_{\varepsilon\downarrow0}
    \mathbf P_z\mathcal V_q(t)\vartheta_\varepsilon
 =\lim_{\varepsilon\downarrow0}
    \mathcal J_{q_0}(t,z;\vartheta_\varepsilon)
 =\mathcal J_{q_0}(t,z;\vartheta).
\end{equation}
For \(\vartheta=\Psi_\lambda^\pm(0)\), \eqref{eq:zbc-limit-identification}
gives \(\mathfrak f(t)=e^{-it\lambda^2}\Psi_\lambda^\pm(t)\). Multiplying
\eqref{eq:zbc-eval-limit} by \(e^{it\lambda^2}\) proves
\eqref{eq:zbc-homogeneous}. For \(\vartheta=M_{q,\lambda}^\pm(0)\),
we have \(\mathfrak f(t)=M_{q,\lambda}^\pm(t)\), so \eqref{eq:zbc-eval-limit}
is exactly \eqref{eq:zbc-inhomogeneous-real}.

\end{proof}

\end{document}